\documentclass[a4paper,11pt]{amsart}
\usepackage{amsmath,amsthm,amssymb,mathrsfs,stmaryrd,mathtools}
\SetSymbolFont{stmry}{bold}{U}{stmry}{m}{n}
\allowdisplaybreaks
\usepackage{bm}
\usepackage{url}
\usepackage{color}
\usepackage[mathcal]{eucal}
\usepackage{slashed}
\usepackage{graphicx}
\usepackage[alpine]{ifsym}
\usepackage{fontawesome5}
\usepackage{tikz}
\usetikzlibrary{nfold,arrows}
\usepackage{tikz-cd}
\usetikzlibrary{intersections, calc, arrows, arrows.meta, shadows}
\usepackage[utf8]{inputenc}
\usepackage[T1]{fontenc}
\usepackage[
  style=alphabetic,
  sorting=nty,
  maxbibnames=999,
  maxalphanames=3,
  minalphanames=3
]{biblatex}
\usepackage{geometry}
\usepackage[inline]{enumitem}
\setlist[enumerate]{itemsep=2pt,parsep=2pt,before={\parskip=2pt}}
\setlist[description]{style=standard}
\usepackage[colorlinks=true, hyperindex, linkcolor=magenta, pagebackref=false, citecolor=cyan, pdfpagelabels]{hyperref}
\usepackage{aliascnt}
\usepackage{cleveref}
\mathtoolsset{showonlyrefs=true}

\usepackage{longtable,array}

\usepackage{relsize}
\usepackage{mathbbol}
\DeclareSymbolFontAlphabet{\mathbbl}{bbold}

\usepackage[bbsymbols]{bboldx}
\DeclareSymbolFontAlphabet{\mathbbx}{bboldx}
\DeclareSymbolFontAlphabet{\mathbb}{AMSb}

\newcommand{\calA}{\mathcal{A}}
\newcommand{\calB}{\mathcal{B}}
\newcommand{\calC}{\mathcal{C}}
\newcommand{\calD}{\mathcal{D}}
\newcommand{\calE}{\mathcal{E}}
\newcommand{\calF}{\mathcal{F}}

\newcommand{\calI}{\mathcal{I}}

\newcommand{\calK}{\mathcal{K}}
\newcommand{\calL}{\mathcal{L}}

\newcommand{\calR}{\mathcal{R}}

\newcommand{\calW}{\mathcal{W}}
\newcommand{\calX}{\mathcal{X}}

\newcommand{\bbZ}{\mathbb{Z}}

\newcommand{\An}{\mathrm{An}}

\newcommand{\Cat}{\mathrm{Cat}}

\newcommand{\Fun}{\operatorname{Fun}}
\newcommand{\Map}{\operatorname{Map}}
\newcommand{\Hom}{\operatorname{Hom}}
\newcommand{\Herm}{\mathrm{Herm}}
\newcommand{\id}{\mathrm{id}}

\newcommand{\flag}{\mathord{\text{%
  \kern.07em\rule{.06em}{.78em}\kern-.075em%
  \raisebox{.36em}{\resizebox{.55em}{.42em}{$\blacktriangleright$}}}}}
\newcommand{\colim}{\operatorname*{colim}}

\newcommand{\ev}{\operatorname{ev}}
\newcommand{\im}{\operatorname{im}}

\NewDocumentCommand{\inc}{e{_}t|}{%
  \operatorname{inc}\IfValueT{#1}{_{#1}}%
  \IfBooleanT{#2}{\nonscript\!|}}
\newcommand{\Res}{\operatorname{Res}}

\newcommand{\res}{\operatorname{res}}

\newcommand{\source}{\operatorname{src}}
\newcommand{\target}{\operatorname{tgt}}

\newcommand{\op}{\mathrm{op}}
\newcommand{\rev}{\mathrm{rev}}

\newcommand{\const}{\mathrm{const}}
\newcommand{\pr}{\mathrm{pr}}
\newcommand{\co}{\mathrm{co}\mkern-0.25mu}

\newcommand{\prism}{{\mathlarger{\mathbbl{\Delta}}}}

\makeatletter
\DeclareRobustCommand{\bbvarepsilon}{\mathord{\mathpalette\bbvarepsilon@draw\relax}}
\newcommand{\bbvarepsilon@draw}[2]{%
  \begingroup
  \setbox0=\hbox{\scalebox{1.12}{$\m@th#1\varepsilon$}}%
  \rlap{\kern.397\wd0\vrule width .076\ht0 height .959\ht0 depth -.587\ht0}%
  \rlap{\kern.397\wd0\vrule width .076\ht0 height .515\ht0 depth -.054\ht0}%
  \box0
  \endgroup}
\makeatother

\newcommand{\bbzero}{\mathbbx{0}}
\newcommand{\bbone}{\mathbbx{1}}

\theoremstyle{definition}
\newtheorem{theorem}{Theorem}[subsection]

\newaliascnt{conjecture}{theorem}

\aliascntresetthe{conjecture}
\crefname{conjecture}{conjecture}{conjectures}
\Crefname{conjecture}{Conjecture}{Conjectures}

\newaliascnt{construction}{theorem}
\newtheorem{construction}[construction]{Construction}
\aliascntresetthe{construction}
\crefname{construction}{construction}{constructions}
\Crefname{construction}{Construction}{Constructions}

\newaliascnt{convention}{theorem}

\aliascntresetthe{convention}
\crefname{convention}{convention}{conventions}
\Crefname{convention}{Convention}{Conventions}

\newaliascnt{corollary}{theorem}
\newtheorem{corollary}[corollary]{Corollary}
\aliascntresetthe{corollary}
\crefname{corollary}{corollary}{corollaries}
\Crefname{corollary}{Corollary}{Corollaries}

\newaliascnt{definition}{theorem}
\newtheorem{definition}[definition]{Definition}
\aliascntresetthe{definition}
\crefname{definition}{definition}{definitions}
\Crefname{definition}{Definition}{Definitions}

\newaliascnt{example}{theorem}
\newtheorem{example}[example]{Example}
\aliascntresetthe{example}
\crefname{example}{example}{examples}
\Crefname{example}{Example}{Examples}

\newaliascnt{lemma}{theorem}
\newtheorem{lemma}[lemma]{Lemma}
\aliascntresetthe{lemma}
\crefname{lemma}{lemma}{lemmas}
\Crefname{lemma}{Lemma}{Lemmas}

\newaliascnt{notation}{theorem}
\newtheorem{notation}[notation]{Notation}
\aliascntresetthe{notation}
\crefname{notation}{notation}{notations}
\Crefname{notation}{Notation}{Notations}

\newaliascnt{observation}{theorem}

\aliascntresetthe{observation}
\crefname{observation}{observation}{observations}
\Crefname{observation}{Observation}{Observations}

\newaliascnt{proposition}{theorem}
\newtheorem{proposition}[proposition]{Proposition}
\aliascntresetthe{proposition}
\crefname{proposition}{proposition}{propositions}
\Crefname{proposition}{Proposition}{Propositions}

\newaliascnt{remark}{theorem}
\newtheorem{remark}[remark]{Remark}
\aliascntresetthe{remark}
\crefname{remark}{remark}{remarks}
\Crefname{remark}{Remark}{Remarks}

\newaliascnt{fact}{theorem}

\aliascntresetthe{fact}
\crefname{fact}{fact}{facts}
\Crefname{fact}{Fact}{Facts}

\newaliascnt{terminology}{theorem}

\aliascntresetthe{terminology}
\crefname{terminology}{terminology}{terminologies}
\Crefname{terminology}{Terminology}{Terminologies}

\theoremstyle{definition}
\newtheorem*{theorem*}{Theorem}
\newtheorem*{conjecture*}{Conjecture}
\newtheorem*{construction*}{Construction}
\newtheorem*{convention*}{Convention}
\newtheorem*{corollary*}{Corollary}
\newtheorem*{definition*}{Definition}
\newtheorem*{example*}{Example}
\newtheorem*{lemma*}{Lemma}
\newtheorem*{notation*}{Notation}
\newtheorem*{observation*}{Observation}
\newtheorem*{proposition*}{Proposition}
\newtheorem*{remark*}{Remark}
\newtheorem*{terminology*}{Terminology}

\newtheorem{maintheorem}{Main Theorem}

\crefname{maintheorem}{main theorem}{main theorems}
\Crefname{maintheorem}{Main Theorem}{Main Theorems}

\hypersetup{pdftitle={Higher Dagger Category Theory I - Limits and Colimits of Dagger (infinity,n)-categories},pdfauthor={Keima Akasaka}}
\AtEveryBibitem{%
  \iffieldequalstr{entrykey}{HTT}
    {\renewbibmacro*{eprint}{%
       \printtext{Earlier version}\setunit{\addcomma\space}%
       \printfield[eprint:arxiv]{eprint}}}
    {}}
\title[Higher Dagger Category Theory I]{Higher Dagger Category Theory I:\\
  Limits and Colimits of Dagger $(\infty,n)$-categories}
\author{Keima Akasaka}
\thanks{Graduate School of Science and Engineering, Chiba University.
  Email: \href{mailto:quasi.cosmoi@gmail.com}{\texttt{quasi.cosmoi@gmail.com}}.
}
\date{\today}

\begin{document}

\begin{abstract}
We develop the theory of dagger $(\infty,n)$-categories as univalent flagged $n$-Hermitian structures for any choice of coordinate reversals.
Starting with an $n$-Hermitian structure, we construct a coflagged reflection and a flagged coreflection.
We prove that these two functors commute and that their composite exhibits the category of dagger $(\infty,n)$-categories as a localization.
We prove presentability and describe limits and colimits.
In the absence of reversals, we identify flagged objects with the flagged $(\infty,n)$-categories of Ayala and Francis and univalentization with evaluation at $n$.
\end{abstract}

\maketitle
\setcounter{tocdepth}{1}
\hypersetup{bookmarksdepth=2}
\tableofcontents

\section{Introduction}
\label{sec.introduction}

In this paper we study the category of dagger $(\infty,n)$-categories using the model of univalent flagged $n$-Hermitian structures.
Our starting point is the distinction between an object and a choice of Hermitian structure on it.
Already in dimension one this distinction gives rise to two different universal constructions.

Let $\calC_{1}$ be an $(\infty,1)$-category with an anti-involution.
The anti-involution induces a $C_{2}$-action on the core $\iota_{0}\calC_{1}$.
A \emph{Hermitian object} is a point of the homotopy fixed point anima $(\iota_{0}\calC_{1})^{C_{2}}$.
A \emph{Hermitian structure} on $x\in\iota_{0}\calC_{1}$ is a point of the fiber of $\ev_{*}:(\iota_{0}\calC_{1})^{C_{2}}\to\iota_{0}\calC_{1}$ over $x$.
It includes an equivalence between $x$ and its image under the anti-involution.

A family of Hermitian objects parametrized by an anima $\calC_{0}$ determines a diagram of anima
\begin{align*}
  \calC_{0} \xrightarrow{\alpha_{0}} (\iota_{0}\calC_{1})^{C_{2}}
  \xrightarrow{\ev_{*}} \iota_{0}\calC_{1} .
\end{align*}
Does every object of $\calC_{1}$ occur in the family up to equivalence?
For two points of $\calC_{0}$, does $\alpha_{0}$ induce an equivalence from their path anima to the path anima between the corresponding Hermitian objects?
Flaggedness requires the composite to meet every component of the core.
Coflaggedness requires $\alpha_{0}$ to be a monomorphism.
For a flagged family, this is the univalence condition.
Thus we can enforce coflaggedness by taking the image of the first arrow, or enforce flaggedness by restricting $\calC_{1}$ to the full subcategory spanned by the image of the composite.
For a flagged family, the first construction gives univalentization.
For a coflagged family, the second construction gives Hermitian completion.
See \cite[Statements~2.5 and~2.7]{Ferrer} and \cite[Theorems~4.1.3 and~4.2.3]{PartIII}.

Ferrer et al.\ \cite[Section~3]{Ferrer} use the flags of Ayala and Francis \cite{AF} to formulate these questions in higher dimensions.
We apply these two operations in opposite orders to an $n$-Hermitian structure and prove that their composites agree (\cref{thm.dag-n-cat.commutation-of-reflection-and-coreflection}).
We then ask which limits and colimits of dagger $n$-categories can be computed at each level.
In the absence of reversals we compare the resulting theory with the flagged $n$-categories of Ayala and Francis.

\subsection*{The definitions}
\label{subsec.introduction.definitions}
\label{subsec.introduction.hermitian-flags}

Fix $\bbvarepsilon=(\varepsilon_{1},\cdots,\varepsilon_{n})\in\{0,1\}^{n}$.
Write $\bbzero=(0,\cdots,0)$ and $\bbone=(1,\cdots,1)$ for the constant tuples of length $n$.
We include reversal of $j$-morphisms when $\varepsilon_{j}=1$.
Put $G_{j}=C_{2}$ in this case and $G_{j}=1$ otherwise, and put $G_{\leq j}=\prod_{i=1}^{j}G_{i}$.
We treat the coordinate subgroups of $C_{2}^{n}$ in \cite[Definition~3.6]{Ferrer}.
We use the adjacent formulation for these subgroups described there, with the lifts on longer intervals induced by composition (\cref{constr.dag-n-cat.interval-flags,rem.dag-n-cat.coordinate-dagger-comparison}).

An \emph{$n$-Hermitian structure} consists of $\calC_{j}\in j\Cat^{G_{\leq j}}$ for $0\leq j\leq n$ and morphisms
\begin{align*}
  \alpha_{j} : \calC_{j} \to (\iota_{j}\calC_{j+1})^{G_{j+1}}
  \quad (0\leq j<n).
\end{align*}
Here $j\Cat$ is the category of $(\infty,j)$-categories, $\iota_{j}$ takes the $j$-th core, and $\alpha_{j}$ is a morphism in $j\Cat^{G_{\leq j}}$.
We impose two conditions at level $j$.
\begin{enumerate}
  \item The composite
  \begin{align*}
    \calC_{j} \xrightarrow{\alpha_{j}}(\iota_{j}\calC_{j+1})^{G_{j+1}}
    \xrightarrow{\ev_{*}}{\ev_{*\in BG_{j+1}}(\iota_{j}\calC_{j+1})}
    \mathrel{\simeq}\iota_{j}\Res^{G_{\leq j+1}}_{G_{\leq j}}\calC_{j+1}
  \end{align*}
  is $j$-connective.
  Here $\ev_{*}$ evaluates the fixed point cone at $*\in BG_{j+1}$, and $\Res^{G_{\leq j+1}}_{G_{\leq j}}$ is restriction along $G_{\leq j}\hookrightarrow G_{\leq j}\times G_{j+1}$.
  The equivalence follows from the equivariance of $\iota_{j}$ (\cref{rem.dag-n-cat.restriction-and-evaluation}).
  \item The morphism $\alpha_{j}$ is $(j-1)$-faithful.
\end{enumerate}
The first condition asks for essential surjectivity through degree $j$ with fixed boundaries.
Equivalently, the adjunct $\alpha_{j+1}^{\sharp}:\inc_{j+1}\const_{BG_{j+1}}\calC_{j}\to\calC_{j+1}$ is $j$-connective (\cref{prop.dag-n-cat.connectivity-of-adjacent-adjuncts}).
The second asks for equivalences on the spaces of paths between parallel $j$-morphisms.
We call an $n$-Hermitian structure \emph{flagged} if it satisfies (1) for every $j$, and \emph{coflagged} if it satisfies (2) for every $j$.
A flagged $n$-Hermitian structure is \emph{univalent} if it is coflagged.
We call an $n$-Hermitian structure satisfying both conditions a \emph{dagger $(\infty,n)$-category}.
We denote the category of $n$-Hermitian structures by $n\Herm_{\bbvarepsilon}$ and the three full subcategories by
$n\Herm^{\flag}_{\bbvarepsilon}$,
$n\Herm^{\co\flag}_{\bbvarepsilon}$ and
$n\Cat^{\dag}_{\bbvarepsilon}$, respectively.

\subsection*{\texorpdfstring{The two adjunctions}{The two adjunctions}}
\label{subsec.introduction.main-theorems}

The first result describes the two operations and their universal properties.

\begin{maintheorem}[{\cref{thm.dag-n-cat.univalentization-adjunction,thm.dag-n-cat.hermitian-completion-adjunction}}]\label{main.dag-n-cat.adjunctions}
  There are adjunctions
    \begin{align*}
      L_{\co\flag} &: n\Herm_{\bbvarepsilon}
        \rightleftarrows n\Herm^{\co\flag}_{\bbvarepsilon} : \inc_{\co\flag},\\
      \inc_{\flag} &: n\Herm^{\flag}_{\bbvarepsilon}
        \rightleftarrows n\Herm_{\bbvarepsilon} : R_{\flag}.
    \end{align*}
    They restrict to the adjunctions of univalentization and Hermitian completion
  \begin{align*}
    L_{\co\flag}|_{\flag} &: n\Herm^{\flag}_{\bbvarepsilon}
    \rightleftarrows n\Cat^{\dag}_{\bbvarepsilon} : \inc_{\co\flag}|_{\flag},\\
    \inc_{\flag}|_{\co\flag} &: n\Cat^{\dag}_{\bbvarepsilon}
    \rightleftarrows n\Herm^{\co\flag}_{\bbvarepsilon} : R_{\flag}|_{\co\flag}.
  \end{align*}
For $\calC_{\bullet}\in n\Herm_{\bbvarepsilon}$, the unit and the counit
  \begin{align*}
    \eta^{\calC}_{\bullet}:\calC_{\bullet}\to(L_{\co\flag}\calC)_{\bullet},
    \quad
    \varepsilon^{\calC}_{\bullet}:(R_{\flag}\calC)_{\bullet}\to\calC_{\bullet}
  \end{align*}
  are equivalences at levels $n$ and $0$, respectively.
  For $0\leq j<n$, the morphism $\eta^{\calC}_{j}$ is $j$-connective and $\varepsilon^{\calC}_{j+1}$ is $(j-1)$-faithful.
  These conditions characterize the unit among morphisms to coflagged objects and the counit among morphisms from flagged objects.
\end{maintheorem}

We construct $L_{\co\flag}$ by descending induction from $\calC_{n}$ and $R_{\flag}$ by ascending induction from $\calC_{0}$, using the factorization systems of Liu et al.\ \cite[Theorem~5.3.7]{LMGRSW24}.
The unit changes the lower levels of an $n$-Hermitian structure, whereas the counit changes the higher levels (\cref{cor.dag-n-cat.unit-of-coflagged-reflection,cor.dag-n-cat.counit-of-flagged-coreflection}).

\subsection*{\texorpdfstring{Commutation and localization}{Commutation and localization}}
\label{subsec.introduction.commutation}

For $n=1$ and $G_{1}=C_{2}$, the Beck--Chevalley transformation from $L_{\co\flag}|_{\flag}R_{\flag}$ to $R_{\flag}|_{\co\flag}L_{\co\flag}$ is a natural equivalence by \cite[Propositions~4.3.4 and~4.3.5]{PartIII}.
In higher dimensions, the two inductions use a different factorization system at each step.
At an intermediate level $j$, univalentization depends on the new term at $j+1$ and Hermitian completion on the new term at $j-1$.
We characterize the unit of the coflagged reflection by conditions on its components.
We show that the flagged coreflection preserves these conditions (\cref{lem.dag-n-cat.coreflection-preserves-unit-conditions}).

\begin{maintheorem}[{\cref{thm.dag-n-cat.commutation-of-reflection-and-coreflection,thm.dag-n-cat.localization-at-the-unit-and-counit,cor.dag-n-cat.mapping-anima-in-localized-hermitian-flags}}]\label{main.dag-n-cat.localization}
  The following statements hold.
  \begin{enumerate}
    \item There is a natural equivalence
  \begin{align*}
    L_{\co\flag}|_{\flag} R_{\flag}
    \simeq R_{\flag}|_{\co\flag} L_{\co\flag}
    : n\Herm_{\bbvarepsilon} \to n\Cat^{\dag}_{\bbvarepsilon}.
  \end{align*}
    \item Let $\calW^{\Herm}_{\bbvarepsilon}$ consist of the components of the unit of $L_{\co\flag}$ and of the counit of $R_{\flag}$.
    The composite $L_{\co\flag}|_{\flag}R_{\flag}$ induces an equivalence of categories
    \begin{align*}
      n\Herm_{\bbvarepsilon}[(\calW^{\Herm}_{\bbvarepsilon})^{-1}]
      \simeq n\Cat^{\dag}_{\bbvarepsilon}.
    \end{align*}
    \item For $\calC_{\bullet},\calD_{\bullet}\in n\Herm_{\bbvarepsilon}$,
    there is a natural equivalence
    \begin{align*}
      \Map_{n\Herm_{\bbvarepsilon}[(\calW^{\Herm}_{\bbvarepsilon})^{-1}]}(\calC_{\bullet},\calD_{\bullet})
      \simeq
      \Map_{n\Herm_{\bbvarepsilon}}((R_{\flag}\calC)_{\bullet},(L_{\co\flag}\calD)_{\bullet}).
    \end{align*}
    The image of $f_{\bullet}$ corresponds to $\eta^{\calD}_{\bullet}f_{\bullet}\varepsilon^{\calC}_{\bullet}$.
  \end{enumerate}
\end{maintheorem}

\subsection*{Limits and colimits}
\label{subsec.introduction.limits-and-colimits}

The two adjunctions also give a way to compute limits and colimits.
The change made by either adjoint can be measured at each level of the $n$-Hermitian structure.

\newcommand{\levelwiseCalculationTable}{%
  \begin{center}
    \small
    \setlength{\tabcolsep}{3pt}
    \renewcommand{\arraystretch}{1}
    \newcommand{\levelwiseReference}[1]{{\footnotesize(\labelcref{##1})}}
    \begin{tabular*}{\linewidth}{@{\extracolsep{\fill}}ccccccc@{}}
      \hline
      \noalign{\vskip 4pt}
      Category & Products & Coproducts & Limits & Colimits &
      \shortstack{Filtered\\colimits} &
      \shortstack{$\aleph_{1}$-filtered\\colimits}\\
      \hline
      \noalign{\vskip 3pt}
      $n\Herm_{\bbvarepsilon}$
        & $\checkmark$ & $\checkmark$ & $\checkmark$ & $\checkmark$ & $\checkmark$ & $\checkmark$\\[-2pt]
      \levelwiseReference{prop.dag-n-cat.presentability-of-hermitian-flags}
        & & & & & &\\
      \noalign{\vskip 3pt}
      $n\Herm^{\flag}_{\bbvarepsilon}$
        & $\checkmark$ & $\checkmark$ & $\times$ & $\checkmark$ & $\checkmark$ & $\checkmark$\\[-2pt]
      \levelwiseReference{prop.dag-n-cat.products-of-flagged-dagger-categories}
        & & & \levelwiseReference{ex.dag-n-cat.nonlevelwise-limits-and-colimits-of-flags} & & &\\
      \noalign{\vskip 3pt}
      $n\Herm^{\co\flag}_{\bbvarepsilon}$
        & $\checkmark$ & $\checkmark$ & $\checkmark$ & $\times$ & $G_{\leq n}=1$ & $\checkmark$\\[-2pt]
      \levelwiseReference{prop.dag-n-cat.products-of-coflagged-dagger-categories}
        & & & & \levelwiseReference{ex.dag-n-cat.nonlevelwise-limits-and-colimits-of-flags}
        & \levelwiseReference{prop.dag-n-cat.filtered-colimits-of-coflagged-dagger-categories}
        & \levelwiseReference{prop.dag-n-cat.filtered-colimits-of-coflagged-dagger-categories}\\
      \noalign{\vskip 3pt}
      $n\Cat^{\dag}_{\bbvarepsilon}$
        & $\checkmark$ & $\checkmark$ & $G_{\leq n}=1$ & $\times$ & $G_{\leq n}=1$ & $\checkmark$\\[-2pt]
      \levelwiseReference{cor.dag-n-cat.levelwise-products-of-univalent-flags}
        & & & \levelwiseReference{cor.dag-n-cat.preservation-at-the-first-and-last-levels}
        & \levelwiseReference{ex.dag-n-cat.nonlevelwise-colimits}
        & \levelwiseReference{cor.dag-n-cat.levelwise-filtered-colimits-of-univalent-flags}
        & \levelwiseReference{cor.dag-n-cat.levelwise-filtered-colimits-of-univalent-flags}\\
      \noalign{\vskip 3pt}
      \hline
    \end{tabular*}
  \end{center}%
}

\begin{maintheorem}[{\cref{thm.dag-n-cat.presentability-of-univalent-flagged-dagger-categories,prop.dag-n-cat.limits-and-colimits-of-dagger-categories,prop.dag-n-cat.comparison-with-limits-and-colimits}}]\label{main.dag-n-cat.categorical-properties}\label{main.dag-n-cat.levelwise-calculation}
  The following statements hold.
  \begin{enumerate}
    \item The categories
    $n\Herm_{\bbvarepsilon}$,
    $n\Herm^{\flag}_{\bbvarepsilon}$,
    $n\Herm^{\co\flag}_{\bbvarepsilon}$ and
    $n\Cat^{\dag}_{\bbvarepsilon}$ are presentable.
    \item For every small diagram $\calC:I\to n\Cat^{\dag}_{\bbvarepsilon}$, we have natural equivalences
    \begin{align*}
      \lim_{i\in I}\calC(i)
      &\simeq R_{\flag}|_{\co\flag}(\lim_{i\in I}\inc_{\flag}|_{\co\flag}\calC(i)),\\
      \colim_{i\in I}\calC(i)
      &\simeq L_{\co\flag}|_{\flag}(\colim_{i\in I}\inc_{\co\flag}|_{\flag}\calC(i)).
    \end{align*}
    The limit and colimit on the right are computed at each level.
    For $0\leq j\leq n$, the canonical morphisms are
    \begin{align*}
      \ev_{j}(\lim_{i\in I}\calC(i))
      &\to \lim_{i\in I}\ev_{j}\calC(i),\\
      \colim_{i\in I}\ev_{j}\calC(i)
      &\to \ev_{j}(\colim_{i\in I}\calC(i)).
    \end{align*}
    The first is an equivalence for $j=0$ and is $(j-2)$-faithful for $j>0$.
    The second is an equivalence for $j=n$ and is $j$-connective for $j<n$.
    \item For every $0\leq j\leq n$, the evaluation
  $\ev_{j}:n\Cat^{\dag}_{\bbvarepsilon}\to j\Cat^{G_{\leq j}}$
  preserves small $\aleph_{1}$-filtered colimits (\cref{cor.dag-n-cat.levelwise-filtered-colimits-of-univalent-flags}).
  \end{enumerate}
\end{maintheorem}

For a single reversal, the formula for the Hermitian lift of a colimit involves a limit over $BC_{2}$.
This accounts for the appearance of $\aleph_{1}$.
The following table records when limits and colimits are computed at each level for $n\geq 1$.

\par\medskip
\noindent\begin{minipage}{\linewidth}
\setlength{\parindent}{\normalparindent}
  A check mark means that the assertion holds for every choice of reversals.
  A cross means that the assertion fails in general.
  The reference below each category applies to every check mark in its row unless otherwise indicated.
  \levelwiseCalculationTable
\end{minipage}
\par\medskip

\subsection*{\texorpdfstring{Flags without reversals}{Flags without reversals}}
\label{subsec.introduction.comparison}

We consider $\bbvarepsilon=\bbzero$, so that each Hermitian lift agrees with the underlying flag morphism.
Let $n\Cat^{\flag}$ denote the category of flagged $(\infty,n)$-categories of Ayala and Francis \cite[Definition~0.12]{AF}.
We write $\ev_{n}^{\mathrm{AF}}:n\Cat^{\flag}\to n\Cat$ for evaluation at level $n$.

\begin{maintheorem}[{\cref{prop.dag-n-cat.ayala-francis-flags}}]\label{main.dag-n-cat.ayala-francis-flags}
  For $\bbvarepsilon=\bbzero$, we have a natural equivalence over $n\Cat$
  \begin{align*}
    \Phi : n\Herm^{\flag}_{\bbvarepsilon}
    \xrightarrow{\simeq} n\Cat^{\flag},
    \quad
    \calC_{\bullet} \mapsto (\inc_{n}\calC_{j})_{0 \leq j \leq n}.
  \end{align*}
\end{maintheorem}

In this case we have an equivalence $\ev_{n}:n\Cat^{\dag}_{\bbzero}\xrightarrow{\simeq}n\Cat$, and univalentization corresponds under $\Phi$ to $\ev_{n}^{\mathrm{AF}}$ (\cref{cor.dag-n-cat.evaluation-without-reversals,cor.dag-n-cat.no-coordinate-reversals}).

\subsection*{Organization}
\label{subsec.introduction.organization}

In \cref{sec.dag-n-cat} we construct $n$-Hermitian structures and compare the adjacent conditions with the conditions on all intervals.
We construct the levelwise factorization system by induction.
In \cref{sec.dag-n-cat.adjoints} we prove \cref{main.dag-n-cat.adjunctions,main.dag-n-cat.localization}.
In \cref{sec.dag-n-cat.properties} we prove \cref{main.dag-n-cat.categorical-properties}, starting with an inductive proof of presentability.
We prove \cref{main.dag-n-cat.ayala-francis-flags} in \cref{sec.dag-n-cat.ayala-francis}.

In Part II we extend the constructions of \cref{sec.dag-n-cat.adjoints} to two relative orthogonal factorization systems on the category of $n$-Hermitian structures.
We use these factorization systems to characterize the morphisms inverted by the localization of \cref{main.dag-n-cat.localization} as the unitary Dwyer--Kan equivalences.

\subsection*{Notation}
\label{subsec.introduction.notation}

We use the following conventions throughout.
\begin{itemize}
  \item We fix a hierarchy of set-theoretic universes whose objects we call small, large, very large, etc.
  \item We omit the prefix `$\infty$-' when referring to higher categories.
  We call $(\infty,1)$-categories \emph{$1$-categories} (or simply \emph{categories}) and call $(\infty,n)$-categories \emph{$n$-categories}.
  \item We write $\An$ for the category of anima, $n\Cat$ for the category of small $n$-categories and $\widehat{1\Cat}$ for the category of large categories.
  In particular, $0\Cat=\An$.
  \item For a category $\calE$ and $x,y\in\calE$, we write $\Map_{\calE}(x,y)$ for the mapping anima from $x$ to $y$.
  We write $\source,\target:\Fun([1],\calE)\to\calE$ for evaluation at $0$ and $1$, respectively.
  \item For an orthogonal factorization system $(\calL,\calR)$ on $\calE$, write $\Fun([2],\calE)^{\calL,\calR}$ for the full subcategory on the triangles whose consecutive morphisms belong to $\calL$ and $\calR$, respectively.
  By \cite[Proposition~5.2.8.17]{HTT}, restriction to the long edge is an equivalence
  \begin{align*}
    \Fun([2],\calE)^{\calL,\calR}
    \xrightarrow{\simeq}
    \Fun([1],\calE).
  \end{align*}
  Applying $\Fun(\calK,-)$ gives the corresponding equivalence for $\calK$-families of morphisms.
  \item For $n\geq 1$, $\calC\in n\Cat$ and $x,y\in\calC$, we write $\Hom_{\calC}(x,y)\in (n-1)\Cat$ for the Hom $(n-1)$-category.
  \item For every $n \geq 0$, we write the usual adjunction as
  \begin{align}
    \inc_{n+1} :
    n\Cat \rightleftarrows (n+1)\Cat :
    \iota_{n}.
  \end{align}
  \item For every $\calC_{n} \in n\Cat$ and every $0 \leq m < n$, we write
  \begin{align}
    \iota_{m}\calC_{n}
    :=
    \iota_{m}\cdots\iota_{n-1}\calC_{n}
    \in
    m\Cat.
  \end{align}
  For every $\calC_{m} \in m\Cat$ and every $0 \leq m < n$, we write
  \begin{align}
    \inc_{n}\calC_{m}
    :=
    \inc_{n}\cdots \inc_{m+1}\calC_{m}
    \in
    n\Cat.
  \end{align}
  When $m=n$, both composites mean the identity.
  \item All fixed points in this paper are homotopy fixed points. For a group $G$ and a diagram $D:BG\to\calE$, we write $D^{G}:=\lim_{BG}D$ whenever this limit exists.
  If $\calE$ admits $BG$-shaped limits, we denote the counit of $\const_{BG}\dashv\lim_{BG}$ by $\varepsilon$.
  The morphism of the limit cone at $*\in BG$ is
  $\ev_{*}(\varepsilon_{D}) : D^{G} \to D(*)$.
  \item In particular, for an action $BG\to\widehat{1\Cat}$ with value $\calC$, we write $\calC^{G}$ for its limit and
  $(-)_{* \in BG} : \calC^{G} \to \calC$ for evaluation.
  We often write $X_{*}$ for the image of $X\in\calC^{G}$.
  For the trivial action we have $\calC^{G}\simeq\Fun(BG,\calC)$.
  For an $H$-action on $\calC$ and a diagram $D:BG\to\calC^{H}$ admitting a limit, we distinguish two evaluations.
  Evaluating the limit cone at $*\in BG$ gives a morphism $D^{G}\to D(*)$ in $\calC^{H}$.
  Evaluating this arrow at $*\in BH$ gives a morphism in $\calC$.
  \item For a group $G$, let $\operatorname{inv}:BG\to(BG)^{\op}$ fix the unique object and send each $g$ to $(g^{-1})^{\op}$.
  \item Unless otherwise indicated, we fix $n\geq 0$ and a tuple $\bbvarepsilon=(\varepsilon_{1},\cdots,\varepsilon_{n})\in\{0,1\}^{n}$.
  For $0\leq j\leq n$, the subscript $\bbvarepsilon$ in $j\Herm_{\bbvarepsilon}$ and its full subcategories refers to the first $j$ entries $(\varepsilon_{1},\cdots,\varepsilon_{j})$.
  For $j=0$, this is the empty tuple.
  For $n\geq 1$, we write $\bbvarepsilon^{\prime}:=(\varepsilon_{2},\cdots,\varepsilon_{n})\in\{0,1\}^{n-1}$.
  \item The symbol $\varepsilon_{j}\in\{0,1\}$ refers to the choice of reversal in degree $j$.
We write $\varepsilon^{\calC}_{j}$ for the component in degree $j$ of the counit at $\calC_{\bullet}$.
  \item For a morphism $f_{\bullet}$ in $n\Herm_{\bbvarepsilon}$, $f_{j,*}$ denotes the evaluation of $f_{j}$ at $*\in BG_{\leq j}$.
We use the same convention for $\alpha_{j,*}$.
The star in $\ev_{*}(\varepsilon_{\iota_{j}\calC_{j+1}})$ refers to $*\in BG_{j+1}$.
\end{itemize}

\subsection*{Acknowledgement}
\label{subsec.introduction.acknowledgement}

This work was supported by JST SPRING, Grant Number JPMJSP2109.

\subsection*{Use of AI}
\label{subsec.introduction.use-of-ai}

The author used GPT-6 Astra, GPT-6.2 Astra and GPT-6.3 Astra for mathematical discussions and English-language editing, and in organizing and drafting the manuscript.
The author supplied the initial formulations of the definitions and the original proofs of all the propositions.

The author used these tools to review the definitions, check the proofs and help fill any gaps identified during review.
In some cases, the author adopted an alternative proof suggested by these tools after judging it to be more elegant than the original.
In particular, the counterexample in \cref{ex.dag-n-cat.nonlevelwise-colimits} was generated by AI.

The author assumes full responsibility for all mathematical content.

\section{\texorpdfstring{Dagger $n$-categories}{Dagger n-categories}}
\label{sec.dag-n-cat}
\label{sec.dag-n-cat.preliminaries}

In this section, we construct the category of dagger $n$-categories for each choice of coordinate reversals, following \cite[Section~3]{Ferrer}.
We define $n$-Hermitian structures in \cref{subsec.dag-n-cat.hermitian-flags} and the two flag conditions in \cref{subsec.dag-n-cat.univalent-flagged-dagger-categories}.
In \cref{subsec.dag-n-cat.structure-morphisms-on-intervals} we pass from consecutive levels to arbitrary intervals.
In \cref{subsec.dag-n-cat.limits-and-colimits-of-hermitian-flags,subsec.dag-n-cat.orthogonal-factorization-of-flags} we prove presentability of the category of $n$-Hermitian structures, compute limits and colimits at each level and construct the levelwise factorization system.

\subsection{The \texorpdfstring{$C_{2}^{n}$}{C2n}-action on \texorpdfstring{$n\Cat$}{nCat}}
\label{subsec.dag-n-cat.coordinate-reversals}

We recall the notion of an $n$-category in terms of \emph{univalent globular $n$-fold Segal anima} and define the $C_{2}^{n}$-action on the category $n\Cat$ of $n$-categories (\cref{constr.dag-n-cat.globular-segal-model,constr.dag-n-cat.coordinate-reversals}).
For the construction of $n$-Hermitian structures we also need the action on the adjunction $\inc_{n} \dashv \iota_{n-1}$.
For $n \geq 1$, the first $n-1$ reversals act on both sides of the adjunction, and the last reversal acts trivially on $(n-1)\Cat$ (\cref{rem.dag-n-cat.equivariant-inclusion-and-core}).

\begin{construction}\label{constr.dag-n-cat.globular-segal-model}
  Let $n \geq 0$.
  We inductively define the category $n\Cat$ of (\emph{univalent}) \emph{$n$-categories}, together with the adjunction
  \begin{align}
    \inc_{n} : 0\Cat \rightleftarrows n\Cat : \iota_{0}
  \end{align}
  between the \emph{$n$-th inclusion} $\inc_{n}$ and the \emph{$0$-th core} $\iota_{0}$ as follows.

  For $n=0$, we set $0\Cat := \An$ and take the identity adjunction
  \begin{align}
    \inc_{0} := \id :
    0\Cat \rightleftarrows 0\Cat :
    \id =: \iota_{0}.
  \end{align}

  For $n \geq 1$, suppose that the category $(n-1)\Cat$ and the adjunction $\inc_{n-1} \dashv \iota_{0}$ have been defined.
  Then we define the full subcategory
  \begin{align}
    n\Cat \subseteq \Fun(\prism^{\op},(n-1)\Cat)
  \end{align}
  spanned by the objects $X : \prism^{\op} \to (n-1)\Cat$ satisfying the following conditions:
  \begin{description}
    \item[Segal condition] the \emph{Segal morphism} $X_{p} \to X_{1} \times_{X_{0}} \cdots \times_{X_{0}} X_{1}$ is an equivalence in $(n-1)\Cat$ for every $p \geq 2$;
    \item[globularity] the object $X_{0}$ lies in the essential image of the inclusion $\inc_{n-1} : 0\Cat \to (n-1)\Cat$;
    \item[univalence] the functor $X$ is local with respect to the morphism $\inc_{n-1}E^{1} \to \inc_{n-1}E^{0}$ in $\Fun(\prism^{\op},(n-1)\Cat)$, where $E^{k}$ is the ordinary nerve of the indiscrete groupoid with $(k+1)$-objects, regarded as a degreewise discrete simplicial anima.
  \end{description}
  The left and right adjoints in
  \begin{align}
    \inc_{n} :
    0\Cat \rightleftarrows n\Cat :
    \iota_{0}
  \end{align}
  are given by
  \begin{align}
    \inc_{n}
    :=
    \const_{\prism^{\op}}\inc_{n-1}
    ,\quad
    \iota_{0}
    :=
    \iota_{0}(-)_{0}.
  \end{align}
\end{construction}

\begin{remark}\label{rem.dag-n-cat.adjacent-inclusion-and-core}
  We can inductively define the step-by-step adjunction
  \begin{align}
    \inc_{n} :
    (n-1)\Cat \rightleftarrows n\Cat :
    \iota_{n-1}
  \end{align}
  between the \emph{$n$-th inclusion} $\inc_{n}$ and the \emph{$(n-1)$-th core} $\iota_{n-1}$ as follows.

  For $n=1$, \cref{constr.dag-n-cat.globular-segal-model} gives the adjunction
  \begin{align}
    \inc_{1}  :
    0\Cat \rightleftarrows 1\Cat :
    \iota_{0}.
  \end{align}

  For $n\geq 2$, suppose that the adjunction $\inc_{n-1}:(n-2)\Cat\rightleftarrows (n-1)\Cat:\iota_{n-2}$ has been defined.
  Applying $\Fun(\prism^{\op},-)$ gives an adjunction on simplicial objects:
  \begin{align}
    (\inc_{n-1})_{*} :
    \Fun(\prism^{\op},(n-2)\Cat)
    \rightleftarrows \Fun(\prism^{\op},(n-1)\Cat) :
    (\iota_{n-2})_{*}.
  \end{align}
  We verify the restriction to $(n-1)\Cat$ and $n\Cat$ in the last-coordinate description below.
\end{remark}

\begin{remark}\label{rem.dag-n-cat.inclusion-and-core-in-the-last-coordinate}
  In the model $n\Cat\subseteq\Fun(\prism^{n,\op},\An)$ the step-by-step adjunction
  \begin{align}
    \inc_{n} :
    (n-1)\Cat \rightleftarrows n\Cat :
    \iota_{n-1}
  \end{align}
  is given by constant extension and evaluation at $[0]$ in the last coordinate.
  \begin{align}
    (\inc_{n}\calC_{n-1})_{p_{1},\cdots,p_{n}}
    &:=
    (\calC_{n-1})_{p_{1},\cdots,p_{n-1}}, \\
    (\iota_{n-1}\calC_{n})_{p_{1},\cdots,p_{n-1}}
    &:=
    (\calC_{n})_{p_{1},\cdots,p_{n-1},0}.
  \end{align}
  Since $[0]$ is initial in $\prism^{\op}$, constant extension in the last coordinate is left adjoint to evaluation there at $[0]$.
  Both operations preserve the Segal pullbacks in the retained coordinates and preserve constancy on the zero faces required by globularity.
  For univalence in a retained coordinate, let $j\geq 0$ and $X:\prism^{\op}\to j\Cat$.
  For $k=0,1$, we use the natural equivalence
  \begin{align*}
    \Map_{\Fun(\prism^{\op},j\Cat)}(\inc_{j} E^{k},X)
    \simeq
    \Map_{\Fun(\prism^{\op},0\Cat)}(E^{k},\iota_{0} X).
  \end{align*}
  The test on the right evaluates all subsequent coordinates at $[0]$ and is unchanged by either operation.
  In the added coordinate the simplicial anima is constant, hence Segal and complete.
  The adjunction therefore restricts as claimed.
\end{remark}

\begin{lemma}\label{lem.dag-n-cat.presentability-of-n-categories}
  \begin{enumerate}
    \item For every $n \geq 0$, the category $n\Cat$ is an absolute distributor in the sense of \cite[Definition~1.3.3]{LurieGC}, with inclusion $\inc_{n} : 0\Cat \hookrightarrow n\Cat$.
  In particular, $n\Cat$ is presentable.
    \item For $n \geq 1$, the full subcategory $n\Cat \subseteq \Fun(\prism^{\op},(n-1)\Cat)$ is an accessible localization.
    \item Small filtered colimits in $n\Cat$ are computed pointwise in $\Fun(\prism^{n,\op},0\Cat)$.
    In particular, the right adjoint $\iota_{j}:n\Cat\to j\Cat$ preserves small filtered colimits for every $0\leq j\leq n$.
  \end{enumerate}
\end{lemma}

\begin{proof}
  For $n=0$, the assertion follows from \cite[Example~1.3.5]{LurieGC}.
  Let $n \geq 1$ and suppose that $(n-1)\Cat$ is an absolute distributor with inclusion $\inc_{n-1}$.
  By \cref{constr.dag-n-cat.globular-segal-model}, the Segal condition and globularity say precisely that $X : \prism^{\op} \to (n-1)\Cat$ is a Segal space object in this absolute distributor.
  By \cite[Proposition~7.16]{Haugseng}, such an $X$ is complete if and only if it is local with respect to $\inc_{n-1}E^{1} \to \inc_{n-1}E^{0}$.
  Thus $n\Cat$ is the full subcategory of complete Segal space objects in $(n-1)\Cat$.
  By \cite[Proposition~1.3.2 and Corollary~1.3.4]{LurieGC}, it is again an absolute distributor.
  The inclusion of anima is obtained by iterating the constant diagram functor.
  In particular, the inclusion into $\Fun(\prism^{\op},(n-1)\Cat)$ is accessible and reflective by \cite[Remark~1.2.11]{LurieGC}. Its left adjoint exhibits the asserted accessible localization.

  For (3), take the pointwise colimit of a small filtered diagram in $n\Cat$.
  By induction and \cite[Proposition~5.3.3.3]{HTT}, the Segal pullbacks are preserved.
  Since $\inc_{n-1}$ preserves colimits, globularity follows.
  By \cref{rem.dag-n-cat.inclusion-and-core-in-the-last-coordinate}, it remains to check univalence after evaluating the last $n-1$ coordinates at $[0]$.

  For a Segal anima $W$, write $W_{\mathrm{hoequiv}}\subseteq W_{1}$ for the union of the components of equivalences.
  By \cite[Theorem~6.2 and Proposition~6.4]{RezkCSS}, univalence amounts to $W_{0}\to W_{\mathrm{hoequiv}}$ being an equivalence.
  For a filtered diagram $(W^{i})_{i\in I}$ of Segal anima, we have a natural equivalence
  \begin{align*}
    \colim_{i\in I}(W^{i})_{\mathrm{hoequiv}}
    \xrightarrow{\simeq}(\colim_{i\in I}W^{i})_{\mathrm{hoequiv}}.
  \end{align*}
  Thus the pointwise colimit is univalent.
  Since $\iota_{j}$ evaluates the last $n-j$ coordinates at $[0]$, the last assertion follows.
\end{proof}

\begin{construction}\label{constr.dag-n-cat.simplex-reversal}
  We define an involutive automorphism $\rev: \prism \to \prism$ by
  \begin{align}
    [p]
    &\mapsto
    [p], \\
    (\alpha : [p] \to [q])
    &\mapsto
    (\rev(\alpha) : [p] \to [q] : i \mapsto q - \alpha(p-i)).
  \end{align}
  This induces a (strict) $C_{2}$-action
  \begin{align}
    (\prism^{\op},\rev^{\op}) :
    BC_{2} \to 1\Cat.
  \end{align}
\end{construction}

\begin{construction}\label{constr.dag-n-cat.coordinate-reversals}
  Let $n \geq 1$.
  In this construction, $\bbvarepsilon$ ranges over $C_{2}^{n}=\{0,1\}^{n}$.
  We inductively construct the $C_{2}^{n}$-category
  \begin{align}
    (n\Cat,(-)^{\bbvarepsilon\text{-}\op}) :
    BC_{2}^{n} \to \widehat{1\Cat},
  \end{align}
  together with the equivariant adjunction
  \begin{align}
    \inc_{n} :
    \const_{BC_{2}^{n}}0\Cat
    \rightleftarrows
    (n\Cat,(-)^{\bbvarepsilon\text{-}\op}) :
    \iota_{0}
  \end{align}
  between the \emph{$n$-th inclusion} $\inc_{n}$ and the \emph{$0$-th core} $\iota_{0}$ as follows.

  For $n=0$, we set $C_{2}^{0}=1$ and take the identity adjunction
  \begin{align}
    \inc_{0} := \id :
    0\Cat \rightleftarrows 0\Cat :
    \id =: \iota_{0}.
  \end{align}

  For $n\geq 1$, suppose that the $C_{2}^{n-1}$-action $((n-1)\Cat,(-)^{\bbvarepsilon^{\prime}\text{-}\op})$ and the equivariant adjunction $\inc_{n-1} \dashv \iota_{0}$ have been defined.
  To construct the $C_{2}^{n}$-action $(n\Cat,(-)^{\bbvarepsilon\text{-}\op}) : BC_{2}^{n} \to \widehat{1\Cat}$, we first form the composite
  \begin{align}
    BC_{2}^{n}
    =
    BC_{2}\times BC_{2}^{n-1}
    &\xrightarrow{\operatorname{inv}\times\id} (BC_{2})^{\op}\times BC_{2}^{n-1}\notag\\*
    &\xrightarrow{(\prism^{\op},\rev^{\op})^{\op} \times ((n-1)\Cat,(-)^{\bbvarepsilon^{\prime}\text{-}\op})} 1\Cat^{\op}\times\widehat{1\Cat}\notag\\*
    &\xrightarrow{\Fun(-,-)} \widehat{1\Cat}.
  \end{align}
  Its value at $* \in BC_{2}^{n}$ is $\Fun(\prism^{\op},(n-1)\Cat)$.
  Precomposition with $\rev^{\op}$ reverses the Segal spine, fixes $[0]$, and preserves the morphism $E^{1}\to E^{0}$ by reversing the order of the vertices.
  Reversal in a later coordinate preserves the Segal pullbacks and commutes with the inclusions of anima by the equivariant adjunction in dimension $n-1$.
  It therefore preserves the globularity and univalence conditions as well.
  Thus the full subcategory $n\Cat$ inherits the $C_{2}^{n}$-action
  \begin{align}
    (n\Cat,(-)^{\bbvarepsilon\text{-}\op}):
    BC_{2}^{n}\to\widehat{1\Cat}.
  \end{align}
  In the following adjunction the action of the first $C_{2}$ on $(n-1)\Cat$ is trivial.
  On the functor category it is given by precomposition with $\rev^{\op}$.

  Since $[0]$ is initial in $\prism^{\op}$ and fixed by $\rev^{\op}$, the morphisms $[0]\to[p]$ defining the counit are preserved by reversal.
  The unit is the identity.
  Both transformations are natural in the target category, hence also compatible with the remaining action.
  There is thus an equivariant adjunction
  \begin{align}
    \const_{\prism^{\op}} :
    ((n-1)\Cat,(-)^{\bbvarepsilon^{\prime}\text{-}\op}) \rightleftarrows \Fun((\prism^{\op},\rev^{\op}),((n-1)\Cat,(-)^{\bbvarepsilon^{\prime}\text{-}\op})) :
    \ev_{[0]}.
  \end{align}
  Composing this adjunction with $\inc_{n-1} \dashv \iota_{0}$, we obtain an equivariant adjunction
  \begin{align}
    \const_{\prism^{\op}}\inc_{n-1} :
    \const_{BC_{2}^{n}}0\Cat
    \rightleftarrows
    \Fun((\prism^{\op},\rev^{\op}),((n-1)\Cat,(-)^{\bbvarepsilon^{\prime}\text{-}\op})) :
    \iota_{0}\ev_{[0]}.
  \end{align}
  The left adjoint produces the constant $n$-fold simplicial anima, which satisfies all three conditions of \cref{constr.dag-n-cat.globular-segal-model}.
  Thus it induces the desired equivariant adjunction
  \begin{align}
    \inc_{n} :
    \const_{BC_{2}^{n}}0\Cat
    \rightleftarrows
    (n\Cat,(-)^{\bbvarepsilon\text{-}\op}) :
    \iota_{0}.
  \end{align}
\end{construction}

\begin{remark}\label{rem.dag-n-cat.equivariant-inclusion-and-core}
  Let $n \geq 1$.
  There is an equivariant adjunction
  \begin{align}
    \inc_{n} :
    ((n-1)\Cat,(-)^{(\varepsilon_{1},\cdots,\varepsilon_{n-1})\text{-}\op})
    \rightleftarrows
    (n\Cat,(-)^{\bbvarepsilon\text{-}\op}) :
    \iota_{n-1}.
  \end{align}

  For $n=1$, \cref{constr.dag-n-cat.coordinate-reversals} gives the equivariant adjunction
  \begin{align}
    \inc_{1} :=\const_{\prism^{\op}} :
    \const_{BC_{2}}0\Cat \rightleftarrows (1\Cat,\rev^{*}) :
    \ev_{[0]}=:\iota_{0}.
  \end{align}

  For $n\geq 2$, suppose that the equivariant adjunction $\inc_{n-1}:(n-2)\Cat\rightleftarrows (n-1)\Cat:\iota_{n-2}$ has been defined.
  In the first coordinate, precomposition with $\rev^{\op}$ commutes with postcomposition by either adjoint and respects the unit and counit of the adjunction.
  Thus postcomposition gives the following adjunction in $\Fun(BC_{2}^{n},\widehat{1\Cat})$.
  \begin{align*}
    \Fun((\prism^{\op},\rev^{\op}),((n-2)\Cat,(-)^{(\varepsilon_{2},\cdots,\varepsilon_{n-1})\text{-}\op}))
    \rightleftarrows
    \Fun((\prism^{\op},\rev^{\op}),((n-1)\Cat,(-)^{\bbvarepsilon^{\prime}\text{-}\op})).
  \end{align*}
  Here $(\varepsilon_{1},\cdots,\varepsilon_{n})\in C_{2}^{n}$ acts by precomposition with the first reversal to the power $\varepsilon_{1}$ and by the indicated reversals on the values.
  The last factor acts trivially on the left.

  Restricting this adjunction gives the functors described above.
  In the last-coordinate formulas, the unit is the identity, and the counit is induced by the unique morphism $[p_{n}]\to[0]$ in $\prism$.
  This morphism is fixed by $\rev$, so the restricted unit and counit are equivariant as well.
\end{remark}

\begin{notation}\label{not.dag-n-cat.reversal-actions}
  We often suppress the action on a category in our notation.
  For example, we simply write $\prism^{\op}$ for $(\prism^{\op},\rev^{\op})$ and $n\Cat$ for $(n\Cat,(-)^{\bbvarepsilon\text{-}\op})$ if the context is clear.
\end{notation}

\begin{remark}\label{rem.dag-n-cat.reversal-squares-for-inclusion-and-core}
  Let $n \geq 1$.
  Write $\rev_{i}^{*}$ for precomposition by reversal in the $i$-th coordinate.
  The square on the left is for $1\leq i<n$ and the triangle on the right is for the last reversal.
  Both commute in $\Fun(BC_{2}^{n},\widehat{1\Cat})$.
  \begin{align}
    \begin{tikzpicture}[auto,baseline=(current bounding box.center)]
      \node (tl) at (0,1.5) {$(n-1)\Cat$};
      \node (tr) at (4,1.5) {$n\Cat$};
      \node (bl) at (0,0) {$(n-1)\Cat$};
      \node (br) at (4,0) {$n\Cat$};
      \draw[right hook->] ([yshift=2pt]tl.east) to node[above] {$\inc_{n}$} ([yshift=2pt]tr.west);
      \draw[->] ([yshift=-2pt]tr.west) to node[below] {$\iota_{n-1}$} ([yshift=-2pt]tl.east);
      \draw[right hook->] ([yshift=2pt]bl.east) to node[above] {$\inc_{n}$} ([yshift=2pt]br.west);
      \draw[->] ([yshift=-2pt]br.west) to node[below] {$\iota_{n-1}$} ([yshift=-2pt]bl.east);
      \draw[->] (tl) to node[swap] {$\rev_{i}^{*}$} (bl);
      \draw[->] (tr) to node {$\rev_{i}^{*}$} (br);
    \end{tikzpicture}
    \begin{tikzpicture}[auto,baseline=(current bounding box.center)]
      \node (tl) at (0,1.5) {$(n-1)\Cat$};
      \node (tr) at (4,1.5) {$n\Cat$};
      \node (br) at (4,0) {$n\Cat$};
      \draw[right hook->] ([yshift=2pt]tl.east) to node[above] {$\inc_{n}$} ([yshift=2pt]tr.west);
      \draw[->] ([yshift=-2pt]tr.west) to node[below] {$\iota_{n-1}$} ([yshift=-2pt]tl.east);
      \draw[right hook->,shorten <=2pt] ([yshift=2pt]tl.south east) to node[above,pos=0.80] {$\inc_{n}$} ([yshift=2pt]br.north west);
      \draw[->] ([yshift=-2pt]br.north west) to node[below,pos=0.35] {$\iota_{n-1}$} ([yshift=-2pt]tl.south east);
      \draw[->] (tr) to node {$\rev_{n}^{*}$} (br);
    \end{tikzpicture}
  \end{align}
\end{remark}

\subsection{\texorpdfstring{$n$-Hermitian structures}{n-Hermitian structures}}
\label{subsec.dag-n-cat.hermitian-flags}
\label{subsec.dag-n-cat.recall-sections}

We define $n$-Hermitian structures by adjoining one level at a time (\cref{def.dag-n-cat.hermitian-flags}).
At the step from $j$ to $j+1$, the adjunction of \cref{constr.dag-n-cat.transition-adjunction} identifies a morphism in $(j+1)\Cat^{G_{\leq j+1}}$ with a Hermitian lift in $j\Cat^{G_{\leq j}}$ (\cref{rem.dag-n-cat.pullback-description-of-hermitian-flag}).
We also describe the underlying flag morphism obtained by evaluating the fixed point cone at $*\in BG_{j+1}$ (\cref{constr.dag-n-cat.underlying-flags}).

\begin{notation}\label{not.dag-n-cat.reversal-groups}
  Let $1 \leq i,j \leq n$ and $0 \leq k < \ell \leq n$.
  We write
  \begin{align}
    G_{i}
    :=
    \begin{cases}
      C_{2} & (\text{if } \varepsilon_{i} = 1) \\
      1     & (\text{if } \varepsilon_{i} = 0)
    \end{cases},
    \quad
    G_{\leq j} := \prod_{r=1}^{j}G_{r},
    \quad
    G_{k,\ell} := \prod_{r=k+1}^{\ell}G_{r}.
  \end{align}
  By the empty-product convention, we write
  \begin{align}
    G_{0} = G_{\leq 0} := 1,
    \quad
    G_{k,k}:=1.
  \end{align}
  In particular, we have $G_{0,j}=G_{\leq j}$ and $G_{k,k+1}=G_{k+1}$.
\end{notation}

\begin{notation}\label{not.dag-n-cat.homotopy-fixed-point-categories}
  Let $n \geq 0$.
  Let $n\Cat^{G_{\leq n}}$ be the fixed point category of the $G_{\leq n}$-action on $n\Cat$.
\end{notation}

\begin{lemma}\label{lem.dag-n-cat.presentability-of-equivariant-n-categories}
  For every $n \geq 0$, the category $n\Cat^{G_{\leq n}}$ is presentable and the evaluation $(-)_{* \in BG_{\leq n}} : n\Cat^{G_{\leq n}} \to n\Cat$ preserves small limits and colimits.
\end{lemma}

\begin{proof}
  All coordinate reversals are equivalences of presentable categories.
  Thus the action takes values in both $\mathrm{Pr}^{L}$ and $\mathrm{Pr}^{R}$.
  Their inclusions into $\widehat{1\Cat}$ preserve small limits by \cite[Proposition~5.5.3.13 and Theorem~5.5.3.18]{HTT}.
  The limit is therefore presentable and evaluation at the unique object of $BG_{\leq n}$ is both a left and a right adjoint.
\end{proof}

\begin{construction}\label{constr.dag-n-cat.transition-adjunction}
  Let $n \geq 1$.
  We have the adjunction
  \begin{align}
    \const_{BG_{n}} :
    (n-1)\Cat^{G_{\leq n-1}} \rightleftarrows \Fun(BG_{n},(n-1)\Cat^{G_{\leq n-1}}) :
    \lim_{BG_{n}}.
  \end{align}
  Taking fixed points in the adjunction of \cref{rem.dag-n-cat.equivariant-inclusion-and-core} as in \cite[Lemma~2.1.9 (4)]{PartIII} gives the adjunction
  \begin{align}
    \inc_{n} :
    (n-1)\Cat^{G_{\leq n}} \rightleftarrows n\Cat^{G_{\leq n}} :
    \iota_{n-1}.
  \end{align}
  Since $G_{n}$ acts trivially on $(n-1)\Cat$, we identify $(n-1)\Cat^{G_{\leq n}}$ with $\Fun(BG_{n},(n-1)\Cat^{G_{\leq n-1}})$ (see \cite[Lemma~2.1.6]{PartIII}).
  \begin{align}
    (n-1)\Cat^{G_{\leq n}}
    =
    (n-1)\Cat^{G_{\leq n-1} \times G_{n}}
    \simeq
    \Fun(BG_{n},(n-1)\Cat^{G_{\leq n-1}}).
  \end{align}
  Composing the two adjunctions gives
  \begin{align}
    \inc_{n} \const_{BG_{n}} :
    (n-1)\Cat^{G_{\leq n-1}} \rightleftarrows n\Cat^{G_{\leq n}} :
    \lim_{BG_{n}}\iota_{n-1}.
  \end{align}
\end{construction}

\begin{definition}\label{def.dag-n-cat.hermitian-flags}
  Let $n \geq 0$.
  We inductively define the category $n\Herm_{\bbvarepsilon}$ of \emph{$n$-Hermitian structures} and the \emph{evaluation at level $n$} $\ev_{n} : n\Herm_{\bbvarepsilon} \to n\Cat^{G_{\leq n}}$ as follows.

  For $n = 0$, the tuple $\bbvarepsilon$ is empty and we define
  \begin{align}
    0\Herm_{\bbvarepsilon}
    :=
    0\Cat
    ,\quad
    \ev_{0}
    :=
    \id : 0\Herm_{\bbvarepsilon} \to 0\Cat.
  \end{align}

  For $n \geq 1$, suppose that the category $(n-1)\Herm_{\bbvarepsilon}$ and the evaluation $\ev_{n-1} : (n-1)\Herm_{\bbvarepsilon} \to (n-1)\Cat^{G_{\leq n-1}}$ have been defined.
  We define the category $n\Herm_{\bbvarepsilon}$ by the following pullback square in $\widehat{1\Cat}$
  \begin{align}
    \begin{tikzpicture}[auto,baseline=(current bounding box.center)]
      \node (tl) at (0,1.5) {$n\Herm_{\bbvarepsilon}$};
      \node (tr) at (9,1.5) {$\Fun([1],n\Cat^{G_{\leq n}})$};
      \node (bl) at (0,0) {$(n-1)\Herm_{\bbvarepsilon}$};
      \node (bm) at (4,0) {$(n-1)\Cat^{G_{\leq n-1}}$};
      \node (br) at (9,0) {$n\Cat^{G_{\leq n}}$};
      \draw[->] (tl) to node {} (tr);
      \draw[->] (bl) to node {$\ev_{n-1}$} (bm);
      \draw[->] (bm) to node {$\inc_{n}\const_{BG_{n}}$} (br);
      \draw[->] (tl) to node[swap] {} (bl);
      \draw[->] (tr) to node {$\source$} (br);
      \node at (tl.south east) {$\lrcorner$};
    \end{tikzpicture}
  \end{align}
  and the functor $\ev_{n} : n\Herm_{\bbvarepsilon} \to n\Cat^{G_{\leq n}}$ by the composite
  \begin{align}
    \ev_{n}
    :
    n\Herm_{\bbvarepsilon}
    \xrightarrow{\pr} \Fun([1],n\Cat^{G_{\leq n}})
    \xrightarrow{\target} n\Cat^{G_{\leq n}}.
  \end{align}
\end{definition}

\begin{proposition}\label{prop.dag-n-cat.hermitian-flags-as-sections}
  For every $n\geq 0$, let $p_{\bbvarepsilon}:\int_{[n]}{\bullet}\Cat^{G_{\leq\bullet}}\to[n]$ be the coCartesian unstraightening of the diagram $[n]\to\widehat{1\Cat}$ with value $r\Cat^{G_{\leq r}}$ at $r$.
  Its transition functor on $r\to r+1$ is the composite, defined in \cref{constr.dag-n-cat.transition-adjunction},
  \begin{align*}
    r\Cat^{G_{\leq r}}
    \xrightarrow{\const_{BG_{r+1}}}\Fun(BG_{r+1},r\Cat^{G_{\leq r}})
    \simeq r\Cat^{G_{\leq r+1}}
    \xrightarrow{\inc_{r+1}}(r+1)\Cat^{G_{\leq r+1}}.
  \end{align*}
  \begin{enumerate}
    \item The functor $p_{\bbvarepsilon}$ is also a Cartesian fibration.
  Its Cartesian transport along $r \to r+1$ is the right adjoint
  \begin{align*}
    \lim_{BG_{r+1}}\iota_{r} :
    (r+1)\Cat^{G_{\leq r+1}} \to r\Cat^{G_{\leq r}}.
  \end{align*}
    \item There is a natural equivalence with the category of all sections
  \begin{align*}
    n\Herm_{\bbvarepsilon}
      \simeq\Gamma(p_{\bbvarepsilon})
      :=\Fun_{/[n]}([n],\int_{[n]}{\bullet}\Cat^{G_{\leq\bullet}}).
  \end{align*}
  Under this equivalence, restriction to $[r]\subseteq[n]$ takes the first $r+1$ terms of an $n$-Hermitian structure, and evaluation at $r$ takes its $r$-th term.
  \end{enumerate}
\end{proposition}

\begin{proof}
  (1) By \cref{constr.dag-n-cat.transition-adjunction}, each successive transition functor admits the indicated right adjoint.
  Thus every transition functor admits a right adjoint by composition.
  The assertion about Cartesian transport follows from the dual of \cite[Corollary~5.2.2.5]{HTT}.

  (2) For $n=0$, both categories are $0\Cat$.
  For $0\leq r<n$, the restriction $p_{\bbvarepsilon}|_{[r]}$ is the coCartesian unstraightening of the diagram for $(\varepsilon_{1},\cdots,\varepsilon_{r})$.
  An edge of a section over $r\to r+1$ factors through a coCartesian lift with source $\calC_{r}$, followed by a morphism in the fiber $(r+1)\Cat^{G_{\leq r+1}}$
  \begin{align*}
    \alpha_{r+1}^{\sharp} :
    \inc_{r+1}\const_{BG_{r+1}}\calC_{r}\to\calC_{r+1}.
  \end{align*}
  The universal property of the lift identifies sections over this edge, functorially in their endpoints, with such morphisms.
  The edge of the section is coCartesian if and only if $\alpha_{r+1}^{\sharp}$ is an equivalence.
  Taking all sections allows every $\alpha_{r+1}^{\sharp}$.
  Its adjunct is $\alpha_{r}:\calC_{r}\to(\iota_{r}\calC_{r+1})^{G_{r+1}}$ in $r\Cat^{G_{\leq r}}$.
  Equivalently, the same edge factors as $\alpha_{r}$ in the fiber over $r$ followed by a Cartesian lift with target $\calC_{r+1}$.
  Hence the edge is Cartesian if and only if $\alpha_{r}$ is an equivalence.

  In $1\Cat$, the following square is a pushout.
  \begin{align*}
    \begin{tikzpicture}[auto,baseline=(current bounding box.center)]
      \node (tl) at (0,1.5) {$\{r\}$};
      \node (tr) at (4,1.5) {$\{r\to r+1\}$};
      \node (bl) at (0,0) {$[r]$};
      \node (br) at (4,0) {$[r+1]$};
      \draw[right hook->] (tl) to (tr);
      \draw[right hook->] (tl) to (bl);
      \draw[right hook->] (tr) to (br);
      \draw[right hook->] (bl) to (br);
      \node at (br.north west) {$\ulcorner$};
    \end{tikzpicture}
  \end{align*}
  Thus the successive transition functors determine the diagram on $[n]$.
  Gluing sections along their common value at $r$ gives the pullback
  \begin{align*}
    \Gamma(p_{\bbvarepsilon}|_{[r+1]})
    \simeq
    \Gamma(p_{\bbvarepsilon}|_{[r]})
    \times_{(r+1)\Cat^{G_{\leq r+1}}}
    \Fun([1],(r+1)\Cat^{G_{\leq r+1}}).
  \end{align*}
  The two functors to the base are $\inc_{r+1}\const_{BG_{r+1}}\ev_{r}$ and $\source$, and evaluation at $r+1$ is $\target$ on the arrow factor.
  This is the defining pullback of \cref{def.dag-n-cat.hermitian-flags}.
  Induction gives the equivalence and its compatibility with restriction and evaluation.
\end{proof}

\begin{proposition}\label{rem.dag-n-cat.pullback-description-of-hermitian-flag}
  {For every $n \geq 1$, the following square is a pullback in $\widehat{1\Cat}$.
  \begin{align}
    \begin{tikzpicture}[auto,baseline=(current bounding box.center)]
      \node (tl) at (0,1.5) {$n\Herm_{\bbvarepsilon}$};
      \node (tr) at (9,1.5) {$\Fun([1],(n-1)\Cat^{G_{\leq n-1}})$};
      \node (bl) at (0,0) {$(n-1)\Herm_{\bbvarepsilon} \times n\Cat^{G_{\leq n}}$};
      \node (br) at (9,0) {$(n-1)\Cat^{G_{\leq n-1}} \times (n-1)\Cat^{G_{\leq n-1}}$};
      \draw[->] (tl) to node {$(\calC_{\bullet},\alpha_{\bullet}) \mapsto \alpha_{n-1}$} (tr);
      \draw[->] (bl) to node {$\ev_{n-1} \times \lim_{BG_{n}}\iota_{n-1}$} (br);
      \draw[->] (tl) to node[swap] {$(\res^{[n]}_{[n-1]},\ev_{n})$} (bl);
      \draw[->] (tr) to node {$(\source,\target)$} (br);
      \node at (tl.south east) {$\lrcorner$};
    \end{tikzpicture}
  \end{align}}
  Here $\res^{[n]}_{[n-1]}$ denotes restriction of sections along $[n-1]\hookrightarrow[n]$ under the equivalence of \cref{prop.dag-n-cat.hermitian-flags-as-sections}.
  The top functor sends an $n$-Hermitian structure $(\calC_{\bullet},\alpha_{\bullet})$ to its last structure morphism $\alpha_{n-1} : \calC_{n-1} \to (\iota_{n-1}\calC_{n})^{G_{n}}$, the adjunct of $\alpha_{n}^{\sharp}$.
\end{proposition}

\begin{proof}
  The adjunction of \cref{constr.dag-n-cat.transition-adjunction} gives the natural equivalence of mapping anima
  \begin{align}
    \Map_{n\Cat^{G_{\leq n}}}
    (\inc_{n}\const_{BG_{n}}\calC_{n-1},\calC_{n})
    \simeq
    \Map_{(n-1)\Cat^{G_{\leq n-1}}}
    (\calC_{n-1},\lim_{BG_{n}}\iota_{n-1}\calC_{n}).
  \end{align}
  Let $\eta$ be the unit of this adjunction.
  The projection to the arrow category in \cref{def.dag-n-cat.hermitian-flags} gives $\alpha_{n}^{\sharp}$ as a natural transformation of functors from $n\Herm_{\bbvarepsilon}$ to $n\Cat^{G_{\leq n}}$.
  Its adjunct is the composite
  \begin{align*}
    \alpha_{n-1} :
    \calC_{n-1}
    &\xrightarrow{\eta_{\calC_{n-1}}}
    \lim_{BG_{n}}\iota_{n-1}\inc_{n}\const_{BG_{n}}\calC_{n-1}
    \xrightarrow{\lim_{BG_{n}}\iota_{n-1}(\alpha_{n}^{\sharp})}
    \lim_{BG_{n}}\iota_{n-1}\calC_{n}.
  \end{align*}
  Both arrows are natural in the $n$-Hermitian structure $\calC_{\bullet}$, so this composite defines the top functor and gives the indicated commutative square.

  By \cite[Proposition~4.4.2]{RV15}, the adjunction gives an equivalence of comma categories
  \begin{align*}
    (\inc_{n}\const_{BG_{n}}\downarrow\id_{n\Cat^{G_{\leq n}}})
    \simeq
    (\id_{(n-1)\Cat^{G_{\leq n-1}}}\downarrow\lim_{BG_{n}}\iota_{n-1})
  \end{align*}
  over $(n-1)\Cat^{G_{\leq n-1}}\times n\Cat^{G_{\leq n}}$, with the source written first.
  The equivalence in this direction is induced by the unit, hence takes $\alpha_{n}^{\sharp}$ to the composite above.
  Since the endpoint evaluation $(\source,\target)$ is a categorical fibration in the quasi-category model, the two pullbacks in \cite[(4.4.1)]{RV15} compute pullbacks in $\widehat{1\Cat}$.

  Pull back this equivalence along
  \begin{align*}
    \ev_{n-1}\times\id :
    (n-1)\Herm_{\bbvarepsilon}\times n\Cat^{G_{\leq n}}
    \to (n-1)\Cat^{G_{\leq n-1}}\times n\Cat^{G_{\leq n}}.
  \end{align*}
  On the left, the target of the arrow supplies the last factor $\calC_{n}$, so pasting gives the pullback of \cref{def.dag-n-cat.hermitian-flags}.
  On the right, the two endpoints are $\calC_{n-1}$ and $\lim_{BG_{n}}\iota_{n-1}\calC_{n}$.
  Thus the induced functor is the comparison with the asserted pullback.
\end{proof}

\begin{remark}\label{rem.dag-n-cat.adjoint-flag-morphisms}
  An $n$-Hermitian structure consists of objects $\calC_{j} \in j\Cat^{G_{\leq j}}$ for $0 \leq j \leq n$ and an $n$-tuple of morphisms
  \begin{align}
    \alpha_{\bullet}^{\sharp}
    :=
    \{
      (\alpha_{j}^{\sharp} :
      \inc_{j}\const_{BG_{j}}\calC_{j-1} \to \calC_{j})
      \in \Fun([1],j\Cat^{G_{\leq j}})
    \}_{0 < j \leq n}.
  \end{align}
  By \cref{rem.dag-n-cat.pullback-description-of-hermitian-flag}, this tuple corresponds to an $n$-tuple of morphisms
  \begin{align}
    \alpha_{\bullet}
    :=
    \{
      (\alpha_{j} : \calC_{j} \to (\iota_{j}\calC_{j+1})^{G_{j+1}})
      \in \Fun([1],j\Cat^{G_{\leq j}})
    \}_{0 \leq j < n}.
  \end{align}
  We shift the indices so that
  $\alpha_{j}$ is the adjunct of $\alpha_{j+1}^{\sharp}$ for every $0 \leq j < n$.
\end{remark}

\begin{notation}\label{not.dag-n-cat.hermitian-flag-structure-maps}
  We write an $n$-Hermitian structure as $(\calC_{\bullet},\alpha_{\bullet})$ or $(\calC_{\bullet},\alpha^\sharp_{\bullet})$, according to whether we use the lifts $\alpha_{j}$ or their adjuncts $\alpha^\sharp_{j+1}$.
  When the structure morphisms or their sources and targets are understood, we abbreviate this to $\calC_{\bullet}$, $\alpha_{\bullet}$ or $\alpha^\sharp_{\bullet}$.
\end{notation}

\begin{example}\label{ex.dag-n-cat.hermitian-one-and-two-flags}
  For $n=1$, a $1$-Hermitian structure consists of a morphism
  \begin{align}
    \alpha_{1}^{\sharp} :
    \inc_{1}\const_{BG_{1}}\calC_{0} \to \calC_{1}
    \quad \text{in} \quad
    1\Cat^{G_{\leq 1}},
  \end{align}
  where $\calC_{0} \in 0\Cat$ and $\calC_{1} \in 1\Cat^{G_{\leq 1}}$.
  By \cref{rem.dag-n-cat.pullback-description-of-hermitian-flag}, it corresponds to a morphism
  \begin{align}
    \alpha_{0} :
    \calC_{0} \to (\iota_{0}\calC_{1})^{G_{1}}
    \quad \text{in} \quad
    0\Cat.
  \end{align}
\end{example}

\begin{example}\label{ex.dag-n-cat.hermitian-two-flags}
  For $n=2$, a $2$-Hermitian structure consists of a pair of morphisms
  \begin{align}
    \alpha_{1}^{\sharp} :
    \inc_{1}\const_{BG_{1}}\calC_{0} \to \calC_{1}
    \quad &\text{in} \quad
    1\Cat^{G_{\leq 1}}, \\
    \alpha_{2}^{\sharp} :
    \inc_{2}\const_{BG_{2}}\calC_{1} \to \calC_{2}
    \quad &\text{in} \quad
    2\Cat^{G_{\leq 2}},
  \end{align}
  where $\calC_{0} \in 0\Cat$, $\calC_{1} \in 1\Cat^{G_{\leq 1}}$, and $\calC_{2} \in 2\Cat^{G_{\leq 2}}$.
  By \cref{rem.dag-n-cat.pullback-description-of-hermitian-flag}, it corresponds to a pair of morphisms
  \begin{align}
    \alpha_{0} :
    \calC_{0} \to (\iota_{0}\calC_{1})^{G_{1}}
    \quad &\text{in} \quad
    0\Cat, \\
    \alpha_{1} :
    \calC_{1} \to (\iota_{1}\calC_{2})^{G_{2}}
    \quad &\text{in} \quad
    1\Cat^{G_{\leq 1}}.
  \end{align}
\end{example}

\begin{remark}\label{rem.dag-n-cat.restriction-and-evaluation}
  For $0\leq j<n$, let $\Res^{G_{\leq j+1}}_{G_{\leq j}} : (j+1)\Cat^{G_{\leq j+1}} \to (j+1)\Cat^{G_{\leq j}}$ be the restriction functor along the inclusion
  \begin{align}
    G_{\leq j}
    \hookrightarrow
    G_{\leq j+1}
    =
    G_{\leq j} \times G_{j+1} :
    g \mapsto (g,1).
  \end{align}
  Then the equivariance of $\iota_{j}$ gives the following commutative square in $\widehat{1\Cat}$.
  \begin{align}
    \begin{tikzpicture}[auto,baseline=(current bounding box.center)]
      \node (tl) at (0,1.5) {$(j+1)\Cat^{G_{\leq j+1}}$};
      \node (tr) at (6,1.5) {$(j+1)\Cat^{G_{\leq j}}$};
      \node (bl) at (0,0) {$j\Cat^{G_{\leq j+1}} \simeq \Fun(BG_{j+1},j\Cat^{G_{\leq j}})$};
      \node (br) at (6,0) {$j\Cat^{G_{\leq j}}$};
      \draw[->] (tl) to node {$\Res^{G_{\leq j+1}}_{G_{\leq j}}$} (tr);
      \draw[->] (bl) to node {$\ev_{* \in BG_{j+1}}$} (br);
      \draw[->] (tl) to node[swap] {$\iota_{j}$} (bl);
      \draw[->] (tr) to node {$\iota_{j}$} (br);
    \end{tikzpicture}
  \end{align}
\end{remark}

\begin{construction}\label{constr.dag-n-cat.underlying-flags}
  Let $(\calC_{\bullet},\alpha_{\bullet}) \in n\Herm_{\bbvarepsilon}$ and $0\leq j<n$.
  Apply the counit $\varepsilon$ of $\const_{BG_{j+1}}\dashv\lim_{BG_{j+1}}$ to $\iota_{j}\calC_{j+1}$ and evaluate at $*\in BG_{j+1}$.
  Composing with $\alpha_{j}$ gives the \emph{underlying flag morphism} in $j\Cat^{G_{\leq j}}$
  \begin{align}
    \calC_{j}
    \xrightarrow{\alpha_{j}} (\iota_{j}\calC_{j+1})^{G_{j+1}}
    \xrightarrow{\ev_{* \in BG_{j+1}}(\varepsilon_{\iota_{j}\calC_{j+1}})} \ev_{* \in BG_{j+1}}(\iota_{j}\calC_{j+1})
    \simeq \iota_{j}\Res^{G_{\leq j+1}}_{G_{\leq j}}\calC_{j+1}.
  \end{align}
\end{construction}

\begin{lemma}\label{rem.dag-n-cat.factorization-of-underlying-flags}
  Let $(\calC_{\bullet},\alpha_{\bullet})\in n\Herm_{\bbvarepsilon}$ and $0\leq j<n$.
  Under the adjunction $\inc_{j+1}\dashv\iota_{j}$ for $G_{\leq j}$, the underlying flag morphism of $\alpha_{j}$ is the adjunct of $\Res^{G_{\leq j+1}}_{G_{\leq j}}\alpha_{j+1}^{\sharp}$.
\end{lemma}

\begin{proof}
  The adjunction
  \begin{align}
    \inc_{j+1} :
    \Fun(BG_{j+1},j\Cat^{G_{\leq j}})
    \simeq
    j\Cat^{G_{\leq j+1}}
    \rightleftarrows
    (j+1)\Cat^{G_{\leq j+1}} :
    \iota_{j}
  \end{align}
  induces natural equivalences of mapping anima
  \begin{align}
    \Map_{(j+1)\Cat^{G_{\leq j+1}}}(\inc_{j+1}\const_{BG_{j+1}}\calC_{j},\calC_{j+1})
    &\simeq
    \Map_{\Fun(BG_{j+1},j\Cat^{G_{\leq j}})} (\const_{BG_{j+1}}\calC_{j},\iota_{j}\calC_{j+1}) \\
    &\simeq
    \Map_{j\Cat^{G_{\leq j}}}(\calC_{j},(\iota_{j}\calC_{j+1})^{G_{j+1}}).
  \end{align}
  The point $\alpha_{j+1}^{\sharp}$ in the first anima and the point $\alpha_{j}$ in the third anima correspond to the same point in the middle anima.
  By the counit formula for $\const_{BG_{j+1}} \dashv \lim_{BG_{j+1}}$, this point is given by the composite
  \begin{align}
    \const_{BG_{j+1}}\calC_{j}
    \xrightarrow{\const_{BG_{j+1}}\alpha_{j}}
    \const_{BG_{j+1}}(\iota_{j}\calC_{j+1})^{G_{j+1}}
    \xrightarrow{\varepsilon_{\iota_{j}\calC_{j+1}}}
    \iota_{j}\calC_{j+1}.
  \end{align}
  Thus its evaluation at $* \in BG_{j+1}$ is the underlying flag morphism constructed in \cref{constr.dag-n-cat.underlying-flags}.

  By construction, we have the following natural equivalence in $(j+1)\Cat^{G_{\leq j}}$.
  \begin{align}
    \Res^{G_{\leq j+1}}_{G_{\leq j}}(\inc_{j+1}\const_{BG_{j+1}}\calC_{j})
    \simeq
    \inc_{j+1}\calC_{j}.
  \end{align}
  Then the adjunction $\inc_{j+1} : j\Cat^{G_{\leq j}} \rightleftarrows (j+1)\Cat^{G_{\leq j}} : \iota_{j}$ gives natural equivalences
  \begin{align}
    &\Map_{(j+1)\Cat^{G_{\leq j}}}(\Res^{G_{\leq j+1}}_{G_{\leq j}}(\inc_{j+1}\const_{BG_{j+1}}\calC_{j}),\Res^{G_{\leq j+1}}_{G_{\leq j}}\calC_{j+1}) \\
    &\simeq
    \Map_{(j+1)\Cat^{G_{\leq j}}}(\inc_{j+1}\calC_{j},\Res^{G_{\leq j+1}}_{G_{\leq j}}\calC_{j+1}) \\
    &\simeq
    \Map_{j\Cat^{G_{\leq j}}}(\calC_{j},\iota_{j}\Res^{G_{\leq j+1}}_{G_{\leq j}}\calC_{j+1}) \\
    &\simeq
    \Map_{j\Cat^{G_{\leq j}}}(\calC_{j},\ev_{* \in BG_{j+1}}(\iota_{j}\calC_{j+1})).
  \end{align}
  The last equivalence identifies the adjunct of $\Res^{G_{\leq j+1}}_{G_{\leq j}}\alpha_{j+1}^{\sharp}$ with the evaluation of the middle morphism at $*\in BG_{j+1}$.
\end{proof}

\begin{corollary}\label{cor.dag-n-cat.underlying-flag-unit-square}
  Let $(\calC_{\bullet},\alpha_{\bullet})\in n\Herm_{\bbvarepsilon}$ and $0\leq j<n$.
  Let $\eta$ denote the unit of $\inc_{j+1}\dashv\iota_{j}$ on $G_{\leq j}$-fixed points.
  The following square commutes in $j\Cat^{G_{\leq j}}$.

  \begin{align}
    \begin{tikzpicture}[auto,baseline=(current bounding box.center)]
      \node (tl) at (0,1.5) {$\calC_{j}$};
      \node (tr) at (6,1.5) {$(\iota_{j}\calC_{j+1})^{G_{j+1}}$};
      \node (bl) at (0,0) {$\iota_{j}\inc_{j+1}\calC_{j}$};
      \node (br) at (6,0) {$\ev_{* \in BG_{j+1}}(\iota_{j}\calC_{j+1})$};
      \draw[->] (tl) to node {$\alpha_{j}$} (tr);
      \draw[->] (bl) to node {$\iota_{j}(\Res^{G_{\leq j+1}}_{G_{\leq j}}\alpha_{j+1}^{\sharp})$} (br);
      \draw[->] (tl) to node[swap] {$\eta_{\calC_{j}}$} (bl);
      \draw[->] (tr) to node {$\ev_{* \in BG_{j+1}}(\varepsilon_{\iota_{j}\calC_{j+1}})$} (br);
    \end{tikzpicture}
  \end{align}
\end{corollary}

\begin{proof}
  Apply the unit formula for $\inc_{j+1}\dashv\iota_{j}$ to the restricted morphism in \cref{rem.dag-n-cat.factorization-of-underlying-flags}.
\end{proof}

\subsection{\texorpdfstring{Flagged and coflagged $n$-Hermitian structures}{Flagged and coflagged n-Hermitian structures}}
\label{subsec.dag-n-cat.univalent-flagged-dagger-categories}
\label{subsec.dag-n-cat.recall-flag-conditions}

We impose two conditions on an $n$-Hermitian structure.
At level $j$, flaggedness is a connectivity condition on the adjunct $\alpha_{j+1}^{\sharp}$, whereas coflaggedness is a faithfulness condition on $\alpha_{j}$ (\cref{def.dag-n-cat.flagged-and-coflagged-dagger-categories}).
We first recall the relevant factorization systems of \cite{LMGRSW24} and pass to equivariant categories in \cref{lem.dag-n-cat.equivariant-factorization-systems}.
We then show that flaggedness can equivalently be tested on the underlying flag morphisms (\cref{prop.dag-n-cat.connectivity-of-adjacent-adjuncts}).

\begin{definition}\label{def.dag-n-cat.connectivity-and-faithfulness}
  Let $n \geq 0$, and let $f : \calC_{n} \to \calD_{n}$ be a morphism in $n\Cat$.
  \begin{itemize}
    \item $f$ is \emph{essentially surjective on objects} if the morphism
    \begin{align}
      \iota_{0}f : \iota_{0}\calC_{n} \to \iota_{0}\calD_{n}
    \end{align}
    in $0\Cat$ is essentially surjective.
    \item For $d \geq 1$, $f$ is \emph{essentially surjective on $d$-morphisms} if, for every pair of parallel $(d-1)$-morphisms $x,y$, the induced morphism
    \begin{align}
      f_{x,y} : \Hom_{\calC_{n}}(x,y) \to \Hom_{\calD_{n}}(fx,fy)
    \end{align}
    in $\max\{n-d,0\}\Cat$ is essentially surjective on objects.
    \item For $j \geq 0$, $f$ is \emph{$j$-connective} if it is essentially surjective on objects and on $d$-morphisms for every $1 \leq d \leq j$.
    \item For $j \geq 0$, $f$ is \emph{$(j-1)$-faithful} if, for every pair of parallel $j$-morphisms $x,y$, the induced morphism
    \begin{align}
      f_{x,y} : \Hom_{\calC_{n}}(x,y) \to \Hom_{\calD_{n}}(fx,fy)
    \end{align}
    in $\max\{n-j-1,0\}\Cat$ is an equivalence.
  \end{itemize}
  Here all iterated Hom categories are taken with fixed lower-dimensional boundaries.
  Once they lie in $\An$, further Hom objects are path anima.
  In particular, when $n=0$, $j$-connective morphisms are $(j-1)$-connected morphisms of anima, and $(j-1)$-faithful morphisms are $(j-1)$-truncated morphisms of anima.
\end{definition}

\begin{example}\label{ex.dag-n-cat.low-degree-connectivity-and-faithfulness}
  For $n \geq 1$, we record the following low-degree cases of connectivity and faithfulness.
  \begin{itemize}
    \item $f$ is $0$-connective if and only if it is essentially surjective;
    \item $f$ is $1$-connective if and only if it is essentially surjective and $1$-locally essentially surjective;
    \item $f$ is $(-1)$-faithful if and only if it is fully faithful;
    \item $f$ is $0$-faithful if and only if it is $1$-locally fully faithful.
  \end{itemize}
\end{example}

\begin{definition}\label{def.dag-n-cat.equivariant-connectivity-and-faithfulness}
  Let $n,d \geq 0$, and let $f : \calC_{n} \to \calD_{n}$ be a morphism in $n\Cat^{G_{\leq n}}$.
  We say that
  \begin{itemize}
    \item $f$ is $d$-connective if $f_{* \in BG_{\leq n}} : \calC_{n,*} \to \calD_{n,*}$ is $d$-connective in $n\Cat$;
    \item $f$ is $(d-1)$-faithful if $f_{* \in BG_{\leq n}} : \calC_{n,*} \to \calD_{n,*}$ is $(d-1)$-faithful in $n\Cat$.
  \end{itemize}
\end{definition}

\begin{lemma}\label{lem.dag-n-cat.equivariant-factorization-systems}
  For every $n,d \geq 0$, the following statements hold.
  \begin{enumerate}
    \item The $d$-connective morphisms and the $(d-1)$-faithful morphisms form an orthogonal factorization system of small generation on $n\Cat^{G_{\leq n}}$.
    \item Evaluation at $* \in BG_{\leq n}$ preserves and detects both classes and takes this factorization on $n\Cat^{G_{\leq n}}$ to the corresponding factorization on $n\Cat$.
  \end{enumerate}
\end{lemma}

\begin{proof}
  By \cite[Theorem~5.3.7]{LMGRSW24}, the $d$-connective morphisms and the $(d-1)$-faithful morphisms form an orthogonal factorization system on $n\Cat$.\footnote{
    Our $d$-connective morphisms are the $(d-1)$-surjective morphisms of \cite[Definition~5.3.1]{LMGRSW24}.
  }
  Let $\calL$ and $\calR$ be the corresponding wide subcategories of $n\Cat$.
  Since each $\rev_{i}^{*}$ exchanges boundaries or reverses an iterated Hom category, it preserves both classes.
  For $\calA\in\{\calL,\calR\}$, the inclusion $\iota_{0}\Fun([p],\calA)\hookrightarrow\iota_{0}\Fun([p],n\Cat)$ exhibits an invariant union of components.
  Since both classes contain the identities and are closed under composition, these unions are closed under faces and degeneracies.
  Thus the action restricts to $\calL$ and $\calR$.

  This gives a $BG_{\leq n}$-diagram in the category $\mathrm{Fact}$ of \cite[Definition~5.1]{CH21}.
  By \cite[Proposition~5.2]{CH21}, its limit is computed at each vertex of the cospan, giving an orthogonal factorization system
  \begin{align*}
    \calL^{G_{\leq n}} \hookrightarrow n\Cat^{G_{\leq n}} \hookleftarrow \calR^{G_{\leq n}}.
  \end{align*}
  For either choice of $\calA$, the following square is a pullback in $0\Cat$.
  \begin{align*}
    \begin{tikzpicture}[auto,baseline=(current bounding box.center)]
      \node (tl) at (0,1.5) {$\iota_{0}\Fun([1],\calA^{G_{\leq n}})$};
      \node (tr) at (5,1.5) {$\iota_{0}\Fun([1],n\Cat^{G_{\leq n}})$};
      \node (bl) at (0,0) {$\iota_{0}\Fun([1],\calA)$};
      \node (br) at (5,0) {$\iota_{0}\Fun([1],n\Cat)$};
      \draw[right hook->] (tl) to (tr);
      \draw[right hook->] (bl) to (br);
      \draw[->] (tl) to node[swap] {$(-)_{*}$} (bl);
      \draw[->] (tr) to node {$(-)_{*}$} (br);
      \node at (tl.south east) {$\lrcorner$};
    \end{tikzpicture}
  \end{align*}
  Since $\iota_{0}\Fun([1],-)$ preserves limits, the fiber of the top inclusion over $f$ is the limit of a $BG_{\leq n}$-diagram with value the fiber of the bottom inclusion over $f_{*}$.
  This fiber is empty or contractible, so evaluation induces an equivalence on fibers.
  Thus $(-)_{*}$ preserves and detects both classes by \cref{def.dag-n-cat.equivariant-connectivity-and-faithfulness}, and hence preserves the factorization.

  By \cref{lem.dag-n-cat.presentability-of-equivariant-n-categories} and \cite[Theorem~5.5.3.18]{HTT}, evaluation $(-)_{*} : n\Cat^{G_{\leq n}} \to n\Cat$ admits a left adjoint $F_{G_{\leq n}} : n\Cat \to n\Cat^{G_{\leq n}}$.
  Choose a small set $S$ generating the factorization system on $n\Cat$ by \cite[Theorem~5.3.7~(3)]{LMGRSW24}.
  For $s:A\to B$ in $S$ and $f:\calC_{n}\to\calD_{n}$ in $n\Cat^{G_{\leq n}}$, the adjunction gives $s\perp f_{*}$ if and only if $F_{G_{\leq n}}s\perp f$ by \cite[Remark~5.2.8.7]{HTT}.
  Hence $f$ is $(d-1)$-faithful if and only if $f \in F_{G_{\leq n}}(S)^{\perp}$.
  This proves small generation by \cite[Proposition~B.1.14]{LMGRSW24}.
\end{proof}

\begin{lemma}\label{lem.dag-n-cat.transition-adjunction-and-factorization}
  Let $n\geq 1$ and $d\geq 0$.
  In the adjunction
  \begin{align}
    \inc_{n}\const_{BG_{n}} :
    (n-1)\Cat^{G_{\leq n-1}} \rightleftarrows n\Cat^{G_{\leq n}} :
    \lim_{BG_{n}}\iota_{n-1},
  \end{align}
  the left adjoint preserves and detects $d$-connective morphisms and $(d-1)$-faithful morphisms, and the right adjoint preserves $(d-1)$-faithful morphisms.
\end{lemma}

\begin{proof}
  Since $(\inc_{n}\const_{BG_{n}}f)_{*}\simeq\inc_{n}f_{*}$ naturally in $f$, the assertion for the left adjoint follows from \cref{lem.dag-n-cat.equivariant-factorization-systems}~(2) and \cite[Observation~5.3.10]{LMGRSW24}.
  The assertion for the right adjoint follows by orthogonality \cite[Observation~B.1.17]{LMGRSW24}.
\end{proof}

\begin{remark}\label{rem.dag-n-cat.equivariant-small-generation}
  More generally, let a small group $G$ act on a presentable category $\calC$ preserving both classes of an orthogonal factorization system generated by a small set $S$.
  The proof of \cref{lem.dag-n-cat.equivariant-factorization-systems}~(1) and (2) gives a factorization system on $\calC^{G}$ detected by evaluation and generated by $F_{G}(S)$, where $F_{G}\dashv(-)_{*}$.
\end{remark}

\begin{remark}\label{rem.dag-n-cat.fixed-points-do-not-detect-faithfulness}
  The right adjoint in \cref{lem.dag-n-cat.transition-adjunction-and-factorization} need not detect the right class.
  Take $n=1$, $d=0$, and $G_{1}=C_{2}$.
  Let $C_{2}$ act on $C_{2}\times\{0,1\}$ and $C_{2}$ by left translation on the $C_{2}$-factor.
  Applying $\inc_{1}$ to the equivariant projection $C_{2}\times\{0,1\}\to C_{2}$ gives a morphism $f:\calC_{1}\to\calD_{1}$ in $1\Cat^{C_{2}}$.
  Since both underlying categories are discrete, the induced morphism
  \begin{align*}
    \emptyset
    \simeq \Hom_{\calC_{1,*}}((1,0),(1,1))
    \to \Hom_{\calD_{1,*}}(1,1)
    \simeq *
  \end{align*}
  is not an equivalence.
  Thus $f$ is not fully faithful.
  A fixed point would give a path from a point to its translate by the nonidentity element of $C_{2}$.
  Since both actions are free on discrete anima, $(\iota_{0}\calC_{1})^{C_{2}}$ and $(\iota_{0}\calD_{1})^{C_{2}}$ are empty.
  Thus $(\iota_{0}f)^{C_{2}}$ is an equivalence, and hence $(-1)$-truncated.
\end{remark}

\begin{definition}\label{def.dag-n-cat.flagged-and-coflagged-dagger-categories}
  Let $(\calC_{\bullet},\alpha_{\bullet})\in n\Herm_{\bbvarepsilon}$.
  \begin{enumerate}
    \item The $n$-Hermitian structure $\calC_{\bullet}$ is \emph{flagged} if, for every $0\leq j<n$, the adjunct
    \begin{align}
      \alpha_{j+1}^{\sharp} :
      \inc_{j+1}\const_{BG_{j+1}}\calC_{j} \to \calC_{j+1}
    \end{align}
    is $j$-connective in $(j+1)\Cat^{G_{\leq j+1}}$.
    \item The $n$-Hermitian structure $\calC_{\bullet}$ is \emph{coflagged} if, for every $0\leq j<n$, the structure morphism
    \begin{align}
      \alpha_{j} :
      \calC_{j} \to (\iota_{j}\calC_{j+1})^{G_{j+1}}
    \end{align}
    is $(j-1)$-faithful in $j\Cat^{G_{\leq j}}$.
    \item A flagged $n$-Hermitian structure is \emph{univalent} if it is coflagged.
    \item We call an $n$-Hermitian structure which is both flagged and coflagged a \emph{dagger $n$-category}.
  \end{enumerate}
\end{definition}

\begin{notation}\label{not.dag-n-cat.flag-categories}
  We let
  \begin{align}
    n\Herm^{\flag}_{\bbvarepsilon},
    \quad
    n\Herm^{\co\flag}_{\bbvarepsilon},
    \quad
    n\Cat^{\dag}_{\bbvarepsilon}
  \end{align}
  denote the full subcategories of $n\Herm_{\bbvarepsilon}$ spanned by the flagged $n$-Hermitian structures, the coflagged $n$-Hermitian structures, and the dagger $n$-categories, respectively.
\end{notation}

\begin{notation}\label{not.dag-n-cat.zero-flags}
  For $n=0$, both conditions are vacuous and we set
  \begin{align}
    0\Herm_{\bbvarepsilon}
    = 0\Herm^{\flag}_{\bbvarepsilon}
    = 0\Herm^{\co\flag}_{\bbvarepsilon}
    = 0\Cat^{\dag}_{\bbvarepsilon}
    := 0\Cat.
  \end{align}
\end{notation}

\begin{remark}\label{lem.dag-n-cat.recursive-flag-pullbacks}
  For every $n\geq 1$, we have the following pullback squares in $\widehat{1\Cat}$.
  \begin{enumerate}
    \item Restrict the pullback of \cref{def.dag-n-cat.hermitian-flags} to flagged $(n-1)$-Hermitian structures.
    The remaining condition is that $\alpha_{n}^{\sharp}:\inc_{n}\const_{BG_{n}}\calC_{n-1}\to\calC_{n}$ be $(n-1)$-connective.
    \begin{align}
      \begin{tikzpicture}[auto,baseline=(current bounding box.center)]
        \node (tl) at (0,1.5) {$n\Herm^{\flag}_{\bbvarepsilon}$};
        \node (tr) at (9,1.5) {$\Fun([1],n\Cat^{G_{\leq n}})^{(n-1)\text{-connective}}$};
        \node (bl) at (0,0) {$(n-1)\Herm^{\flag}_{\bbvarepsilon}$};
        \node (bm) at (4,0) {$(n-1)\Cat^{G_{\leq n-1}}$};
        \node (br) at (9,0) {$n\Cat^{G_{\leq n}}$};
        \draw[->] (tl) to node {$\calC_{\bullet} \mapsto \alpha_{n}^{\sharp}$} (tr);
        \draw[->] (bl) to node {$\ev_{n-1}$} (bm);
        \draw[->] (bm) to node {$\inc_{n}\const_{BG_{n}}$} (br);
        \draw[->] (tl) to node[swap] {$\res^{[n]}_{[n-1]}$} (bl);
        \draw[->] (tr) to node {$\source$} (br);
        \node at (tl.south east) {$\lrcorner$};
      \end{tikzpicture}
    \end{align}
    \item Restrict the pullback of \cref{rem.dag-n-cat.pullback-description-of-hermitian-flag} to coflagged $(n-1)$-Hermitian structures.
    The remaining condition is that $\alpha_{n-1}:\calC_{n-1}\to(\iota_{n-1}\calC_{n})^{G_{n}}$ be $(n-2)$-faithful.
    \begin{align}
      \begin{tikzpicture}[auto,baseline=(current bounding box.center)]
        \node (tl) at (0,1.5) {$n\Herm^{\co\flag}_{\bbvarepsilon}$};
        \node (tr) at (9,1.5) {$\Fun([1],(n-1)\Cat^{G_{\leq n-1}})^{(n-2)\text{-faithful}}$};
        \node (bl) at (0,0) {$(n-1)\Herm^{\co\flag}_{\bbvarepsilon}\times n\Cat^{G_{\leq n}}$};
        \node (br) at (9,0) {$(n-1)\Cat^{G_{\leq n-1}}\times (n-1)\Cat^{G_{\leq n-1}}$};
        \draw[->] (tl) to node {$\calC_{\bullet} \mapsto \alpha_{n-1}$} (tr);
        \draw[->] (bl) to node {$\ev_{n-1} \times \lim_{BG_{n}}\iota_{n-1}$} (br);
        \draw[->] (tl) to node[swap] {$(\res^{[n]}_{[n-1]},\ev_{n})$} (bl);
        \draw[->] (tr) to node {$(\source,\target)$} (br);
        \node at (tl.south east) {$\lrcorner$};
      \end{tikzpicture}
    \end{align}
  \end{enumerate}
\end{remark}

\begin{lemma}\label{lem.dag-n-cat.connectivity-and-cores}
  For every $0\leq d\leq k<\ell$, the core functor $\iota_{k}:\ell\Cat\to k\Cat$ preserves and detects $d$-connective morphisms.
\end{lemma}

\begin{proof}
  Since $d-1<k$, the functor $\iota_{k}$ preserves $d$-connective morphisms by \cite[Lemma~5.3.11]{LMGRSW24}.
  Conversely, let $f : \calC_{\ell} \to \calD_{\ell}$ be a morphism such that $\iota_{k}f$ is $d$-connective.
  By naturality of the counit of $\inc_{\ell}\dashv\iota_{k}$, the following square commutes in $\ell\Cat$.
  \begin{align}
    \begin{tikzpicture}[auto,baseline=(current bounding box.center)]
      \node (tl) at (0,1.5) {$\inc_{\ell}\iota_{k}\calC_{\ell}$};
      \node (tr) at (4,1.5) {$\calC_{\ell}$};
      \node (bl) at (0,0) {$\inc_{\ell}\iota_{k}\calD_{\ell}$};
      \node (br) at (4,0) {$\calD_{\ell}$};
      \draw[->>] (tl) to node {$\varepsilon_{\calC_{\ell}}$} (tr);
      \draw[->>] (bl) to node {$\varepsilon_{\calD_{\ell}}$} (br);
      \draw[->>] (tl) to node[swap] {$\inc_{\ell}\iota_{k}f$} (bl);
      \draw[->] (tr) to node {$f$} (br);
    \end{tikzpicture}
  \end{align}
  By \cite[Observation~5.3.10]{LMGRSW24}, $\inc_{\ell}\iota_{k}f$ is $d$-connective.
  By \cite[Lemma~5.3.14]{LMGRSW24}, both components of the counit are $k$-connective and hence $d$-connective.
  Thus $f$ is $d$-connective by \cite[Proposition~5.2.8.6~(4)]{HTT}.
\end{proof}

\begin{proposition}\label{prop.dag-n-cat.connectivity-of-adjacent-adjuncts}
  Let $(\calC_{\bullet},\alpha_{\bullet}) \in n\Herm_{\bbvarepsilon}$, and let $0\leq j<n$.
  The following conditions are equivalent.
  \begin{enumerate}
    \item The adjunct
    \begin{align}
      \alpha_{j+1}^{\sharp} :
      \inc_{j+1}\const_{BG_{j+1}}\calC_{j} \to \calC_{j+1}
    \end{align}
    is $j$-connective in $(j+1)\Cat^{G_{\leq j+1}}$.
    \item The underlying flag morphism
    \begin{align}
      \ev_{*\in BG_{j+1}}(\varepsilon_{\iota_{j}\calC_{j+1}})\circ\alpha_{j} :
      \calC_{j} \to \ev_{*\in BG_{j+1}}(\iota_{j}\calC_{j+1})
    \end{align}
    is $j$-connective in $j\Cat^{G_{\leq j}}$.
  \end{enumerate}
\end{proposition}

\begin{proof}
  By \cref{cor.dag-n-cat.underlying-flag-unit-square}, the following square commutes in $j\Cat^{G_{\leq j}}$.
  \begin{align}
    \begin{tikzpicture}[auto,baseline=(current bounding box.center)]
      \node (tl) at (0,1.5) {$\calC_{j}$};
      \node (tr) at (6,1.5) {$(\iota_{j}\calC_{j+1})^{G_{j+1}}$};
      \node (bl) at (0,0) {$\iota_{j}\inc_{j+1}\calC_{j}$};
      \node (br) at (6,0) {$\ev_{* \in BG_{j+1}}(\iota_{j}\calC_{j+1})$};
      \draw[->] (tl) to node {$\alpha_{j}$} (tr);
      \draw[->] (bl) to node {$\iota_{j}(\Res^{G_{\leq j+1}}_{G_{\leq j}}\alpha_{j+1}^{\sharp})$} (br);
      \draw[->] (tl) to node[swap] {$\eta_{\calC_{j}}$} (bl);
      \draw[->] (tr) to node {$\ev_{* \in BG_{j+1}}(\varepsilon_{\iota_{j}\calC_{j+1}})$} (br);
    \end{tikzpicture}
  \end{align}
  Since $\inc_{j+1}$ is fully faithful, the unit $\eta_{\calC_{j}}:\calC_{j}\to\iota_{j}\inc_{j+1}\calC_{j}$ is an equivalence.
  Since evaluation at $*\in BG_{\leq j}$ after restriction is evaluation at $*\in BG_{\leq j+1}$, the functor $\Res$ preserves and detects connectivity.
  By \cref{lem.dag-n-cat.connectivity-and-cores}, the $j$-core functor $\iota_{j}$ also preserves and detects $j$-connectivity.
  Thus the equivalence of the two conditions follows.
\end{proof}

\begin{lemma}\label{lem.dag-n-cat.trivial-reversal-in-a-univalent-flag}
  Let $(\calC_{\bullet},\alpha_{\bullet}) \in n\Cat^{\dag}_{\bbvarepsilon}$.
  For every $0\leq j<n$ such that $\varepsilon_{j+1}=0$, the structure morphism $\alpha_{j}:\calC_{j}\to\iota_{j}\calC_{j+1}$ is an equivalence in $j\Cat^{G_{\leq j}}$.
\end{lemma}

\begin{proof}
  Since $G_{j+1}=1$, the underlying flag morphism of $\alpha_{j}$ is $\alpha_{j}$ itself.
  It is $j$-connective by \cref{prop.dag-n-cat.connectivity-of-adjacent-adjuncts} and $(j-1)$-faithful by coflaggedness.
  The assertion follows from \cref{lem.dag-n-cat.equivariant-factorization-systems}~(1).
\end{proof}

\begin{remark}\label{rem.dag-n-cat.fully-dagger-comparison}
  Suppose that $\bbvarepsilon=\bbone$.
  In an $n$-Hermitian structure $(\calC_{\bullet},\alpha_{\bullet})$, each $\calC_{j}$ is then a \emph{fully-volutive $j$-category} in the sense of \cite[Section~3]{Ferrer}.

  For $j<n$, the morphism $\alpha_{j+1}^{\sharp}$ is a morphism of fully-volutive $(j+1)$-categories with the trivial last anti-involution on its source.
  By \cref{prop.dag-n-cat.connectivity-of-adjacent-adjuncts}, flaggedness is equivalent to essential surjectivity of each underlying flag morphism on morphisms of degrees $0$ through $j$ after evaluation at $*\in BG_{\leq j}$.
  Hence flagged $n$-Hermitian structures for $\bbvarepsilon=\bbone$ agree with the \emph{flagged fully-dagger $n$-categories} of \cite[Definitions~3.1 and~3.3]{Ferrer}.

  For a flagged object, coflaggedness requires that $\alpha_{j}$ induce equivalences on the Hom anima between every pair of parallel $j$-morphisms after forgetting the action.
  This is precisely the univalence condition of \cite[Definition~3.4]{Ferrer}.
\end{remark}

\subsection{The structure morphisms on all intervals}
\label{subsec.dag-n-cat.structure-morphisms-on-intervals}

For $0 \leq k < \ell \leq n$, we construct the Hermitian lift $\alpha_{k,\ell}$ and its adjunct $\alpha_{k,\ell}^{\sharp}$ by composing the structure morphisms on $[k,\ell]$ (\cref{constr.dag-n-cat.interval-flags}).
The two ends of the interval play different roles.
For a flagged object, $\alpha_{k,\ell}^{\sharp}$ is $k$-connective (\cref{prop.dag-n-cat.flagged-on-all-intervals}).
For a coflagged object, $\alpha_{k,\ell}$ is $(\ell-2)$-faithful (\cref{prop.dag-n-cat.faithfulness-on-all-intervals}).
This gives the comparison with the interval conditions of \cite[Section~3]{Ferrer} (\cref{rem.dag-n-cat.coordinate-dagger-comparison}).

\begin{construction}\label{constr.dag-n-cat.interval-flags}
  Let $(\calC_{\bullet},\alpha_{\bullet}) \in n\Herm_{\bbvarepsilon}$.
  For every $0\leq k\leq \ell\leq n$, we construct a morphism
  \begin{align}
    \alpha_{k,\ell} :
    \calC_{k} \to (\iota_{k}\calC_{\ell})^{G_{k,\ell}}
  \end{align}
  in $k\Cat^{G_{\leq k}}$ by induction on the length $\ell-k$ as follows.

  For $\ell-k=0$ and $\ell-k=1$, we set
  \begin{align*}
    \alpha_{k,k}=\id_{\calC_{k}}=\alpha_{k,k}^{\sharp},
    \quad
    \alpha_{k,k+1}=\alpha_{k}:\calC_{k}\to(\iota_{k}\calC_{k+1})^{G_{k+1}}.
  \end{align*}

  For $\ell - k \geq 2$, suppose that the morphisms $\alpha_{a,b}$ have been defined for all $0 \leq a < b \leq n$ with $b - a < \ell - k$.
  We define the morphism $\alpha_{k,\ell}$ in $k\Cat^{G_{\leq k}}$ by the composite
  \begin{align}
    \alpha_{k,\ell} :
    \calC_{k}
    \xrightarrow{\alpha_{k,k+1}} (\iota_{k}\calC_{k+1})^{G_{k+1}}
    \xrightarrow{(\iota_{k}\alpha_{k+1,\ell})^{G_{k+1}}} (\iota_{k}((\iota_{k+1}\calC_{\ell})^{G_{k+1,\ell}}))^{G_{k+1}}
    \simeq (\iota_{k}\calC_{\ell})^{G_{k,\ell}}.
  \end{align}
  Here we use the equivalences
  \begin{align}
    \iota_{k}((\iota_{k+1}\calC_{\ell})^{G_{k+1,\ell}})
    &\simeq
    (\iota_{k}\iota_{k+1}\calC_{\ell})^{G_{k+1,\ell}}
    \simeq
    (\iota_{k}\calC_{\ell})^{G_{k+1,\ell}}, \\
    ((\iota_{k}\calC_{\ell})^{G_{k+1,\ell}})^{G_{k+1}}
    &\simeq
    (\iota_{k}\calC_{\ell})^{G_{k,\ell}}.
  \end{align}
  Since the equivariant right adjoint $\iota_{k}$ preserves limits, the first line is an equivalence in $k\Cat^{G_{\leq k+1}} \simeq \Fun(BG_{k+1},k\Cat^{G_{\leq k}})$.
  The second line is an equivalence in $k\Cat^{G_{\leq k}}$, obtained by taking the limit over $BG_{k+1} \times BG_{k+1,\ell}$.
\end{construction}

\begin{remark}\label{rem.dag-n-cat.factorization-of-flags}
  For every $0 \leq k < k' < \ell \leq n$, the universal property of the limit over $BG_{k,\ell}$ and the same calculation as in \cref{constr.dag-n-cat.interval-flags} give the following factorization.
  \begin{align}
    \begin{tikzpicture}[auto,baseline=(current bounding box.center)]
      \node (tl) at (0,1.5) {$\calC_{k}$};
      \node (tr) at (5,1.5) {$(\iota_{k}\calC_{k'})^{G_{k,k'}} $};
      \node (br) at (5,0) {$(\iota_{k}((\iota_{k'}\calC_{\ell})^{G_{k',\ell}}))^{G_{k,k'}} \simeq (\iota_{k}\calC_{\ell})^{G_{k,\ell}}$};
      \draw[->] (tl) to node {$\alpha_{k,k'}$} (tr);
      \draw[->] (tr) to node {$(\iota_{k}\alpha_{k',\ell})^{G_{k,k'}}$} (br);
      \draw[->] (tl) to node[swap] {$\alpha_{k,\ell}$} (br);
    \end{tikzpicture}
  \end{align}
  These factorizations are compatible with further subdivisions.
  Indeed, under \cref{prop.dag-n-cat.hermitian-flags-as-sections}, restrict the section to $\{k,k',\ell\}\subseteq[n]$.
  Its $2$-simplex gives the comparison of the long edge with the composite.
  Since successive right transports compute the iterated limit of \cref{constr.dag-n-cat.interval-flags}, taking adjuncts for Cartesian transport identifies this comparison with the triangle above.
  Restriction to larger subsets gives the higher compatibilities.
  Equivalently, the passage to adjuncts uses the unit and counit on families as in \cref{rem.dag-n-cat.pullback-description-of-hermitian-flag}.
\end{remark}

\begin{remark}\label{rem.dag-n-cat.interval-restriction-and-evaluation}
  For $0\leq k<\ell\leq n$, let $\Res^{G_{\leq \ell}}_{G_{\leq k}}:\ell\Cat^{G_{\leq \ell}}\to \ell\Cat^{G_{\leq k}}$ be the restriction functor along the inclusion
  \begin{align}
    G_{\leq k}
    \hookrightarrow G_{\leq \ell}
    =
    G_{\leq k} \times G_{k,\ell} :
    g \mapsto (g,1).
  \end{align}
  As in \cref{rem.dag-n-cat.restriction-and-evaluation}, the equivariance of $\iota_{k}$ gives a commutative square in $\widehat{1\Cat}$.
  \begin{align}
    \begin{tikzpicture}[auto,baseline=(current bounding box.center)]
      \node (tl) at (0,1.5) {$\ell\Cat^{G_{\leq \ell}}$};
      \node (tr) at (6,1.5) {$\ell\Cat^{G_{\leq k}}$};
      \node (bl) at (0,0) {$k\Cat^{G_{\leq \ell}} \simeq \Fun(BG_{k,\ell},k\Cat^{G_{\leq k}})$};
      \node (br) at (6,0) {$k\Cat^{G_{\leq k}}$};
      \draw[->] (tl) to node {$\Res^{G_{\leq \ell}}_{G_{\leq k}}$} (tr);
      \draw[->] (bl) to node {$\ev_{* \in BG_{k,\ell}}$} (br);
      \draw[->] (tl) to node[swap] {$\iota_{k}$} (bl);
      \draw[->] (tr) to node {$\iota_{k}$} (br);
    \end{tikzpicture}
  \end{align}
\end{remark}

\begin{construction}\label{constr.dag-n-cat.interval-underlying-flags}
  Let $(\calC_{\bullet},\alpha_{\bullet}) \in n\Herm_{\bbvarepsilon}$ and $0\le k<\ell\le n$.
  The adjunct of $\alpha_{k,\ell}$ is
  \begin{align*}
    \alpha_{k,\ell}^{\sharp}:\inc_{\ell}\const_{BG_{k,\ell}}\calC_{k}\to\calC_{\ell}
    \quad\text{in }\ell\Cat^{G_{\leq \ell}}.
  \end{align*}
  Restricting this arrow to $G_{\leq k}$ and taking its adjunct under $\inc_{\ell}\dashv\iota_{k}$ gives the \emph{underlying flag morphism} on $[k,\ell]$.
  Equivalently, it is the composite of $\alpha_{k,\ell}$ with the component of the limit cone at $*\in BG_{k,\ell}$.
  Let $\eta$ denote the unit of $\inc_{\ell}\dashv\iota_{k}$ on $G_{\leq k}$-fixed points and $\varepsilon$ the counit of $\const_{BG_{k,\ell}}\dashv\lim_{BG_{k,\ell}}$.
  As in \cref{cor.dag-n-cat.underlying-flag-unit-square}, the two formulas for the adjunct give the following commutative square.
  \begin{align}
    \begin{tikzpicture}[auto,baseline=(current bounding box.center)]
      \node (tl) at (0,1.5) {$\calC_{k}$};
      \node (tr) at (6,1.5) {$(\iota_{k}\calC_{\ell})^{G_{k,\ell}}$};
      \node (bl) at (0,0) {$\iota_{k}\inc_{\ell}\calC_{k}$};
      \node (br) at (6,0) {$\ev_{* \in BG_{k,\ell}}(\iota_{k}\calC_{\ell})$};
      \draw[->] (tl) to node {$\alpha_{k,\ell}$} (tr);
      \draw[->] (bl) to node {$\iota_{k}(\Res^{G_{\leq \ell}}_{G_{\leq k}}\alpha_{k,\ell}^{\sharp})$} (br);
      \draw[->] (tl) to node[swap] {$\eta_{\calC_{k}}$} (bl);
      \draw[->] (tr) to node {$\ev_{* \in BG_{k,\ell}}(\varepsilon_{\iota_{k}\calC_{\ell}})$} (br);
    \end{tikzpicture}
  \end{align}
\end{construction}

\begin{example}\label{ex.dag-n-cat.interval-flags-in-dimension-two}
  Let $n=2$, and let $(\calC_{\bullet},\alpha_{\bullet}) \in 2\Herm_{\bbvarepsilon}$.
  Then $G_{\leq 0}=1$, $G_{\leq 1}=G_{1}$, and $G_{\leq 2}=G_{0,2}=G_{1}\times G_{2}$.
  The $2$-Hermitian structure $\calC_{\bullet}$ consists of two morphisms
  \begin{align}
    \alpha_{0,1}
    = \alpha_{0} :
    \calC_{0}
    \to
    (\iota_{0}\calC_{1})^{G_{1}}
    &\quad \text{in} \quad
    0\Cat, \\
    \alpha_{1,2}
    = \alpha_{1} :
    \calC_{1}
    \to
    (\iota_{1}\calC_{2})^{G_{2}}
    &\quad \text{in} \quad
    1\Cat^{G_{\leq 1}}.
  \end{align}
  We construct the Hermitian lift $\alpha_{0,2}$ by composition in $0\Cat$.
  \begin{align}
    \alpha_{0,2}:
    \calC_{0}
    \xrightarrow{\alpha_{0}}(\iota_{0}\calC_{1})^{G_{1}}
    \xrightarrow{(\iota_{0}\alpha_{1})^{G_{1}}}(\iota_{0}((\iota_{1}\calC_{2})^{G_{2}}))^{G_{1}}
    \simeq
    (\iota_{0}\calC_{2})^{G_{1}\times G_{2}}.
  \end{align}
  By \cref{constr.dag-n-cat.interval-underlying-flags}, the two adjacent adjuncts are
  \begin{align}
    \alpha_{0,1}^{\sharp}
    =
    \alpha_{1}^{\sharp} :
    \inc_{1}\const_{BG_{1}}\calC_{0} \to \calC_{1}
    &\quad \text{in} \quad
    1\Cat^{G_{\leq 1}}, \\
    \alpha_{1,2}^{\sharp}
    =
    \alpha_{2}^{\sharp} :
    \inc_{2}\const_{BG_{2}}\calC_{1} \to \calC_{2}
    &\quad \text{in} \quad
    2\Cat^{G_{\leq 2}}.
  \end{align}
  After restriction, these arrows correspond to the underlying flag morphisms
  \begin{align}
    \calC_{0}
    \xrightarrow{\alpha_{0,1}} (\iota_{0}\calC_{1})^{G_{1}}
    \xrightarrow{\ev_{* \in BG_{1}}(\varepsilon_{\iota_{0}\calC_{1}})} \ev_{* \in BG_{1}}(\iota_{0}\calC_{1})
    \simeq
    \iota_{0}\Res^{G_{\leq 1}}_{G_{\leq 0}}\calC_{1}
    &\quad \text{in} \quad
    0\Cat, \\
    \calC_{1}
    \xrightarrow{\alpha_{1,2}} (\iota_{1}\calC_{2})^{G_{2}}
    \xrightarrow{\ev_{* \in BG_{2}}(\varepsilon_{\iota_{1}\calC_{2}})} \ev_{* \in BG_{2}}(\iota_{1}\calC_{2})
    \simeq
    \iota_{1}\Res^{G_{\leq 2}}_{G_{\leq 1}}\calC_{2}
    &\quad \text{in} \quad
    1\Cat^{G_{\leq 1}}.
  \end{align}
  For the interval of length $2$, the adjunct $\alpha_{0,2}^{\sharp}$ of $\alpha_{0,2}$ is given by the composite in $2\Cat^{G_{\leq 2}}$.
  \begin{align}
    \inc_{2}\const_{BG_{0,2}}\calC_{0}
    \simeq
    \inc_{2}\const_{BG_{2}}(\inc_{1}\const_{BG_{1}}\calC_{0})
    \xrightarrow{\inc_{2}\const_{BG_{2}}\alpha_{0,1}^{\sharp}} \inc_{2}\const_{BG_{2}}\calC_{1}
    \xrightarrow{\alpha_{1,2}^{\sharp}} \calC_{2}.
  \end{align}
\end{example}

\begin{proposition}\label{prop.dag-n-cat.flagged-on-all-intervals}
  Let $(\calC_{\bullet},\alpha_{\bullet}) \in n\Herm_{\bbvarepsilon}$.
  The following conditions are equivalent.
  \begin{enumerate}
    \item The $n$-Hermitian structure $\calC_{\bullet}$ is flagged.
    \item For every $0 \leq k < \ell \leq n$, the adjunct
    \begin{align}
      \alpha_{k,\ell}^{\sharp} :
      \inc_{\ell}\const_{BG_{k,\ell}}\calC_{k} \to \calC_{\ell}
    \end{align}
    is $k$-connective in $\ell\Cat^{G_{\leq \ell}}$.
  \end{enumerate}
\end{proposition}

\begin{proof}
  The implication $(2)\Rightarrow(1)$ follows by setting $\ell=k+1$.

  For $(1)\Rightarrow(2)$, we argue by induction on $\ell-k$.
  The case $\ell=k+1$ follows from (1).
  For $\ell-k \geq 2$, the induction hypothesis states that $\alpha_{k,\ell-1}^{\sharp}$ is $k$-connective in $(\ell-1)\Cat^{G_{\leq \ell-1}}$.
  By \cref{lem.dag-n-cat.transition-adjunction-and-factorization}, the left adjoint $\inc_{\ell}\const_{BG_{\ell}}$ preserves this class.
  Thus
  \begin{align}
    \inc_{\ell}\const_{BG_{\ell}}\alpha_{k,\ell-1}^{\sharp} :
    \inc_{\ell}\const_{BG_{\ell}}(\inc_{\ell-1}\const_{BG_{k,\ell-1}}\calC_{k})
    \to \inc_{\ell}\const_{BG_{\ell}}\calC_{\ell-1}
  \end{align}
  is $k$-connective in $\ell\Cat^{G_{\leq \ell}}$.
  By flaggedness, $\alpha_{\ell}^{\sharp}$ is $(\ell-1)$-connective.
  Since $k \leq \ell-1$, it is also $k$-connective.
  Taking the adjuncts in \cref{rem.dag-n-cat.factorization-of-flags} for $k'=\ell-1$, we obtain the following commutative diagram in $\ell\Cat^{G_{\leq \ell}}$.
  \begin{align}
    \begin{tikzpicture}[auto,baseline=(current bounding box.center)]
      \node (tl) at (0,1.5) {$\inc_{\ell}\const_{BG_{k,\ell}}\calC_{k}$};
      \node (tr) at (7,1.5) {$\inc_{\ell}\const_{BG_{\ell}}\calC_{\ell-1}$};
      \node (br) at (7,0) {$\calC_{\ell}$};
      \draw[->>] (tl) to node {$\inc_{\ell}\const_{BG_{\ell}}\alpha_{k,\ell-1}^{\sharp}$} (tr);
      \draw[->>] (tr) to node {$\alpha_{\ell}^{\sharp}$} (br);
      \draw[->] (tl) to node[swap] {$\alpha_{k,\ell}^{\sharp}$} (br);
    \end{tikzpicture}
  \end{align}
  The source of the top arrow is identified using $G_{k,\ell}=G_{k,\ell-1}\times G_{\ell}$ and functoriality of the inclusions.
  The $k$-connective morphisms are closed under composition.
  The diagram therefore shows that $\alpha_{k,\ell}^{\sharp}$ is $k$-connective.
\end{proof}

\begin{proposition}\label{lem.dag-n-cat.connectivity-of-interval-adjuncts}
  For every $(\calC_{\bullet},\alpha_{\bullet}) \in n\Herm_{\bbvarepsilon}$ and $0 \leq k < \ell \leq n$, the following conditions are equivalent.
  \begin{enumerate}
    \item The morphism
    \begin{align}
      \alpha_{k,\ell}^{\sharp} :
      \inc_{\ell}\const_{BG_{k,\ell}}\calC_{k} \to \calC_{\ell}
    \end{align}
    is $k$-connective in $\ell\Cat^{G_{\leq \ell}}$.
    \item The underlying flag morphism
    \begin{align}
      \ev_{* \in BG_{k,\ell}}(\varepsilon_{\iota_{k}\calC_{\ell}}) \alpha_{k,\ell} :
      \calC_{k} \to \ev_{* \in BG_{k,\ell}}(\iota_{k}\calC_{\ell})
    \end{align}
    is $k$-connective in $k\Cat^{G_{\leq k}}$.
  \end{enumerate}
\end{proposition}

\begin{proof}
  By \cref{constr.dag-n-cat.interval-underlying-flags}, we have a natural equivalence in $\Fun([1],k\Cat^{G_{\leq k}})$
  \begin{align}
    \ev_{*\in BG_{k,\ell}}(\varepsilon_{\iota_{k}\calC_{\ell}})\circ\alpha_{k,\ell}
    \simeq
    \iota_{k}(\Res^{G_{\leq \ell}}_{G_{\leq k}}(\alpha_{k,\ell}^{\sharp}))
    \circ\eta_{\calC_{k}}.
  \end{align}
  As in \cref{prop.dag-n-cat.connectivity-of-adjacent-adjuncts}, the unit is an equivalence and restriction preserves and detects connectivity.
  Applying \cref{lem.dag-n-cat.connectivity-and-cores} at the group basepoint gives the assertion.
\end{proof}

\begin{corollary}\label{cor.dag-n-cat.connectivity-of-underlying-flags}
  Let $(\calC_{\bullet},\alpha_{\bullet}) \in n\Herm_{\bbvarepsilon}$.
  The following conditions are equivalent.
  \begin{enumerate}
    \item The $n$-Hermitian structure $\calC_{\bullet}$ is flagged.
    \item For every $0 \leq j < n$, the underlying flag morphism
    \begin{align}
      \ev_{* \in BG_{j+1}}(\varepsilon_{\iota_{j}\calC_{j+1}}) \alpha_{j} :
      \calC_{j} \to \ev_{* \in BG_{j+1}}(\iota_{j}\calC_{j+1})
    \end{align}
    is $j$-connective in $j\Cat^{G_{\leq j}}$.
    \item For every $0 \leq k < \ell \leq n$, the underlying flag morphism
    \begin{align}
      \ev_{* \in BG_{k,\ell}}(\varepsilon_{\iota_{k}\calC_{\ell}}) \alpha_{k,\ell} :
      \calC_{k} \to \ev_{* \in BG_{k,\ell}}(\iota_{k}\calC_{\ell})
    \end{align}
    is $k$-connective in $k\Cat^{G_{\leq k}}$.
  \end{enumerate}
\end{corollary}

\begin{proof}
  Conditions (1) and (2) are equivalent by \cref{prop.dag-n-cat.connectivity-of-adjacent-adjuncts}.
  The equivalence of (1) and (3) follows from \cref{prop.dag-n-cat.flagged-on-all-intervals,lem.dag-n-cat.connectivity-of-interval-adjuncts}.
\end{proof}

\begin{proposition}\label{prop.dag-n-cat.faithfulness-on-all-intervals}
  Let $(\calC_{\bullet},\alpha_{\bullet}) \in n\Herm_{\bbvarepsilon}$.
  The following conditions are equivalent.
  \begin{enumerate}
    \item The $n$-Hermitian structure $\calC_{\bullet}$ is coflagged.
    \item For every $0 \leq k < \ell \leq n$, the morphism
    \begin{align}
      \alpha_{k,\ell} :
      \calC_{k} \to (\iota_{k}\calC_{\ell})^{G_{k,\ell}}
    \end{align}
    is $(\ell-2)$-faithful in $k\Cat^{G_{\leq k}}$.
  \end{enumerate}
\end{proposition}

\begin{proof}
  The implication $(2)\Rightarrow(1)$ follows by setting $\ell=k+1$.

  For $(1)\Rightarrow(2)$, we argue by induction on $\ell-k$.
  The case $\ell=k+1$ follows from (1).
  For $\ell-k \geq 2$, the induction hypothesis states that $\alpha_{k+1,\ell}$ is $(\ell-2)$-faithful in $(k+1)\Cat^{G_{\leq k+1}}$.
  By \cref{lem.dag-n-cat.transition-adjunction-and-factorization}, the right adjoint $\lim_{BG_{k+1}}\iota_{k}$ preserves this class.
  Thus
  \begin{align}
    (\iota_{k}\alpha_{k+1,\ell})^{G_{k+1}} :
    (\iota_{k}\calC_{k+1})^{G_{k+1}}
    \to (\iota_{k}((\iota_{k+1}\calC_{\ell})^{G_{k+1,\ell}}))^{G_{k+1}}
  \end{align}
  is $(\ell-2)$-faithful in $k\Cat^{G_{\leq k}}$.
  By coflaggedness, $\alpha_{k}$ is $(k-1)$-faithful.
  Since $k-1 \leq \ell-2$, iterating Hom shows that it is also $(\ell-2)$-faithful.
  By \cref{rem.dag-n-cat.factorization-of-flags}, we obtain a commutative diagram in $k\Cat^{G_{\leq k}}$.
  \begin{align}
    \begin{tikzpicture}[auto,baseline=(current bounding box.center)]
      \node (tl) at (0,1.5) {$\calC_{k}$};
      \node (tr) at (5,1.5) {$(\iota_{k}\calC_{k+1})^{G_{k+1}}$};
      \node (br) at (5,0) {$(\iota_{k}((\iota_{k+1}\calC_{\ell})^{G_{k+1,\ell}}))^{G_{k+1}} \simeq (\iota_{k}\calC_{\ell})^{G_{k,\ell}}$};
      \draw[right hook->] (tl) to node {$\alpha_{k}$} (tr);
      \draw[->] (tl.south east) to node[swap] {$\alpha_{k,\ell}$} (br);
      \draw[right hook->] (tr) to node {$(\iota_{k}\alpha_{k+1,\ell})^{G_{k+1}}$} (br);
    \end{tikzpicture}
  \end{align}
  The $(\ell-2)$-faithful morphisms are closed under composition.
  The diagram therefore shows that $\alpha_{k,\ell}$ is $(\ell-2)$-faithful.
\end{proof}

\begin{remark}\label{rem.dag-n-cat.coordinate-dagger-comparison}
  For $0\leq k<\ell\leq n$ and the coordinate subgroup $G_{\leq n}\subseteq C_{2}^{n}$, the subgroup supported on the interval $\{k+1,\cdots,\ell\}$ in \cite[Definition~3.6]{Ferrer} is $G_{k,\ell}$.

  The adjacent arrows determine a section over $[n]$ by \cref{prop.dag-n-cat.hermitian-flags-as-sections}. Their composites give the compatible interval lifts of \cref{constr.dag-n-cat.interval-flags}.

  By \cref{cor.dag-n-cat.connectivity-of-underlying-flags}, the underlying flag morphism of a flagged object is essentially surjective through degree $k$ on every interval $[k,\ell]$.
  By \cref{prop.dag-n-cat.faithfulness-on-all-intervals}, such an object is coflagged if and only if all the lifts $\alpha_{k,\ell}$ are $(\ell-2)$-faithful, that is, fully faithful on morphisms of degree at least $\ell$ in the terminology of \cite{Ferrer}.

  This recovers \cite[Statement~3.5]{Ferrer} for $G_{\leq n}=C_{2}^{n}$ and identifies our conditions with the adjacent formulation of \cite[Definition~3.6]{Ferrer} for coordinate subgroups.
  Here the interval lifts are understood with the compatibilities of \cref{rem.dag-n-cat.factorization-of-flags}.
  In particular, we do not choose a separate lift for each subdivision.
\end{remark}

\subsection{Presentability and evaluation of \texorpdfstring{$n$-Hermitian structures}{n-Hermitian structures}}
\label{subsec.dag-n-cat.limits-and-colimits-of-hermitian-flags}

We show that the category of $n$-Hermitian structures is presentable and that each evaluation admits both adjoints.
We compute small limits and colimits at each level using the description by sections (\cref{prop.dag-n-cat.presentability-of-hermitian-flags}).
For limits we use the Hermitian lifts, and for colimits we use their adjuncts (\cref{rem.dag-n-cat.structure-morphisms-of-limits-and-colimits}).

\begin{notation}\label{not.dag-n-cat.evaluation-at-each-level}
  For every $0 \leq j \leq n$, the \emph{evaluation at level $j$} is the composite
  \begin{align}
    \ev_{j} :
    n\Herm_{\bbvarepsilon}
    \to j\Herm_{\bbvarepsilon}
    \xrightarrow{\ev_{j}} j\Cat^{G_{\leq j}} :
    \calC_{\bullet} \mapsto \calC_{j}.
  \end{align}
  The first functor restricts an $n$-Hermitian structure to levels $0,\cdots,j$ and is the identity for $j=n$.
  We use the same notation for the restrictions of this evaluation to $n\Herm^{\flag}_{\bbvarepsilon}$, $n\Herm^{\co\flag}_{\bbvarepsilon}$, and $n\Cat^{\dag}_{\bbvarepsilon}$.
\end{notation}

\begin{proposition}\label{prop.dag-n-cat.presentability-of-hermitian-flags}
  For every $n \geq 0$, the category $n\Herm_{\bbvarepsilon}$ is presentable and small limits and colimits are computed at each level.
\end{proposition}

\begin{proof}
  By \cref{prop.dag-n-cat.hermitian-flags-as-sections}, we have
  \begin{align*}
    n\Herm_{\bbvarepsilon}
    \simeq \Gamma(p_{\bbvarepsilon}),
    \quad
    \ev_{j}\calC_{\bullet}\simeq\calC_{j}.
  \end{align*}
  Since the fibers are presentable by \cref{lem.dag-n-cat.presentability-of-equivariant-n-categories} and the coCartesian transition functors are left adjoints by \cref{constr.dag-n-cat.transition-adjunction}, the functor $p_{\bbvarepsilon}$ is a presentable fibration by \cite[Proposition~5.5.3.3~(2)]{HTT}.
  Since $[n]$ is small, the category of all sections is presentable by \cite[Proposition~5.5.3.17~(1)]{HTT}.

  Apply \cite[Proposition~5.1.2.2]{HTT} to the Cartesian fibration $p_{\bbvarepsilon}$ and to the Cartesian fibration $p_{\bbvarepsilon}^{\op}$.
  Thus small colimits and small limits, respectively, exist and are computed at each level.
  In particular, each $\ev_{j}$ preserves small colimits and is therefore accessible.
  Since it also preserves small limits, it admits both adjoints by \cite[Corollary~5.5.2.9]{HTT}.
\end{proof}

\begin{remark}\label{rem.dag-n-cat.structure-morphisms-of-limits-and-colimits}
  More explicitly, let $(\calC_{\bullet}^{i},\alpha_{\bullet}^{i})_{i\in I}$ be a small diagram in $n\Herm_{\bbvarepsilon}$.
  For $0 \leq j < n$, the adjunct for the colimit and the Hermitian lift for the limit are respectively
  \begin{align}
    \inc_{j+1}\const_{BG_{j+1}}(\colim_{i \in I}\calC_{j}^{i})
    &\simeq \colim_{i \in I}\inc_{j+1}\const_{BG_{j+1}}\calC_{j}^{i}
    \xrightarrow{\colim_{i \in I}\alpha_{j+1}^{\sharp,i}}
    \colim_{i \in I}\calC_{j+1}^{i},\\
    \lim_{i \in I}\calC_{j}^{i}
    &\xrightarrow{\lim_{i \in I}\alpha_{j}^{i}}
    \lim_{i \in I}(\iota_{j}\calC_{j+1}^{i})^{G_{j+1}}
    \simeq (\iota_{j}(\lim_{i \in I}\calC_{j+1}^{i}))^{G_{j+1}}.
  \end{align}
  Indeed, the structure morphisms are natural transformations by the proof of \cref{rem.dag-n-cat.pullback-description-of-hermitian-flag}.
  Apply $\colim_{i\in I}$ to the adjuncts and $\lim_{i\in I}$ to the Hermitian lifts.
  The two comparisons are equivalences by \cref{constr.dag-n-cat.transition-adjunction}, and the resulting morphisms give the structure morphisms by the levelwise computation of \cref{prop.dag-n-cat.presentability-of-hermitian-flags}.
\end{remark}

\subsection{Orthogonal factorization on \texorpdfstring{$n$-Hermitian structures}{n-Hermitian structures}}
\label{subsec.dag-n-cat.orthogonal-factorization-of-flags}

For every $d\geq 0$, we show that the levelwise $d$-connective and levelwise $(d-1)$-faithful morphisms form an orthogonal factorization system on $n$-Hermitian structures (\cref{prop.dag-n-cat.levelwise-factorization-of-hermitian-flags}).
For $d=0$, we show that the essentially surjective and fully faithful factorization restricts to the full subcategories of flagged objects, coflagged objects and dagger $n$-categories (\cref{prop.dag-n-cat.orthogonal-factorization-of-flags}).

\begin{definition}\label{def.dag-n-cat.levelwise-classes}
  Fix $d\geq 0$.
  A morphism in $n\Herm_{\bbvarepsilon}$ is \emph{levelwise $d$-connective} (respectively, \emph{levelwise $(d-1)$-faithful}) if it is so at each level $0\leq j\leq n$.
\end{definition}

\begin{proposition}\label{prop.dag-n-cat.levelwise-factorization-of-hermitian-flags}
  For every $d\geq 0$, the following statements hold.
  \begin{enumerate}
    \item The levelwise $d$-connective and levelwise $(d-1)$-faithful morphisms form an orthogonal factorization system of small generation on $n\Herm_{\bbvarepsilon}$.
    \item For every $0\leq j\leq n$, the evaluation $\ev_{j}$ preserves the factorization.
  \end{enumerate}
\end{proposition}

\begin{proof}
  We first prove (1) and (2) apart from small generation by induction on $n$.
  For $n=0$, the assertion follows from \cref{lem.dag-n-cat.equivariant-factorization-systems}~(1).
  For $n\geq 1$, use the defining pullback of \cref{def.dag-n-cat.hermitian-flags}.
  Equip the arrow category $\Fun([1],n\Cat^{G_{\leq n}})$ with the pointwise factorization system of \cite[Corollary~5.2.8.18]{HTT}.
  In particular, both endpoint evaluations $\source$ and $\target$ preserve the two classes.
  The bottom composite $\inc_{n}\const_{BG_{n}}\ev_{n-1}$ preserves them by induction and \cref{lem.dag-n-cat.transition-adjunction-and-factorization}.
  Thus we may take the pullback in $\mathrm{Fact}$ by \cite[Proposition~5.2]{CH21}.
  In the arrow category the two conditions are tested at both endpoints.
  For a morphism $f_{\bullet}$, the source component is $\inc_{n}\const_{BG_{n}}f_{n-1}$, so the condition there follows from the one on $f_{n-1}$.
  The target component is $f_{n}$.
  For $j=n$, evaluation is the projection to $\Fun([1],n\Cat^{G_{\leq n}})$ followed by $\target$.
  For $j<n$, it is the projection to $(n-1)\Herm_{\bbvarepsilon}$ followed by $\ev_{j}$.
  Thus every evaluation preserves the factorization.

  It remains to prove small generation in (1).
  For every $0 \leq j \leq n$, let $\widetilde{L}_{j}$ be a left adjoint to $\ev_{j}$, which exists by the proof of \cref{prop.dag-n-cat.presentability-of-hermitian-flags}.
  Choose a small set $S_{j}$ of generators of the left class in $j\Cat^{G_{\leq j}}$ by \cref{lem.dag-n-cat.equivariant-factorization-systems}~(1).
  By adjunction, the square of mapping anima expressing $\widetilde{L}_{j}(s) \perp f_{\bullet}$ identifies with the one expressing $s \perp f_{j}$.
  Thus $f_{\bullet}$ belongs to the right class if and only if $f_{j}\in S_{j}^{\perp}$ for every $0\leq j\leq n$.
  Equivalently, $f_{\bullet}$ is right orthogonal to the small set $\bigcup_{j=0}^{n}\widetilde{L}_{j}(S_{j})$.
  Since $n\Herm_{\bbvarepsilon}$ is presentable, the assertion follows from \cite[Proposition~B.1.14]{LMGRSW24}.
\end{proof}

\begin{lemma}\label{lem.dag-n-cat.connectivity-along-fully-faithful-morphisms}
  For $k\geq 0$ and $0\leq r\leq d$, consider a commutative square in $k\Cat^{G_{\leq k}}$
  \begin{align}
    \begin{tikzpicture}[auto,baseline=(current bounding box.center)]
      \node (tl) at (0,1.5) {$\calA$};
      \node (tr) at (3,1.5) {$\calB$};
      \node (bl) at (0,0) {$\calC$};
      \node (br) at (3,0) {$\calD$};
      \draw[right hook->] (tl) to node {$f$} (tr);
      \draw[right hook->] (bl) to node[above] {$m$} (br);
      \draw[->>] (tl) to node[swap] {$e$} (bl);
      \draw[->>] (tr) to node {$g$} (br);
    \end{tikzpicture}
  \end{align}
  in which $f$ is $(r-1)$-faithful and $g$ is $d$-connective.
  \begin{enumerate}
    \item Suppose that $e$ is $r$-connective and $m$ is $(r-1)$-faithful.
    Then $e$ is $d$-connective.
    If $g$ is an equivalence, then so is $e$.
    \item Suppose that $e$ is $d$-connective and $m$ is $(d-1)$-faithful.
    Then $m$ is $(r-1)$-faithful.
  \end{enumerate}
\end{lemma}

\begin{proof}
  Evaluate at $*\in BG_{\leq k}$.
  For every pair of parallel $r$-morphisms $x,y$ in $\calA_{*}$, taking iterated Hom gives the following commutative square.
  \begin{align*}
    \begin{tikzpicture}[auto,baseline=(current bounding box.center)]
      \node (tl) at (0,1.5) {$\Hom_{\calA_{*}}(x,y)$};
      \node (tr) at (6,1.5) {$\Hom_{\calB_{*}}(f_{*}x,f_{*}y)$};
      \node (bl) at (0,0) {$\Hom_{\calC_{*}}(e_{*}x,e_{*}y)$};
      \node (br) at (6,0) {$\Hom_{\calD_{*}}(g_{*}f_{*}x,g_{*}f_{*}y)$};
      \draw[->] (tl) to node {$(f_{*})_{x,y}$} (tr);
      \draw[->] (tl) to node[swap] {$(e_{*})_{x,y}$} (bl);
      \draw[->] (tr) to node {$(g_{*})_{f_{*}x,f_{*}y}$} (br);
      \draw[->] (bl) to node[above] {$(m_{*})_{e_{*}x,e_{*}y}$} (br);
    \end{tikzpicture}
  \end{align*}
  Here we identify the lower right endpoints using $m_{*}e_{*}\simeq g_{*}f_{*}$.
  Since $f$ is $(r-1)$-faithful, the top morphism is an equivalence.

  (1) Since $m$ is $(r-1)$-faithful, the bottom morphism is also an equivalence.
  For $d>r$, the right vertical morphism is $(d-r-1)$-connective, and hence so is the left one.
  Together with the $r$-connectivity of $e$, this proves the assertion by \cref{def.dag-n-cat.connectivity-and-faithfulness}.
  For $d=r$ the assertion is immediate.
  If $g$ is an equivalence, then $(e_{*})_{x,y}$ is an equivalence.
  Thus $e$ is also $(r-1)$-faithful and hence an equivalence by \cref{lem.dag-n-cat.equivariant-factorization-systems}~(1).

  (2) We may assume $d>r$.
  Since $e$ and $g$ are $d$-connective, both vertical morphisms are $(d-r-1)$-connective.
  By right cancellation \cite[Proposition~5.2.8.6~(4)]{HTT}, the bottom morphism is $(d-r-1)$-connective.
  Since $m$ is $(d-1)$-faithful, the bottom morphism is also $(d-r-2)$-faithful by \cref{def.dag-n-cat.connectivity-and-faithfulness}.
  Thus
  \begin{align*}
    (m_{*})_{e_{*}x,e_{*}y} :
    \Hom_{\calC_{*}}(e_{*}x,e_{*}y)
    \xrightarrow{\simeq}
    \Hom_{\calD_{*}}(m_{*}e_{*}x,m_{*}e_{*}y)
  \end{align*}
  by \cref{lem.dag-n-cat.equivariant-factorization-systems}~(1) for the trivial group.

  Every pair of parallel $r$-morphisms in $\calC_{*}$ is equivalent to such a pair $(e_{*}x,e_{*}y)$.
  For $r=0$ this follows from essential surjectivity.
  For $r>0$, first lift the common boundary, a pair of parallel $(r-1)$-morphisms, by induction on $r$.
  After transport along the chosen equivalences of boundaries, lift both $r$-morphisms in the same iterated Hom by essential surjectivity on $r$-morphisms.
  Since transport along equivalences of endpoints preserves the iterated Hom up to equivalence, $m$ is $(r-1)$-faithful.
\end{proof}

We apply \cref{lem.dag-n-cat.connectivity-along-fully-faithful-morphisms}~(1) with $r=0$ in \cref{prop.dag-n-cat.orthogonal-factorization-of-flags} and with $r=j$ at level $j+1$ in \cref{lem.dag-n-cat.coreflection-preserves-unit-conditions}.
In \cref{prop.dag-n-cat.univalentization-preserves-orthogonal-factorization} we apply (2) to the naturality square of the unit with $r=0$ and $d=j$.

\begin{definition}\label{def.dag-n-cat.es-ff-hermitian-flags}
  A morphism in $n\Herm_{\bbvarepsilon}$ is \emph{essentially surjective} (resp. \emph{fully faithful}) if it belongs to the left (resp. right) class of \cref{prop.dag-n-cat.levelwise-factorization-of-hermitian-flags} for $d=0$.
  At level $0$ the two conditions mean an effective epimorphism and a monomorphism of anima, respectively.
\end{definition}

\begin{lemma}\label{lem.dag-n-cat.coflagged-fully-faithful-source}
  Let $m_{\bullet} : (\calI_{\bullet},\gamma_{\bullet}) \to (\calD_{\bullet},\beta_{\bullet})$ be a fully faithful morphism in $n\Herm_{\bbvarepsilon}$.
  If $(\calD_{\bullet},\beta_{\bullet})$ is coflagged, then so is $(\calI_{\bullet},\gamma_{\bullet})$.
\end{lemma}

\begin{proof}
  For every $0\leq j<n$, we have the following commutative square in $j\Cat^{G_{\leq j}}$.
  \begin{align}
    \begin{tikzpicture}[auto,baseline=(current bounding box.center)]
      \node (tl) at (0,1.5) {$\calI_{j}$};
      \node (tr) at (4,1.5) {$(\iota_{j}\calI_{j+1})^{G_{j+1}}$};
      \node (bl) at (0,0) {$\calD_{j}$};
      \node (br) at (4,0) {$(\iota_{j}\calD_{j+1})^{G_{j+1}}$};
      \draw[right hook->] (tl) to node {$\gamma_{j}$} (tr);
      \draw[right hook->] (tl) to node[swap] {$m_{j}$} (bl);
      \draw[right hook->] (tr) to node {$(\iota_{j}m_{j+1})^{G_{j+1}}$} (br);
      \draw[right hook->] (bl) to node[above] {$\beta_{j}$} (br);
    \end{tikzpicture}
  \end{align}
  By \cref{lem.dag-n-cat.transition-adjunction-and-factorization} with $d=0$, $(\iota_{j}m_{j+1})^{G_{j+1}}$ is fully faithful.
  Thus both this morphism and $m_{j}$ are $(j-1)$-faithful.
  Since $\beta_{j}$ is $(j-1)$-faithful, so is $\gamma_{j}$ by cancellation in the right class \cite[Proposition~5.2.8.6~(3)]{HTT}.
\end{proof}

\begin{proposition}\label{prop.dag-n-cat.orthogonal-factorization-of-flags}
  The orthogonal factorization system of essentially surjective and fully faithful morphisms restricts to
  $n\Herm^{\flag}_{\bbvarepsilon}$,
  $n\Herm^{\co\flag}_{\bbvarepsilon}$ and
  $n\Cat^{\dag}_{\bbvarepsilon}$.
\end{proposition}

\begin{proof}
  By \cite[Observation~B.2.1]{LMGRSW24}, for each of the three full subcategories it suffices to show that whenever both endpoints lie in it, the middle term $\calI_{\bullet}$ of the factorization
  \begin{align}
    f_{\bullet} : (\calC_{\bullet},\alpha_{\bullet}) \xrightarrow{e_{\bullet}} (\calI_{\bullet},\gamma_{\bullet})
    \xrightarrow{m_{\bullet}} (\calD_{\bullet},\beta_{\bullet})
  \end{align}
  belongs to the same full subcategory.

  For every $0 \leq j < n$, the adjunct $\gamma_{j+1}^{\sharp}$ is a filler of the following square in $(j+1)\Cat^{G_{\leq j+1}}$.
  \begin{align}
    \begin{tikzpicture}[auto,baseline=(current bounding box.center)]
      \node (tl) at (0,2) {$\inc_{j+1}\const_{BG_{j+1}}\calC_{j}$};
      \node (tm) at (7,2) {$\calC_{j+1}$};
      \node (tr) at (10,2) {$\calI_{j+1}$};
      \node (bl) at (0,0) {$\inc_{j+1}\const_{BG_{j+1}}\calI_{j}$};
      \node (bm) at (7,0) {$\inc_{j+1}\const_{BG_{j+1}}\calD_{j}$};
      \node (br) at (10,0) {$\calD_{j+1}$};
      \draw[->] (tl) to node {$\alpha_{j+1}^{\sharp}$} (tm);
      \draw[->>] (tm) to node {$e_{j+1}$} (tr);
      \draw[->>] (tl) to node[left] {$\inc_{j+1}\const_{BG_{j+1}}e_{j}$} (bl);
      \draw[right hook->] (tr) to node {$m_{j+1}$} (br);
      \draw[right hook->] (bl) to node[below] {$\inc_{j+1}\const_{BG_{j+1}}m_{j}$} (bm);
      \draw[->] (bm) to node[below] {$\beta_{j+1}^{\sharp}$} (br);
      \draw[dashed,->] (bl.north east) to node[pos=0.41,above,inner sep=2pt] {$\gamma_{j+1}^{\sharp}$} (tr.south west);
    \end{tikzpicture}
  \end{align}
  The two triangles and their compatibility with the square for $f_{\bullet}$ are part of the factorization in $n\Herm_{\bbvarepsilon}$.
  By \cref{lem.dag-n-cat.transition-adjunction-and-factorization}, the left vertical morphism is essentially surjective.
  Since the right vertical morphism is fully faithful, the anima of such fillers is contractible.

  By \cref{lem.dag-n-cat.coflagged-fully-faithful-source}, it remains to consider the flagged condition.
  Suppose that $\calC_{\bullet}$ and $\calD_{\bullet}$ are flagged.
  The upper triangle shows that $\gamma_{j+1}^{\sharp}$ is essentially surjective.
  In the lower triangle, $\inc_{j+1}\const_{BG_{j+1}}m_{j}$ is fully faithful by \cref{lem.dag-n-cat.transition-adjunction-and-factorization}.
  Since $\beta_{j+1}^{\sharp}$ is $j$-connective, \cref{lem.dag-n-cat.connectivity-along-fully-faithful-morphisms}~(1) with $r=0$ and $d=j$ shows that $\gamma_{j+1}^{\sharp}$ is $j$-connective.
\end{proof}

\begin{proposition}\label{prop.dag-n-cat.essential-surjectivity-at-level-zero}
  A morphism $f_{\bullet} : (\calC_{\bullet},\alpha_{\bullet})\to(\calD_{\bullet},\beta_{\bullet})$ in $n\Herm^{\flag}_{\bbvarepsilon}$ is essentially surjective if and only if $f_{0}$ is essentially surjective.
\end{proposition}

\begin{proof}
  The forward implication follows from \cref{def.dag-n-cat.es-ff-hermitian-flags}.
  Conversely, suppose that $f_{0}$ is essentially surjective.
  Let $0\leq j<n$ and suppose that $f_{j}$ is essentially surjective.
  We have the following commutative square.
  \begin{align}
    \begin{tikzpicture}[auto,baseline=(current bounding box.center)]
      \node (tl) at (0,1.5) {$\inc_{j+1}\const_{BG_{j+1}}\calC_{j}$};
      \node (tr) at (5,1.5) {$\calC_{j+1}$};
      \node (bl) at (0,0) {$\inc_{j+1}\const_{BG_{j+1}}\calD_{j}$};
      \node (br) at (5,0) {$\calD_{j+1}$};
      \draw[->>] (tl) to node {$\alpha_{j+1}^{\sharp}$} (tr);
      \draw[->>] (tl) to node[swap] {$\inc_{j+1}\const_{BG_{j+1}}f_{j}$} (bl);
      \draw[->] (tr) to node {$f_{j+1}$} (br);
      \draw[->>] (bl) to node[above] {$\beta_{j+1}^{\sharp}$} (br);
    \end{tikzpicture}
  \end{align}
  The left vertical morphism is essentially surjective by \cref{lem.dag-n-cat.transition-adjunction-and-factorization}.
  Since $\beta_{j+1}^{\sharp}$ is $j$-connective, the composite through the lower left corner is essentially surjective.
  Hence so is $f_{j+1}$.
  The assertion follows by induction.
\end{proof}

\begin{remark}\label{rem.dag-n-cat.univalent-target-and-flagged-source}
  In \cref{lem.dag-n-cat.coflagged-fully-faithful-source}, even if the target is a dagger $n$-category, the source need not be flagged.
  In dimension one the unique morphism from the $1$-Hermitian structure $\varnothing\to *$ to the terminal $1$-Hermitian structure is levelwise fully faithful, although $\varnothing\to *$ misses the unique object at level one.
  If the source is already flagged, \cref{lem.dag-n-cat.coflagged-fully-faithful-source} does give univalence.
\end{remark}

\section{Univalentization and Hermitian Completion}\label{sec.dag-n-cat.adjoints}

In this section, we construct the reflection onto coflagged objects and the coreflection onto flagged objects.
Their restrictions give univalentization and Hermitian completion, respectively (\cref{thm.dag-n-cat.univalentization-adjunction,thm.dag-n-cat.hermitian-completion-adjunction}).
We construct the two adjoints directly by descending and ascending induction, as suggested by the image factorizations in dimension one \cite[Section~4]{PartIII} (\cref{subsec.dag-n-cat.univalentization,subsec.dag-n-cat.hermitian-completion}).
We compare the resulting factorizations with the essentially surjective and fully faithful factorization in \cref{subsec.dag-n-cat.unitary-images}.
We then prove that the two constructions commute and describe the resulting localization (\cref{subsec.dag-n-cat.commutation,subsec.dag-n-cat.unit-localization}).

\subsection{Univalentization}\label{subsec.dag-n-cat.univalentization}

For $n=1$, the coflagged reflection replaces $\calC_{0}$ by the image of $\alpha_{0}$ in $(\iota_{0}\calC_{1})^{G_{1}}$.
In higher dimensions we keep $\calC_{n}$ fixed and descend one level at a time.
Once $(L_{\co\flag}\calC)_{j+1}$ has been constructed, we factor the induced morphism $\calC_{j} \to (\iota_{j}(L_{\co\flag}\calC)_{j+1})^{G_{j+1}}$ (\cref{constr.dag-n-cat.coflagged-reflection}).
The restriction to flagged objects is the adjunction of \cref{thm.dag-n-cat.univalentization-adjunction}.

\begin{construction}\label{constr.dag-n-cat.coflagged-reflection}
  For $n=0$, take $L_{\co\flag}=\id_{0\Cat}$ and $\eta^{\calC}_{0}=\id_{\calC_{0}}$ for every $\calC_{0}\in 0\Cat$.
  Suppose that $n\geq 1$.
  Let $(\calC_{\bullet},\alpha_{\bullet})\in n\Herm_{\bbvarepsilon}$.
  By descending induction we construct a coflagged object $((L_{\co\flag}\calC)_{\bullet},\alpha^{L}_{\bullet})$ and a morphism $\eta^{\calC}_{\bullet}:\calC_{\bullet}\to (L_{\co\flag}\calC)_{\bullet}$ in $n\Herm_{\bbvarepsilon}$.
  For $j = n$, we first set
  \begin{align}
    (L_{\co\flag}\calC)_{n}
    :=
    \calC_{n}
    ,\quad
    \eta^{\calC}_{n} := \id :
    \calC_{n} \to (L_{\co\flag}\calC)_{n}.
  \end{align}
  For $0 \leq j < n$, suppose that $(L_{\co\flag}\calC)_{j+1}$ and $\eta^{\calC}_{j+1}$ have been constructed.
  Factor $(\iota_{j}\eta^{\calC}_{j+1})^{G_{j+1}}\alpha_{j}$ as $\alpha^{L}_{j}\eta^{\calC}_{j}$ in $j\Cat^{G_{\leq j}}$.
  \begin{align}
    \begin{tikzpicture}[auto,baseline=(current bounding box.center)]
      \node (tl) at (0,1.5) {$\calC_{j}$};
      \node (tr) at (5,1.5) {$(L_{\co\flag}\calC)_{j}$};
      \node (bl) at (0,0) {$(\iota_{j}\calC_{j+1})^{G_{j+1}}$};
      \node (br) at (5,0) {$(\iota_{j}(L_{\co\flag}\calC)_{j+1})^{G_{j+1}}$};
      \draw[->>] (tl) to node {$\eta^{\calC}_{j}$} (tr);
      \draw[->] (bl) to node {$(\iota_{j}\eta^{\calC}_{j+1})^{G_{j+1}}$} (br);
      \draw[->] (tl) to node[swap] {$\alpha_{j}$} (bl);
      \draw[right hook->] (tr) to node {$\alpha^{L}_{j}$} (br);
    \end{tikzpicture}
  \end{align}
  Here $\eta^{\calC}_{j}$ is $j$-connective and $\alpha^{L}_{j}$ is $(j-1)$-faithful.
  The morphisms $\alpha^{L}_{j}$ are the structure morphisms of $(L_{\co\flag}\calC)_{\bullet}$, so this $n$-Hermitian structure is coflagged.
  The factorizations are functorial by \cref{lem.dag-n-cat.equivariant-factorization-systems}~(1) and \cite[Proposition~5.2.8.17]{HTT}.
  Thus $\eta^{\calC}_{\bullet}$ is natural in $\calC_{\bullet}$ and the construction defines a functor
  \begin{align}
    L_{\co\flag} :
    n\Herm_{\bbvarepsilon}
    \to n\Herm^{\co\flag}_{\bbvarepsilon}.
  \end{align}
\end{construction}

\begin{lemma}\label{lem.dag-n-cat.mapping-anima-into-coflagged-objects}
  Let $p:\calA\to[n]$ be the coCartesian fibration classified by the left adjoints in the following chain of adjunctions between locally small categories.
  \begin{align*}
    F_{j}:\calA_{j}\rightleftarrows\calA_{j+1}:U_{j},
    \quad 0\leq j<n.
  \end{align*}
  Write $\Gamma(p)$ for the category of all sections and $\ev_{n}:\Gamma(p)\to\calA_{n}$ for restriction to $\{n\}$.
  Let $f_{\bullet}:(\calC_{\bullet},\alpha_{\bullet})\to(\calD_{\bullet},\beta_{\bullet})$ be a morphism in $\Gamma(p)$ and let $(\calE_{\bullet},\gamma_{\bullet})\in\Gamma(p)$.
  For every $0\leq j<n$, write the structure morphisms as
  \begin{align*}
    \alpha_{j}:\calC_{j}\to U_{j}\calC_{j+1},\quad
    \beta_{j}:\calD_{j}\to U_{j}\calD_{j+1},\quad
    \gamma_{j}:\calE_{j}\to U_{j}\calE_{j+1}.
  \end{align*}
  Suppose that $f_{j}\perp\gamma_{j}$ in $\calA_{j}$ for every $0\leq j<n$.
  Then the following square is a pullback in $0\Cat$.
  \begin{align*}
    \begin{tikzpicture}[auto,baseline=(current bounding box.center)]
      \node (tl) at (0,1.5) {$\Map_{\Gamma(p)}(\calD_{\bullet},\calE_{\bullet})$};
      \node (tr) at (6,1.5) {$\Map_{\Gamma(p)}(\calC_{\bullet},\calE_{\bullet})$};
      \node (bl) at (0,0) {$\Map_{\calA_{n}}(\calD_{n},\calE_{n})$};
      \node (br) at (6,0) {$\Map_{\calA_{n}}(\calC_{n},\calE_{n})$};
      \draw[->] (tl) to node {$f_{\bullet}^{*}$} (tr);
      \draw[->] (bl) to node {$f_{n}^{*}$} (br);
      \draw[->] (tl) to node[swap] {$\ev_{n}$} (bl);
      \draw[->] (tr) to node {$\ev_{n}$} (br);
      \node at (tl.south east) {$\lrcorner$};
    \end{tikzpicture}
  \end{align*}
\end{lemma}

\begin{proof}
  Let $0\leq j<n$.
  The interval $[j,n]$ is the pushout of $[j,j+1]$ and $[j+1,n]$ along $\{j+1\}$ in $1\Cat$.
  Restricting sections and using Cartesian transport along $j\to j+1$ gives a natural equivalence
  \begin{align*}
    \Gamma(p|_{[j,n]})
    \simeq
    \Fun([1],\calA_{j})
    \mathop{\times}_{\target,\,\calA_{j},\,U_{j}\ev_{j+1}}
    \Gamma(p|_{[j+1,n]}).
  \end{align*}
  For $(\calX_{\bullet},\lambda_{\bullet})\in\Gamma(p)$, taking mapping anima gives the following pullback in $0\Cat$.
  \begin{align*}
    \begin{tikzpicture}[auto,baseline=(current bounding box.center)]
      \node (tl) at (0,1.5) {$\Map_{\Gamma(p|_{[j,n]})}(\calX_{\bullet},\calE_{\bullet})$};
      \node (tr) at (8,1.5) {$\Map_{\calA_{j}}(\calX_{j},\calE_{j})$};
      \node (bl) at (0,0) {$\Map_{\Gamma(p|_{[j+1,n]})}(\calX_{\bullet},\calE_{\bullet})$};
      \node (br) at (8,0) {$\Map_{\calA_{j}}(\calX_{j},U_{j}\calE_{j+1})$};
      \draw[->] (tl) to node {$\ev_{j}$} (tr);
      \draw[->] (bl) to node {$g_{\bullet}\mapsto U_{j}(g_{j+1})\lambda_{j}$} (br);
      \draw[->] (tl) to node[swap] {$\res$} (bl);
      \draw[->] (tr) to node {$(\gamma_{j})_{*}$} (br);
      \node at (tl.south east) {$\lrcorner$};
    \end{tikzpicture}
  \end{align*}
  Fix $g_{\bullet}:\calD_{\bullet}\to\calE_{\bullet}$ over $[j+1,n]$.
  Since $\beta_{j}f_{j}\simeq U_{j}(f_{j+1})\alpha_{j}$, precomposition with $f_{\bullet}$ induces on the fibers over $g_{\bullet}$ and $g_{\bullet}f_{\bullet}$ the morphism
  \begin{align*}
    f_{j}^{*}:
    \operatorname{fib}_{U_{j}(g_{j+1})\beta_{j}}((\gamma_{j})_{*})
    \xrightarrow{\simeq}
    \operatorname{fib}_{U_{j}(g_{j+1}f_{j+1})\alpha_{j}}((\gamma_{j})_{*}).
  \end{align*}
  This is an equivalence by taking the fiber of the orthogonality square for $f_{j}\perp\gamma_{j}$ over $U_{j}(g_{j+1})\beta_{j}$.
  Thus precomposition and restriction form a pullback, since this holds for every $g_{\bullet}$.
  Pasting over $0\leq j<n$ gives the assertion.
  For $n=0$ the vertical morphisms are identities.
\end{proof}

\begin{corollary}\label{cor.dag-n-cat.mapping-anima-into-coflagged-objects}
  Let $f_{\bullet}:(\calC_{\bullet},\alpha_{\bullet})\to(\calD_{\bullet},\beta_{\bullet})$ be a morphism in $n\Herm_{\bbvarepsilon}$ and let $(\calE_{\bullet},\gamma_{\bullet})\in n\Herm_{\bbvarepsilon}$.
  Suppose that $f_{j}\perp\gamma_{j}$ in $j\Cat^{G_{\leq j}}$ for every $0\leq j<n$.
  Then the following square is a pullback in $0\Cat$.
  \begin{align*}
    \begin{tikzpicture}[auto,baseline=(current bounding box.center)]
      \node (tl) at (0,1.5) {$\Map_{n\Herm_{\bbvarepsilon}}(\calD_{\bullet},\calE_{\bullet})$};
      \node (tr) at (6,1.5) {$\Map_{n\Herm_{\bbvarepsilon}}(\calC_{\bullet},\calE_{\bullet})$};
      \node (bl) at (0,0) {$\Map_{n\Cat^{G_{\leq n}}}(\calD_{n},\calE_{n})$};
      \node (br) at (6,0) {$\Map_{n\Cat^{G_{\leq n}}}(\calC_{n},\calE_{n})$};
      \draw[->] (tl) to node {$f_{\bullet}^{*}$} (tr);
      \draw[->] (bl) to node {$f_{n}^{*}$} (br);
      \draw[->] (tl) to node[swap] {$\ev_{n}$} (bl);
      \draw[->] (tr) to node {$\ev_{n}$} (br);
      \node at (tl.south east) {$\lrcorner$};
    \end{tikzpicture}
  \end{align*}
\end{corollary}

\begin{proof}
  Apply \cref{lem.dag-n-cat.mapping-anima-into-coflagged-objects} to $p_{\bbvarepsilon}$ of \cref{prop.dag-n-cat.hermitian-flags-as-sections}.
  Under the equivalence with $\Gamma(p_{\bbvarepsilon})$, the functor $\ev_{n}$ is restriction to $\{n\}$ and $\gamma_{j}:\calE_{j}\to(\iota_{j}\calE_{j+1})^{G_{j+1}}$ is the structure morphism for Cartesian transport.
\end{proof}

\begin{proposition}\label{prop.dag-n-cat.left-adjoint-to-coflagged-inclusion}
  For every $n\geq 0$, the inclusion $\inc_{\co\flag} : n\Herm^{\co\flag}_{\bbvarepsilon} \hookrightarrow n\Herm_{\bbvarepsilon}$ admits the left adjoint of \cref{constr.dag-n-cat.coflagged-reflection}
  \begin{align}
    L_{\co\flag} :
    n\Herm_{\bbvarepsilon}
    \to n\Herm^{\co\flag}_{\bbvarepsilon}.
  \end{align}
\end{proposition}

\begin{proof}
  Let $\calC_{\bullet}\in n\Herm_{\bbvarepsilon}$ and let $(\calD_{\bullet},\beta_{\bullet})\in n\Herm^{\co\flag}_{\bbvarepsilon}$.
  For every $0\leq j<n$, $\eta^{\calC}_{j}$ is $j$-connective by \cref{constr.dag-n-cat.coflagged-reflection} and $\beta_{j}$ is $(j-1)$-faithful by coflaggedness.
  Thus $\eta^{\calC}_{j}\perp\beta_{j}$ by \cref{lem.dag-n-cat.equivariant-factorization-systems}~(1).
  Since $\eta^{\calC}_{n}=\id$, applying \cref{cor.dag-n-cat.mapping-anima-into-coflagged-objects} to $\eta^{\calC}_{\bullet}$ and using the full faithfulness of $\inc_{\co\flag}$, we obtain a natural equivalence
  \begin{align}
    (\eta^{\calC}_{\bullet})^{*} :
    \Map_{n\Herm^{\co\flag}_{\bbvarepsilon}}((L_{\co\flag}\calC)_{\bullet},\calD_{\bullet})
    \xrightarrow{\simeq} \Map_{n\Herm_{\bbvarepsilon}}(\calC_{\bullet},\calD_{\bullet}).
  \end{align}
  Thus $L_{\co\flag}\dashv\inc_{\co\flag}$ with unit $\eta_{\bullet}$.
\end{proof}

\begin{corollary}\label{cor.dag-n-cat.unit-of-coflagged-reflection}
  Let $n \geq 0$, and let $f_{\bullet} : \calC_{\bullet} \to \calD_{\bullet}$ be a morphism in $n\Herm_{\bbvarepsilon}$ with $\calD_{\bullet}$ coflagged.
  The following conditions are equivalent.
  \begin{enumerate}
    \item $f_{\bullet}$ exhibits $\calD_{\bullet}$ as the coflagged reflection of $\calC_{\bullet}$, that is, its adjunct $(L_{\co\flag}\calC)_{\bullet} \to \calD_{\bullet}$ is an equivalence.
    \item $f_{n}$ is an equivalence and $f_{j}$ is $j$-connective for every $0 \leq j < n$.
  \end{enumerate}
\end{corollary}

\begin{proof}
  For $n=0$, we take $L_{\co\flag}=\id_{0\Cat}$ and both conditions say that $f_{0}$ is an equivalence.
  Suppose that $n \geq 1$.

  (1) $\Rightarrow$ (2)
  By assumption, $f_{\bullet}$ is equivalent under $\calC_{\bullet}$ to the unit $\eta^{\calC}_{\bullet}$ of \cref{prop.dag-n-cat.left-adjoint-to-coflagged-inclusion}.
  By construction, $\eta^{\calC}_{n}=\id$ and $\eta^{\calC}_{j}$ is $j$-connective for every $0 \leq j < n$.

  (2) $\Rightarrow$ (1)
  Let $(\calE_{\bullet},\gamma_{\bullet})\in n\Herm^{\co\flag}_{\bbvarepsilon}$.
  For every $0\leq j<n$, $f_{j}$ is $j$-connective and $\gamma_{j}$ is $(j-1)$-faithful.
  Hence $f_{j}\perp\gamma_{j}$ by \cref{lem.dag-n-cat.equivariant-factorization-systems}~(1).
  Apply \cref{cor.dag-n-cat.mapping-anima-into-coflagged-objects} to $f_{\bullet}$.
  Since $f_{n}$ is an equivalence and $\inc_{\co\flag}$ is fully faithful, we obtain a natural equivalence
  \begin{align}
    f_{\bullet}^{*} :
    \Map_{n\Herm^{\co\flag}_{\bbvarepsilon}}(\calD_{\bullet},\calE_{\bullet})
    \xrightarrow{\simeq}
    \Map_{n\Herm_{\bbvarepsilon}}(\calC_{\bullet},\calE_{\bullet}).
  \end{align}
  Thus the adjunct of $f_{\bullet}$ is an equivalence by the Yoneda lemma.
\end{proof}

\begin{theorem}\label{thm.dag-n-cat.univalentization-adjunction}
  The adjunction $L_{\co\flag} \dashv \inc_{\co\flag}$ of \cref{prop.dag-n-cat.left-adjoint-to-coflagged-inclusion} restricts to an adjunction
  \begin{align}
    L_{\co\flag}|_{\flag} :
    n\Herm^{\flag}_{\bbvarepsilon}
    \rightleftarrows
    n\Cat^{\dag}_{\bbvarepsilon} :
    \inc_{\co\flag}|_{\flag}.
  \end{align}
\end{theorem}

\begin{proof}
  Let $(\calC_{\bullet},\alpha_{\bullet})\in n\Herm^{\flag}_{\bbvarepsilon}$.
  It suffices to show that $(L_{\co\flag}\calC)_{\bullet}$ is flagged.
  For $0 \leq j < n$, taking adjuncts of the structure morphisms in the factorization square of \cref{constr.dag-n-cat.coflagged-reflection} gives the following commutative square in $(j+1)\Cat^{G_{\leq j+1}}$.
  \begin{align}
    \begin{tikzpicture}[auto,baseline=(current bounding box.center)]
      \node (tl) at (0,1.5) {$\inc_{j+1}\const_{BG_{j+1}}\calC_{j}$};
      \node (tr) at (8,1.5) {$\inc_{j+1}\const_{BG_{j+1}}(L_{\co\flag}\calC)_{j}$};
      \node (bl) at (0,0) {$\calC_{j+1}$};
      \node (br) at (8,0) {$(L_{\co\flag}\calC)_{j+1}$};
      \draw[->>] (tl) to node {$\inc_{j+1}\const_{BG_{j+1}}\eta^{\calC}_{j}$} (tr);
      \draw[->>] (bl) to node {$\eta^{\calC}_{j+1}$} (br);
      \draw[->>] (tl) to node[swap] {$\alpha_{j+1}^{\sharp}$} (bl);
      \draw[->] (tr) to node {$\alpha^{L,\sharp}_{j+1}$} (br);
    \end{tikzpicture}
  \end{align}
  Since $\eta^{\calC}_{j}$ is $j$-connective, the top arrow is $j$-connective by \cref{lem.dag-n-cat.transition-adjunction-and-factorization}.
  Since $\calC_{\bullet}$ is flagged, $\alpha_{j+1}^{\sharp}$ is $j$-connective.
  If $j+1<n$, then $\eta^{\calC}_{j+1}$ is $(j+1)$-connective and hence $j$-connective.
  If $j+1=n$, then $\eta^{\calC}_{j+1}$ is the identity.
  Thus the composite $\eta^{\calC}_{j+1} \alpha_{j+1}^{\sharp}$ is $j$-connective.
  Right cancellation in the left class therefore shows that $\alpha^{L,\sharp}_{j+1}$ is $j$-connective~\cite[Proposition~5.2.8.6~(4)]{HTT}.
  Thus $(L_{\co\flag}\calC)_{\bullet}$ is flagged.
  Since the inclusions are fully faithful, the adjunction restricts as claimed.
\end{proof}

\subsection{Hermitian completion}\label{subsec.dag-n-cat.hermitian-completion}

We now apply the dual construction, starting with $\calD_{0}$ and proceeding in increasing order.
At level $j+1$ we factor the morphism $\inc_{j+1}\const_{BG_{j+1}}(R_{\flag}\calD)_{j} \to \calD_{j+1}$ induced by $\beta_{j+1}^{\sharp}$ (\cref{constr.dag-n-cat.flagged-coreflection}).
For $n=1$ this amounts to taking the full subcategory of $\calD_{1}$ on the essential image of the underlying flag morphism.
The restriction to coflagged objects gives Hermitian completion (\cref{thm.dag-n-cat.hermitian-completion-adjunction}).

\begin{construction}\label{constr.dag-n-cat.flagged-coreflection}
  For $n=0$, take $R_{\flag}=\id_{0\Cat}$ and $\varepsilon^{\calD}_{0}=\id_{\calD_{0}}$ for every $\calD_{0}\in 0\Cat$.
  Suppose that $n\geq 1$.
  Let $(\calD_{\bullet},\beta^\sharp_{\bullet})\in n\Herm_{\bbvarepsilon}$.
  By ascending induction we construct a flagged object $((R_{\flag}\calD)_{\bullet},\beta^{R,\sharp}_{\bullet})$ and a morphism $\varepsilon^{\calD}_{\bullet}:(R_{\flag}\calD)_{\bullet}\to\calD_{\bullet}$ in $n\Herm_{\bbvarepsilon}$.
  For $j = 0$, we first set
  \begin{align}
    (R_{\flag}\calD)_{0}
    :=
    \calD_{0}
    ,\quad
    \varepsilon^{\calD}_{0} := \id :
    (R_{\flag}\calD)_{0} \to \calD_{0}.
  \end{align}
  For $0 \leq j < n$, suppose that $(R_{\flag}\calD)_{j}$ and $\varepsilon^{\calD}_{j}$ have been constructed.
  In $(j+1)\Cat^{G_{\leq j+1}}$, factor the composite along the top and right sides of the following square through $(R_{\flag}\calD)_{j+1}$.
  \begin{align}
    \begin{tikzpicture}[auto,baseline=(current bounding box.center)]
      \node (tl) at (0,1.5) {$\inc_{j+1}\const_{BG_{j+1}}(R_{\flag}\calD)_{j}$};
      \node (tr) at (8,1.5) {$\inc_{j+1}\const_{BG_{j+1}}\calD_{j}$};
      \node (bl) at (0,0) {$(R_{\flag}\calD)_{j+1}$};
      \node (br) at (8,0) {$\calD_{j+1}$};
      \draw[right hook->] (tl) to node {$\inc_{j+1}\const_{BG_{j+1}}\varepsilon^{\calD}_{j}$} (tr);
      \draw[->>] (tl) to node[swap] {$\beta^{R,\sharp}_{j+1}$} (bl);
      \draw[->] (tr) to node {$\beta_{j+1}^{\sharp}$} (br);
      \draw[right hook->] (bl) to node {$\varepsilon^{\calD}_{j+1}$} (br);
    \end{tikzpicture}
  \end{align}
  Here $\beta^{R,\sharp}_{j+1}$ is $j$-connective and $\varepsilon^{\calD}_{j+1}$ is $(j-1)$-faithful.
  Thus $((R_{\flag}\calD)_{\bullet},\beta^{R,\sharp}_{\bullet})$ is flagged by \cref{prop.dag-n-cat.connectivity-of-adjacent-adjuncts}.
  The factorizations are functorial by \cref{lem.dag-n-cat.equivariant-factorization-systems}~(1) and \cite[Proposition~5.2.8.17]{HTT}.
  Thus $\varepsilon^{\calD}_{\bullet}$ is natural in $\calD_{\bullet}$ and the construction defines a functor
  \begin{align}
    R_{\flag} :
    n\Herm_{\bbvarepsilon}
    \to n\Herm^{\flag}_{\bbvarepsilon}.
  \end{align}
\end{construction}

\begin{lemma}\label{lem.dag-n-cat.mapping-anima-out-of-flagged-objects}
  Let $p:\calA\to[n]$ be as in \cref{lem.dag-n-cat.mapping-anima-into-coflagged-objects} and write $\ev_{0}:\Gamma(p)\to\calA_{0}$ for restriction to $\{0\}$.
  Let $f_{\bullet}:(\calC_{\bullet},\alpha_{\bullet}^{\sharp})\to(\calD_{\bullet},\beta_{\bullet}^{\sharp})$ be a morphism in $\Gamma(p)$ and let $(\calE_{\bullet},\gamma_{\bullet}^{\sharp})\in\Gamma(p)$.
  For every $0\leq j<n$, write the structure morphisms as
  \begin{align*}
    \alpha_{j+1}^{\sharp}:F_{j}\calC_{j}\to\calC_{j+1},\quad
    \beta_{j+1}^{\sharp}:F_{j}\calD_{j}\to\calD_{j+1},\quad
    \gamma_{j+1}^{\sharp}:F_{j}\calE_{j}\to\calE_{j+1}.
  \end{align*}
  Suppose that $\gamma_{j+1}^{\sharp}\perp f_{j+1}$ in $\calA_{j+1}$ for every $0\leq j<n$.
  Then the following square is a pullback in $0\Cat$.
  \begin{align*}
    \begin{tikzpicture}[auto,baseline=(current bounding box.center)]
      \node (tl) at (0,1.5) {$\Map_{\Gamma(p)}(\calE_{\bullet},\calC_{\bullet})$};
      \node (tr) at (6,1.5) {$\Map_{\Gamma(p)}(\calE_{\bullet},\calD_{\bullet})$};
      \node (bl) at (0,0) {$\Map_{\calA_{0}}(\calE_{0},\calC_{0})$};
      \node (br) at (6,0) {$\Map_{\calA_{0}}(\calE_{0},\calD_{0})$};
      \draw[->] (tl) to node {$(f_{\bullet})_{*}$} (tr);
      \draw[->] (bl) to node {$(f_{0})_{*}$} (br);
      \draw[->] (tl) to node[swap] {$\ev_{0}$} (bl);
      \draw[->] (tr) to node {$\ev_{0}$} (br);
      \node at (tl.south east) {$\lrcorner$};
    \end{tikzpicture}
  \end{align*}
\end{lemma}

\begin{proof}
  Apply \cref{lem.dag-n-cat.mapping-anima-into-coflagged-objects} to $f_{\bullet}^{\op}:\calD_{\bullet}^{\op}\to\calC_{\bullet}^{\op}$ for the opposite fibration
  $p^{\op}:\calA^{\op}\to[n]^{\op}$, identifying $[n]^{\op}$ with $[n]$ by $i\mapsto n-i$.
  Its category of sections is naturally equivalent to $\Gamma(p)^{\op}$.
  Along $j+1\to j$ the adjunction is
  \begin{align*}
    U_{j}^{\op}:\calA_{j+1}^{\op}\rightleftarrows\calA_{j}^{\op}:F_{j}^{\op}.
  \end{align*}
  The structure morphism of $\calE_{\bullet}^{\op}$ for Cartesian transport is $(\gamma_{j+1}^{\sharp})^{\op}$.
  Since passage to the opposite category transposes the square of mapping anima, $f_{j+1}^{\op}\perp(\gamma_{j+1}^{\sharp})^{\op}$ if and only if $\gamma_{j+1}^{\sharp}\perp f_{j+1}$.
  Under $\Map_{\Gamma(p)^{\op}}(\calC_{\bullet}^{\op},\calE_{\bullet}^{\op})
  \simeq\Map_{\Gamma(p)}(\calE_{\bullet},\calC_{\bullet})$, precomposition with $f_{\bullet}^{\op}$ is postcomposition with $f_{\bullet}$.
  The last vertex of the reversed chain is $0$, which gives the asserted square.
\end{proof}

\begin{corollary}\label{cor.dag-n-cat.mapping-anima-out-of-flagged-objects}
  Let $f_{\bullet}:(\calC_{\bullet},\alpha_{\bullet}^{\sharp})\to(\calD_{\bullet},\beta_{\bullet}^{\sharp})$ be a morphism in $n\Herm_{\bbvarepsilon}$ and let $(\calE_{\bullet},\gamma_{\bullet}^{\sharp})\in n\Herm_{\bbvarepsilon}$.
  Suppose that $\gamma_{j+1}^{\sharp}\perp f_{j+1}$ in $(j+1)\Cat^{G_{\leq j+1}}$ for every $0\leq j<n$.
  Then the following square is a pullback in $0\Cat$.
  \begin{align*}
    \begin{tikzpicture}[auto,baseline=(current bounding box.center)]
      \node (tl) at (0,1.5) {$\Map_{n\Herm_{\bbvarepsilon}}(\calE_{\bullet},\calC_{\bullet})$};
      \node (tr) at (6,1.5) {$\Map_{n\Herm_{\bbvarepsilon}}(\calE_{\bullet},\calD_{\bullet})$};
      \node (bl) at (0,0) {$\Map_{0\Cat}(\calE_{0},\calC_{0})$};
      \node (br) at (6,0) {$\Map_{0\Cat}(\calE_{0},\calD_{0})$};
      \draw[->] (tl) to node {$(f_{\bullet})_{*}$} (tr);
      \draw[->] (bl) to node {$(f_{0})_{*}$} (br);
      \draw[->] (tl) to node[swap] {$\ev_{0}$} (bl);
      \draw[->] (tr) to node {$\ev_{0}$} (br);
      \node at (tl.south east) {$\lrcorner$};
    \end{tikzpicture}
  \end{align*}
\end{corollary}

\begin{proof}
  Apply \cref{lem.dag-n-cat.mapping-anima-out-of-flagged-objects} to $p_{\bbvarepsilon}$ of \cref{prop.dag-n-cat.hermitian-flags-as-sections}.
  Under the equivalence with $\Gamma(p_{\bbvarepsilon})$, the functor $\ev_{0}$ is restriction to $\{0\}$ and $\gamma_{j+1}^{\sharp}:\inc_{j+1}\const_{BG_{j+1}}\calE_{j}\to\calE_{j+1}$ is the structure morphism for coCartesian transport.
\end{proof}

\begin{proposition}\label{prop.dag-n-cat.right-adjoint-to-flagged-inclusion}
  For every $n\geq 0$, the inclusion $\inc_{\flag} : n\Herm^{\flag}_{\bbvarepsilon} \hookrightarrow n\Herm_{\bbvarepsilon}$ admits the right adjoint of \cref{constr.dag-n-cat.flagged-coreflection}
  \begin{align}
    R_{\flag} :
    n\Herm_{\bbvarepsilon}
    \to n\Herm^{\flag}_{\bbvarepsilon}.
  \end{align}
\end{proposition}

\begin{proof}
  Let $(\calC_{\bullet},\alpha_{\bullet}^{\sharp})\in n\Herm^{\flag}_{\bbvarepsilon}$ and let $\calD_{\bullet}\in n\Herm_{\bbvarepsilon}$.
  For every $0\leq j<n$, $\alpha_{j+1}^{\sharp}$ is $j$-connective by flaggedness and \cref{prop.dag-n-cat.connectivity-of-adjacent-adjuncts}, and $\varepsilon^{\calD}_{j+1}$ is $(j-1)$-faithful by \cref{constr.dag-n-cat.flagged-coreflection}.
  Thus $\alpha_{j+1}^{\sharp}\perp \varepsilon^{\calD}_{j+1}$ by \cref{lem.dag-n-cat.equivariant-factorization-systems}~(1).
  Since $\varepsilon^{\calD}_{0}=\id$, applying \cref{cor.dag-n-cat.mapping-anima-out-of-flagged-objects} to $\varepsilon^{\calD}_{\bullet}$ and using the full faithfulness of $\inc_{\flag}$, we obtain a natural equivalence
  \begin{align}
    (\varepsilon^{\calD}_{\bullet})_{*} :
    \Map_{n\Herm^{\flag}_{\bbvarepsilon}}(\calC_{\bullet},(R_{\flag}\calD)_{\bullet})
    \xrightarrow{\simeq} \Map_{n\Herm_{\bbvarepsilon}}(\calC_{\bullet},\calD_{\bullet}).
  \end{align}
  Thus $\inc_{\flag}\dashv R_{\flag}$ with counit $\varepsilon_{\bullet}$.
\end{proof}

\begin{corollary}\label{cor.dag-n-cat.counit-of-flagged-coreflection}
  Let $n \geq 0$, and let $f_{\bullet} : \calC_{\bullet} \to \calD_{\bullet}$ be a morphism in $n\Herm_{\bbvarepsilon}$ with $\calC_{\bullet}$ flagged.
  The following conditions are equivalent.
  \begin{enumerate}
    \item $f_{\bullet}$ exhibits $\calC_{\bullet}$ as the flagged coreflection of $\calD_{\bullet}$, that is, its adjunct $\calC_{\bullet} \to (R_{\flag}\calD)_{\bullet}$ is an equivalence.
    \item $f_{0}$ is an equivalence and $f_{j+1}$ is $(j-1)$-faithful for every $0 \leq j < n$.
  \end{enumerate}
\end{corollary}

\begin{proof}
  For $n=0$, we take $R_{\flag}=\id_{0\Cat}$ and both conditions say that $f_{0}$ is an equivalence.
  Suppose that $n \geq 1$.

  (1) $\Rightarrow$ (2)
  By assumption, $f_{\bullet}$ is equivalent over $\calD_{\bullet}$ to the counit $\varepsilon^{\calD}_{\bullet}$ of \cref{prop.dag-n-cat.right-adjoint-to-flagged-inclusion}.
  By construction, $\varepsilon^{\calD}_{0}=\id$ and $\varepsilon^{\calD}_{j+1}$ is $(j-1)$-faithful for every $0 \leq j < n$.

  (2) $\Rightarrow$ (1)
  Let $(\calE_{\bullet},\gamma_{\bullet}^{\sharp})\in n\Herm^{\flag}_{\bbvarepsilon}$.
  For every $0\leq j<n$, $\gamma_{j+1}^{\sharp}$ is $j$-connective by \cref{prop.dag-n-cat.connectivity-of-adjacent-adjuncts} and $f_{j+1}$ is $(j-1)$-faithful.
  Hence $\gamma_{j+1}^{\sharp}\perp f_{j+1}$ by \cref{lem.dag-n-cat.equivariant-factorization-systems}~(1).
  Apply \cref{cor.dag-n-cat.mapping-anima-out-of-flagged-objects} to $f_{\bullet}$.
  Since $f_{0}$ is an equivalence and $\inc_{\flag}$ is fully faithful, we obtain a natural equivalence
  \begin{align}
    (f_{\bullet})_{*} :
    \Map_{n\Herm^{\flag}_{\bbvarepsilon}}(\calE_{\bullet},\calC_{\bullet})
    \xrightarrow{\simeq}
    \Map_{n\Herm_{\bbvarepsilon}}(\calE_{\bullet},\calD_{\bullet}).
  \end{align}
  Thus the adjunct of $f_{\bullet}$ is an equivalence by the Yoneda lemma.
\end{proof}

\begin{theorem}\label{thm.dag-n-cat.hermitian-completion-adjunction}
  The adjunction $\inc_{\flag} \dashv R_{\flag}$ of \cref{prop.dag-n-cat.right-adjoint-to-flagged-inclusion} restricts to an adjunction
  \begin{align}
    \inc_{\flag}|_{\co\flag} :
    n\Cat^{\dag}_{\bbvarepsilon}
    \rightleftarrows
    n\Herm^{\co\flag}_{\bbvarepsilon} :
    R_{\flag}|_{\co\flag}.
  \end{align}
\end{theorem}

\begin{proof}
  Let $(\calD_{\bullet},\beta_{\bullet})\in n\Herm^{\co\flag}_{\bbvarepsilon}$.
  It suffices to show that $(R_{\flag}\calD)_{\bullet}$ is coflagged.
  For $0 \leq j < n$, taking adjuncts of the structure morphisms in the factorization square of \cref{constr.dag-n-cat.flagged-coreflection} gives the following commutative square in $j\Cat^{G_{\leq j}}$.
  \begin{align}
    \begin{tikzpicture}[auto,baseline=(current bounding box.center)]
      \node (tl) at (0,1.5) {$(R_{\flag}\calD)_{j}$};
      \node (tr) at (6,1.5) {$\calD_{j}$};
      \node (bl) at (0,0) {$(\iota_{j}(R_{\flag}\calD)_{j+1})^{G_{j+1}}$};
      \node (br) at (6,0) {$(\iota_{j}\calD_{j+1})^{G_{j+1}}$};
      \draw[right hook->] (tl) to node {$\varepsilon^{\calD}_{j}$} (tr);
      \draw[->] (tl) to node[swap] {$\beta^{R}_{j}$} (bl);
      \draw[right hook->] (tr) to node {$\beta_{j}$} (br);
      \draw[right hook->] (bl) to node {$(\iota_{j}\varepsilon^{\calD}_{j+1})^{G_{j+1}}$} (br);
    \end{tikzpicture}
  \end{align}
  Since $\varepsilon^{\calD}_{j+1}$ is $(j-1)$-faithful, the bottom arrow is $(j-1)$-faithful by \cref{lem.dag-n-cat.transition-adjunction-and-factorization}.
  Since $\calD_{\bullet}$ is coflagged, $\beta_{j}$ is $(j-1)$-faithful.
  If $0<j$, then $\varepsilon^{\calD}_{j}$ is $(j-2)$-faithful and hence $(j-1)$-faithful.
  If $j=0$, then $\varepsilon^{\calD}_{j}$ is the identity.
  Thus $\beta_{j} \varepsilon^{\calD}_{j}$ is $(j-1)$-faithful.
  Left cancellation in the right class therefore shows that $\beta^{R}_{j}$ is $(j-1)$-faithful~\cite[Proposition~5.2.8.6~(3)]{HTT}.
  Thus $(R_{\flag}\calD)_{\bullet}$ is coflagged.
  Since the inclusions are fully faithful, the adjunction restricts as claimed.
\end{proof}

\subsection{\texorpdfstring{Unitary essential images}{Unitary essential images}}
\label{subsec.dag-n-cat.unitary-images}

We first show that $L_{\co\flag}$ and $R_{\flag}$ preserve essentially surjective morphisms and fully faithful morphisms (\cref{prop.dag-n-cat.univalentization-preserves-orthogonal-factorization,prop.dag-n-cat.hermitian-completion-preserves-orthogonal-factorization}).
We then define the unitary essential image of a morphism in $n\Cat^{\dag}_{\bbvarepsilon}$ and explain the meaning of \emph{unitary} (\cref{def.dag-n-cat.unitary-essential-image,rem.dag-n-cat.unitary-essential-image}).
It follows from the preservation of both classes that we can compute the essential image before or after applying either adjoint (\cref{cor.dag-n-cat.univalentization-of-unitary-essential-images}).

\begin{proposition}\label{prop.dag-n-cat.univalentization-preserves-orthogonal-factorization}
  For every $n \geq 0$, the left adjoints
  \begin{align}
    L_{\co\flag} :
    n\Herm_{\bbvarepsilon}
    \to n\Herm^{\co\flag}_{\bbvarepsilon},
    \quad
    L_{\co\flag}|_{\flag} :
    n\Herm^{\flag}_{\bbvarepsilon}
    \to n\Cat^{\dag}_{\bbvarepsilon}
  \end{align}
  preserve essentially surjective morphisms and fully faithful morphisms.
\end{proposition}

\begin{proof}
  By \cref{prop.dag-n-cat.orthogonal-factorization-of-flags}, the inclusion $\inc_{\co\flag}$ preserves fully faithful morphisms.
  Thus $L_{\co\flag}$ preserves essentially surjective morphisms by \cite[Observation~B.1.17]{LMGRSW24}.

  Let $f_{\bullet} : \calC_{\bullet} \to \calD_{\bullet}$ be fully faithful.
  We show by descending induction on $j$ that $(L_{\co\flag}f)_{j}$ is fully faithful.
  By \cref{constr.dag-n-cat.coflagged-reflection}, $(L_{\co\flag}f)_{n}\simeq f_{n}$.
  Suppose that $0\leq j<n$ and that $(L_{\co\flag}f)_{j+1}$ is fully faithful.
  The compatibility with the structure morphisms gives the following commutative square in $j\Cat^{G_{\leq j}}$.
  \begin{align*}
    \begin{tikzpicture}[auto,baseline=(current bounding box.center)]
      \node (tl) at (0,1.5) {$(L_{\co\flag}\calC)_{j}$};
      \node (tr) at (7,1.5) {$(L_{\co\flag}\calD)_{j}$};
      \node (bl) at (0,0) {$(\iota_{j}(L_{\co\flag}\calC)_{j+1})^{G_{j+1}}$};
      \node (br) at (7,0) {$(\iota_{j}(L_{\co\flag}\calD)_{j+1})^{G_{j+1}}$};
      \draw[->] (tl) to node {$(L_{\co\flag}f)_{j}$} (tr);
      \draw[right hook->] (tl) to node[swap] {$\alpha^{L}_{j}$} (bl);
      \draw[right hook->] (tr) to node {$\beta^{L}_{j}$} (br);
      \draw[right hook->] (bl) to node {$(\iota_{j}(L_{\co\flag}f)_{j+1})^{G_{j+1}}$} (br);
    \end{tikzpicture}
  \end{align*}
  By \cref{lem.dag-n-cat.transition-adjunction-and-factorization} with $d=0$, $(\iota_{j}(L_{\co\flag}f)_{j+1})^{G_{j+1}}$ is fully faithful.
  Since $\alpha^{L}_{j}$ and $\beta^{L}_{j}$ are $(j-1)$-faithful, so is $(L_{\co\flag}f)_{j}$ by left cancellation \cite[Proposition~5.2.8.6~(3)]{HTT}.

  By naturality of the unit, the following square commutes in $j\Cat^{G_{\leq j}}$.
  \begin{align}
    \begin{tikzpicture}[auto,baseline=(current bounding box.center)]
      \node (tl) at (0,1.5) {$\calC_{j}$};
      \node (tr) at (5,1.5) {$\calD_{j}$};
      \node (bl) at (0,0) {$(L_{\co\flag}\calC)_{j}$};
      \node (br) at (5,0) {$(L_{\co\flag}\calD)_{j}$};
      \draw[right hook->] (tl) to node {$f_{j}$} (tr);
      \draw[right hook->] (bl) to node[above] {$(L_{\co\flag}f)_{j}$} (br);
      \draw[->>] (tl) to node[swap] {$\eta^{\calC}_{j}$} (bl);
      \draw[->>] (tr) to node {$\eta^{\calD}_{j}$} (br);
    \end{tikzpicture}
  \end{align}
  Both vertical morphisms are $j$-connective by \cref{constr.dag-n-cat.coflagged-reflection}.
  Since $f_{j}$ is fully faithful, \cref{lem.dag-n-cat.connectivity-along-fully-faithful-morphisms}~(2) with $r=0$ and $d=j$ shows that $(L_{\co\flag}f)_{j}$ is fully faithful.
  The assertion for the restriction follows from \cref{thm.dag-n-cat.univalentization-adjunction}.
\end{proof}

\begin{proposition}\label{prop.dag-n-cat.hermitian-completion-preserves-orthogonal-factorization}
  For every $n \geq 0$, the right adjoints
  \begin{align}
    R_{\flag} :
    n\Herm_{\bbvarepsilon}
    \to n\Herm^{\flag}_{\bbvarepsilon},
    \quad
    R_{\flag}|_{\co\flag} :
    n\Herm^{\co\flag}_{\bbvarepsilon}
    \to n\Cat^{\dag}_{\bbvarepsilon}
  \end{align}
  preserve essentially surjective morphisms and fully faithful morphisms.
\end{proposition}

\begin{proof}
  Since $\inc_{\flag}$ preserves essentially surjective morphisms by \cref{prop.dag-n-cat.orthogonal-factorization-of-flags}, $R_{\flag}$ preserves fully faithful morphisms by \cite[Observation~B.1.17]{LMGRSW24}.
  Let $f_{\bullet}$ be essentially surjective.
  By \cref{prop.dag-n-cat.right-adjoint-to-flagged-inclusion}, the counit is the identity at level $0$.
  Thus $(R_{\flag}f)_{0} \simeq f_{0}$ is essentially surjective.
  Since the source and target of $(R_{\flag}f)_{\bullet}$ are flagged, the assertion follows from \cref{prop.dag-n-cat.essential-surjectivity-at-level-zero}.
  The assertion for the restriction follows from \cref{thm.dag-n-cat.hermitian-completion-adjunction}.
\end{proof}

\begin{remark}\label{rem.dag-n-cat.preservation-of-levelwise-classes}
  Indeed, for every $d\geq 0$, the right adjoint $R_{\flag}$ preserves levelwise $d$-connective morphisms and levelwise $(d-1)$-faithful morphisms.
  On the other hand, the left adjoint $L_{\co\flag}$ also preserves levelwise $(d-1)$-faithful morphisms, but need not preserve levelwise $d$-connective morphisms for $d\geq 1$.
  This difference reflects the behavior of the transition functors in \cref{lem.dag-n-cat.transition-adjunction-and-factorization}.
  For every $0\leq j<n$, $\inc_{j+1}\const_{BG_{j+1}}$ preserves both classes, whereas $\lim_{BG_{j+1}}\iota_{j}$ preserves the right class and need not preserve the left class.
\end{remark}

\begin{definition}\label{def.dag-n-cat.unitary-essential-image}\label{rem.dag-n-cat.functoriality-of-the-essential-image}
  By \cref{prop.dag-n-cat.levelwise-factorization-of-hermitian-flags}~(1) with $d=0$ and \cite[Proposition~5.2.8.17]{HTT}, we define the functor
  \begin{align}
    \im : \Fun([1],n\Herm_{\bbvarepsilon})
    \xrightarrow{\simeq}
    \Fun([2],n\Herm_{\bbvarepsilon})^{\mathrm{es},\mathrm{ff}}
    \xrightarrow{\target\circ\res^{[2]}_{[1]}} n\Herm_{\bbvarepsilon}.
  \end{align}
  Here the first functor is inverse to restriction along $\{0,2\}\subseteq[2]$ on the full subcategory of essentially surjective and fully faithful factorizations.
  The second functor restricts a factorization to the edge $0\to 1$ and takes its target.
  Thus $\im(f_{\bullet})$ is the middle term of the essentially surjective and fully faithful factorization of $f_{\bullet}$.
  For a morphism $f_{\bullet}$ in $n\Cat^{\dag}_{\bbvarepsilon}$, we call $\im(f_{\bullet})$ its \emph{unitary essential image}.
\end{definition}

\begin{remark}\label{rem.dag-n-cat.unitary-essential-image}
  Let $n\geq 1$ and let $f_{\bullet}:(\calC_{\bullet},\alpha_{\bullet})\to(\calD_{\bullet},\beta_{\bullet})$ be a morphism in $n\Cat^{\dag}_{\bbvarepsilon}$.
  By \cref{prop.dag-n-cat.orthogonal-factorization-of-flags}, $\im(f_{\bullet})$ is again a dagger $n$-category.
  By \cref{prop.dag-n-cat.levelwise-factorization-of-hermitian-flags}~(2), evaluation at $0$ gives the factorization of $f_{0}$ into an effective epimorphism and a monomorphism of anima.
  Thus $y\in\calD_{0}$ belongs to $\im(f_{\bullet})_{0}$ if and only if there is a path in $\calD_{0}$ from $f_{0}(x)$ to $y$ for some $x\in\calC_{0}$.
  Since $\beta_{0}$ is a monomorphism, we have a natural equivalence
  \begin{align*}
    \Hom_{\calD_{0}}(f_{0}(x),y)
    \simeq \Hom_{(\iota_{0}\calD_{1})^{G_{1}}}(\beta_{0}f_{0}(x),\beta_{0}(y)).
  \end{align*}
  Thus the path is an equivalence of the chosen Hermitian objects.
  This is the meaning of \emph{unitary} in \cref{def.dag-n-cat.unitary-essential-image}.
\end{remark}

\begin{corollary}\label{cor.dag-n-cat.univalentization-of-unitary-essential-images}
  \begin{enumerate}
    \item Both functors in each of the four adjunctions of \cref{prop.dag-n-cat.left-adjoint-to-coflagged-inclusion,thm.dag-n-cat.univalentization-adjunction,prop.dag-n-cat.right-adjoint-to-flagged-inclusion,thm.dag-n-cat.hermitian-completion-adjunction} preserve the essentially surjective and fully faithful factorization.
    \item For every morphism $f_{\bullet}$ in $n\Herm_{\bbvarepsilon}$, there are natural equivalences
  \begin{align}
    L_{\co\flag}(\im(f_{\bullet})) &\simeq \im((L_{\co\flag}f)_{\bullet}),\\
    R_{\flag}(\im(f_{\bullet})) &\simeq \im((R_{\flag}f)_{\bullet}).
  \end{align}
  In particular, if $f_{\bullet}$ is a morphism in $n\Herm^{\flag}_{\bbvarepsilon}$, then $L_{\co\flag}\im(f_{\bullet})$ is the unitary essential image of $L_{\co\flag}f_{\bullet}$.
  For $f_{\bullet}$ in $n\Herm^{\co\flag}_{\bbvarepsilon}$, $R_{\flag}\im(f_{\bullet})$ is the unitary essential image of $R_{\flag}f_{\bullet}$.
  \end{enumerate}
\end{corollary}

\begin{proof}
  By \cref{prop.dag-n-cat.orthogonal-factorization-of-flags,prop.dag-n-cat.univalentization-preserves-orthogonal-factorization,prop.dag-n-cat.hermitian-completion-preserves-orthogonal-factorization}, each of these functors preserves both classes.
  Postcomposition therefore induces a functor on the full subcategories of $[2]$-diagrams consisting of factorizations.
  It commutes with restriction along $\{0,2\} \subseteq [2]$.
  Since both restriction functors are equivalences by \cite[Proposition~5.2.8.17]{HTT}, their inverses commute with postcomposition up to natural equivalence over the same composite.
  Evaluating at $1$ gives the displayed equivalences.
\end{proof}

\subsection{Commutation of univalentization and Hermitian completion}
\label{subsec.dag-n-cat.commutation}

The unit of the coflagged reflection satisfies the two conditions of \cref{cor.dag-n-cat.unit-of-coflagged-reflection}~(2).
We first show that these conditions are preserved by the flagged coreflection (\cref{lem.dag-n-cat.coreflection-preserves-unit-conditions}).

\begin{notation}\label{not.dag-n-cat.unit-and-counit-on-flags}
We omit the inclusions in composites when the source and target are clear.
For $\calC_{\bullet}{}\in n\Herm_{\bbvarepsilon}$, we write
\begin{align*}
  \eta^{\calC}_{\bullet} : \calC_{\bullet} \to (L_{\co\flag}\calC)_{\bullet},
  \quad
  \varepsilon^{\calC}_{\bullet} : (R_{\flag}\calC)_{\bullet} \to \calC_{\bullet}
\end{align*}
for the unit and the counit, respectively.
For $(\calC_{\bullet},\alpha_{\bullet})\in n\Herm_{\bbvarepsilon}$, we write $\alpha^{L}_{\bullet}$ and $\alpha^{R}_{\bullet}$ for the structure morphisms of $(L_{\co\flag}\calC)_{\bullet}$ and $(R_{\flag}\calC)_{\bullet}$, respectively.
We denote their adjuncts by $\alpha^{L,\sharp}_{\bullet}$ and $\alpha^{R,\sharp}_{\bullet}$.
\end{notation}

\begin{proposition}\label{lem.dag-n-cat.coreflection-preserves-unit-conditions}
  Let $f_{\bullet}:\calC_{\bullet}\to\calD_{\bullet}$ be a morphism in $n\Herm_{\bbvarepsilon}$.
  Suppose that $f_{n}$ is an equivalence and that $f_{j}$ is $j$-connective for $0\leq j<n$.
  Then $(R_{\flag}f)_{n}$ is an equivalence and $(R_{\flag}f)_{j}$ is $j$-connective for $0\leq j<n$.
\end{proposition}

\begin{proof}
  The assertion for $n=0$ is immediate.
  Suppose that $n\geq 1$.
  At level $0$, the counits are equivalences by \cref{cor.dag-n-cat.counit-of-flagged-coreflection}.
  Hence $(R_{\flag}f)_{0}$ is $0$-connective.

  Suppose that $0\leq j<n$ and that $(R_{\flag}f)_{j}$ is $j$-connective.
  Write $\alpha^{R,\sharp}_{j+1}$ and $\beta^{R,\sharp}_{j+1}$ for the adjunct structure morphisms of $(R_{\flag}\calC)_{\bullet}$ and $(R_{\flag}\calD)_{\bullet}$, respectively.
  The structure square of $(R_{\flag}f)_{\bullet}$ and naturality of the counit give the following commutative diagram in $(j+1)\Cat^{G_{\leq j+1}}$.
  \begin{align*}
    \begin{tikzpicture}[auto,baseline=(current bounding box.center)]
      \node (tl) at (0,1.5) {$\inc_{j+1}\const_{BG_{j+1}}(R_{\flag}\calC)_{j}$};
      \node (bl) at (0,0) {$\inc_{j+1}\const_{BG_{j+1}}(R_{\flag}\calD)_{j}$};
      \node (tm) at (6,1.5) {$(R_{\flag}\calC)_{j+1}$};
      \node (bm) at (6,0) {$(R_{\flag}\calD)_{j+1}$};
      \node (tr) at (9,1.5) {$\calC_{j+1}$};
      \node (br) at (9,0) {$\calD_{j+1}$};
      \draw[->>] (tl) to node {$\alpha^{R,\sharp}_{j+1}$} (tm);
      \draw[->>] (bl) to node[swap] {$\beta^{R,\sharp}_{j+1}$} (bm);
      \draw[->>] (tl) to node[swap] {$\scriptstyle\inc_{j+1}\const_{BG_{j+1}}(R_{\flag}f)_{j}$} (bl);
      \draw[->] (tm) to node[swap] {$(R_{\flag}f)_{j+1}$} (bm);
      \draw[right hook->] (tm) to node {$\varepsilon^{\calC}_{j+1}$} (tr);
      \draw[right hook->] (bm) to node[swap] {$\varepsilon^{\calD}_{j+1}$} (br);
      \draw[->>] (tr) to node {$f_{j+1}$} (br);
    \end{tikzpicture}
  \end{align*}
  In the left square both horizontal morphisms are $j$-connective by flaggedness and \cref{prop.dag-n-cat.connectivity-of-adjacent-adjuncts}.
  The left vertical morphism is $j$-connective by the induction hypothesis and \cref{lem.dag-n-cat.transition-adjunction-and-factorization}.
  Thus $(R_{\flag}f)_{j+1}\alpha^{R,\sharp}_{j+1}$ is $j$-connective.
  Cancelling $\alpha^{R,\sharp}_{j+1}$ gives $j$-connectivity of $(R_{\flag}f)_{j+1}$ by \cite[Proposition~5.2.8.6~(4)]{HTT}.

  In the right square both horizontal morphisms are $(j-1)$-faithful by \cref{cor.dag-n-cat.counit-of-flagged-coreflection}.
  Apply \cref{lem.dag-n-cat.connectivity-along-fully-faithful-morphisms}~(1) with $k=d=j+1$ and $r=j$ to the right square.
  If $j+1<n$, the $(j+1)$-connectivity of $f_{j+1}$ gives that of $(R_{\flag}f)_{j+1}$.
  If $j+1=n$, the equivalence $f_{n}$ gives an equivalence $(R_{\flag}f)_{n}$.
\end{proof}

\begin{theorem}\label{thm.dag-n-cat.commutation-of-reflection-and-coreflection}
  For every $n \geq 0$, the following statements hold.
  \begin{enumerate}
    \item There is a natural equivalence
    \begin{align*}
      \theta :
      L_{\co\flag}|_{\flag} R_{\flag}
      \xrightarrow{\simeq}
      R_{\flag}|_{\co\flag} L_{\co\flag}
      {}: n\Herm_{\bbvarepsilon}\to n\Cat^{\dag}_{\bbvarepsilon}.
    \end{align*}
    \item For every $\calC_{\bullet}\in n\Herm_{\bbvarepsilon}$, the following diagram commutes naturally in $\calC_{\bullet}$.
    \begin{align*}
      \begin{tikzpicture}[auto,baseline=(current bounding box.center)]
        \node (tl) at (0,2) {$(R_{\flag}\calC)_{\bullet}$};
        \node (tr) at (8,2) {$(L_{\co\flag}R_{\flag}\calC)_{\bullet}$};
        \node (bl) at (0,0) {$(R_{\flag}L_{\co\flag}\calC)_{\bullet}$};
        \node (br) at (8,0) {$(L_{\co\flag}\calC)_{\bullet}$};
        \draw[->>] (tl) to node {$\eta^{R_{\flag}\calC}_{\bullet}$} (tr);
        \draw[->>] (tl) to node[swap] {$(R_{\flag}\eta^{\calC})_{\bullet}$} (bl);
        \draw[right hook->] (tr) to node {$(L_{\co\flag}\varepsilon^{\calC})_{\bullet}$} (br);
        \draw[right hook->] (bl) to node[below] {$\varepsilon^{L_{\co\flag}\calC}_{\bullet}$} (br);
        \node (c) at ($(tl.center)!0.4!(br.center)$) {$\calC_{\bullet}$};
        \draw[right hook->] (tl) to node[below] {$\varepsilon^{\calC}_{\bullet}$} (c);
        \draw[->>] (c) to node[pos=0.7,above] {$\eta^{\calC}_{\bullet}$} (br);
        \draw[->,preaction={draw=white,line width=2pt,-}] (tr.south west) to node[pos=0.26,above] {$\theta^{\calC}_{\bullet}$} node[pos=0.72,below] {$\simeq$} (bl.north east);
      \end{tikzpicture}
    \end{align*}
    The upper triangle specifies $\theta$ by adjunction.
    The lower triangle identifies its adjunct under the other adjunction.
  \end{enumerate}
\end{theorem}

\begin{proof}
  (1) By \cref{thm.dag-n-cat.univalentization-adjunction,thm.dag-n-cat.hermitian-completion-adjunction}, both composites take values in $n\Cat^{\dag}_{\bbvarepsilon}$.
  Postcomposition with $L_{\co\flag}|_{\flag}\dashv\inc_{\co\flag}|_{\flag}$ gives an adjunction on the functor categories with source $n\Herm_{\bbvarepsilon}$.
  Its unit is induced by $\eta_{\bullet}$.
  Thus precomposition with $\eta_{\bullet}$ at $R_{\flag}$ gives a natural equivalence
  \begin{align*}
    \eta_{\bullet}^{*} :{}&
    \Map_{\Fun(n\Herm_{\bbvarepsilon},n\Cat^{\dag}_{\bbvarepsilon})}(L_{\co\flag}|_{\flag}R_{\flag},R_{\flag}|_{\co\flag}L_{\co\flag})\\
    &\xrightarrow{\simeq}
    \Map_{\Fun(n\Herm_{\bbvarepsilon},n\Herm^{\flag}_{\bbvarepsilon})}(R_{\flag},R_{\flag}L_{\co\flag}).
  \end{align*}
  Let $\theta$ correspond to $R_{\flag}\eta_{\bullet}$.
  In particular, we have a natural homotopy filling the following triangle.
  \begin{align*}
    \begin{tikzpicture}[auto,baseline=(current bounding box.center)]
      \node (tl) at (0,1.5) {$(R_{\flag}\calC)_{\bullet}$};
      \node (tr) at (5,1.5) {$(L_{\co\flag}R_{\flag}\calC)_{\bullet}$};
      \node (bl) at (0,0) {$(R_{\flag}L_{\co\flag}\calC)_{\bullet}$};
      \draw[->>] (tl) to node {$\eta^{R_{\flag}\calC}_{\bullet}$} (tr);
      \draw[->>] (tl) to node[swap] {$(R_{\flag}\eta^{\calC})_{\bullet}$} (bl);
      \draw[->] (tr.south west) to node[below] {$\theta^{\calC}_{\bullet}$} (bl.north east);
    \end{tikzpicture}
  \end{align*}
By \cref{cor.dag-n-cat.unit-of-coflagged-reflection}~(2) and \cref{lem.dag-n-cat.coreflection-preserves-unit-conditions}, $(R_{\flag}\eta^{\calC})_{n}$ is an equivalence and $(R_{\flag}\eta^{\calC})_{j}$ is $j$-connective for every $0\leq j<n$.
  Since $(R_{\flag}L_{\co\flag}\calC)_{\bullet}$ is coflagged, \cref{cor.dag-n-cat.unit-of-coflagged-reflection} implies that $\theta^{\calC}_{\bullet}$ is an equivalence.
  Hence $\theta$ is a natural equivalence.

  (2) The upper triangle follows from (1).
  For the lower triangle, use naturality of $\varepsilon_{\bullet}$ and $\eta_{\bullet}$.
  \begin{align*}
    \varepsilon^{L_{\co\flag}\calC}_{\bullet}\theta^{\calC}_{\bullet}\eta^{R_{\flag}\calC}_{\bullet}
    \simeq \varepsilon^{L_{\co\flag}\calC}_{\bullet}(R_{\flag}\eta^{\calC})_{\bullet}
    \simeq \eta^{\calC}_{\bullet}\varepsilon^{\calC}_{\bullet}
    \simeq (L_{\co\flag}\varepsilon^{\calC})_{\bullet}\eta^{R_{\flag}\calC}_{\bullet}.
  \end{align*}
  By $L_{\co\flag}\dashv\inc_{\co\flag}$, precomposition with the unit at $R_{\flag}$ induces an equivalence
  \begin{align*}
    \eta_{\bullet}^{*} :
    \Map_{\Fun(n\Herm_{\bbvarepsilon},n\Herm^{\co\flag}_{\bbvarepsilon})}
    (L_{\co\flag}R_{\flag},L_{\co\flag})
    \xrightarrow{\simeq}
    \Map_{\Fun(n\Herm_{\bbvarepsilon},n\Herm_{\bbvarepsilon})}
    (R_{\flag},L_{\co\flag}).
  \end{align*}
  The displayed path in the target therefore lifts to a natural homotopy filling the following triangle.
  \begin{align*}
    \begin{tikzpicture}[auto,baseline=(current bounding box.center)]
      \node (tr) at (5,1.5) {$(L_{\co\flag}R_{\flag}\calC)_{\bullet}$};
      \node (bl) at (0,0) {$(R_{\flag}L_{\co\flag}\calC)_{\bullet}$};
      \node (br) at (5,0) {$(L_{\co\flag}\calC)_{\bullet}$};
      \draw[->] (tr.south west) to node[above] {$\theta^{\calC}_{\bullet}$} (bl.north east);
      \draw[right hook->] (tr) to node {$(L_{\co\flag}\varepsilon^{\calC})_{\bullet}$} (br);
      \draw[right hook->] (bl) to node[below] {$\varepsilon^{L_{\co\flag}\calC}_{\bullet}$} (br);
    \end{tikzpicture}
  \end{align*}
  Thus $\theta$ also corresponds to $L_{\co\flag}\varepsilon_{\bullet}$ under $\inc_{\flag}|_{\co\flag}\dashv R_{\flag}|_{\co\flag}$.
\end{proof}

\subsection{Localization at the unit and counit}
\label{subsec.dag-n-cat.unit-localization}
\label{subsec.dag-n-cat.recall-localization}

The two composites of \cref{thm.dag-n-cat.commutation-of-reflection-and-coreflection} each invert the unit and the counit.
We describe the resulting localization and the morphism it induces on mapping anima (\cref{thm.dag-n-cat.localization-at-the-unit-and-counit,cor.dag-n-cat.mapping-anima-in-localized-hermitian-flags}).

\begin{notation}\label{not.dag-n-cat.unit-and-counit-components}
  Let $\calW^{\Herm}_{\bbvarepsilon}$ consist of the morphisms $\eta^{\calC}_{\bullet}$ and $\varepsilon^{\calC}_{\bullet}$ for every $\calC_{\bullet}\in n\Herm_{\bbvarepsilon}$.
\end{notation}

\begin{theorem}\label{thm.dag-n-cat.localization-at-the-unit-and-counit}
  The following statements hold.
  \begin{enumerate}
    \item The two naturally equivalent functors of \cref{thm.dag-n-cat.commutation-of-reflection-and-coreflection} induce an equivalence
    \begin{align*}
      n\Herm_{\bbvarepsilon}[(\calW^{\Herm}_{\bbvarepsilon})^{-1}]
      \simeq n\Cat^{\dag}_{\bbvarepsilon}.
    \end{align*}
    \item Their restrictions to $n\Herm^{\flag}_{\bbvarepsilon}$ are naturally equivalent to univalentization $L_{\co\flag}|_{\flag}$.
    \item Their restrictions to $n\Herm^{\co\flag}_{\bbvarepsilon}$ are naturally equivalent to Hermitian completion $R_{\flag}|_{\co\flag}$.
  \end{enumerate}
\end{theorem}

\begin{proof}
  (1) Since both inclusions are fully faithful, the morphisms
  $(L_{\co\flag}\eta^{\calC})_{\bullet}$ and $(R_{\flag}\varepsilon^{\calC})_{\bullet}$ are equivalences.
  By \cref{thm.dag-n-cat.commutation-of-reflection-and-coreflection}, either composite therefore inverts $\calW^{\Herm}_{\bbvarepsilon}$.
Let $\calE$ be a category in a sufficiently large universe.
  By \cite[Proposition~5.2.7.12]{HTT} and its dual, both functors in the following composite are fully faithful.
  \begin{align*}
    \Fun(n\Cat^{\dag}_{\bbvarepsilon},\calE)
    &\xrightarrow{(L_{\co\flag}|_{\flag})^{*}}
    \Fun(n\Herm^{\flag}_{\bbvarepsilon},\calE)
    \xrightarrow{R_{\flag}^{*}}
    \Fun(n\Herm_{\bbvarepsilon},\calE).
  \end{align*}
  Their essential images are characterized by inverting the components of the restricted unit and the counit, respectively.
  Indeed, if a functor inverts the unit, naturality of the unit implies that it inverts every morphism inverted by the reflection.
  The dual argument applies to the counit.

  For $F:n\Herm_{\bbvarepsilon}\to\calE$ inverting $\calW^{\Herm}_{\bbvarepsilon}$, the counit gives $F\inc_{\flag}R_{\flag}\simeq F$ and $F\inc_{\flag}$ inverts the restricted unit.
  Thus the composite has precisely the required essential image, with inverse there given by restriction to $n\Cat^{\dag}_{\bbvarepsilon}$.

  (2) and (3) follow from \cref{thm.dag-n-cat.commutation-of-reflection-and-coreflection} and the natural equivalences
  \begin{align*}
    R_{\flag}\inc_{\flag}\simeq\id_{n\Herm^{\flag}_{\bbvarepsilon}},
    \quad
    L_{\co\flag}\inc_{\co\flag}\simeq\id_{n\Herm^{\co\flag}_{\bbvarepsilon}}.
  \end{align*}
\end{proof}

\begin{corollary}\label{cor.dag-n-cat.mapping-anima-in-localized-hermitian-flags}
  For every $\calC_{\bullet},\calD_{\bullet}\in n\Herm_{\bbvarepsilon}$, there are natural equivalences
  \begin{align*}
    \Map_{n\Herm_{\bbvarepsilon}[(\calW^{\Herm}_{\bbvarepsilon})^{-1}]}(\calC_{\bullet},\calD_{\bullet})
    &\simeq
    \Map_{n\Cat^{\dag}_{\bbvarepsilon}}((L_{\co\flag}R_{\flag}\calC)_{\bullet},(L_{\co\flag}R_{\flag}\calD)_{\bullet})\\
    &\simeq
    \Map_{n\Herm_{\bbvarepsilon}}((R_{\flag}\calC)_{\bullet},(L_{\co\flag}\calD)_{\bullet}).
  \end{align*}
  The localization morphism on mapping anima corresponds to $f_{\bullet} \mapsto \eta^{\calD}_{\bullet}f_{\bullet}\varepsilon^{\calC}_{\bullet}$.
\end{corollary}

\begin{proof}
  The first equivalence is induced by \cref{thm.dag-n-cat.localization-at-the-unit-and-counit}~(1).
  For the second, use the comparison $\theta^{\calD}_{\bullet}$ and the two adjunctions of \cref{thm.dag-n-cat.univalentization-adjunction,prop.dag-n-cat.right-adjoint-to-flagged-inclusion}.
  More explicitly, we have natural equivalences
  \begin{align*}
    \Map_{n\Cat^{\dag}_{\bbvarepsilon}}((L_{\co\flag}R_{\flag}\calC)_{\bullet},(L_{\co\flag}R_{\flag}\calD)_{\bullet})
    &\xrightarrow[\simeq]{(\theta^{\calD}_{\bullet})_{*}}
    \Map_{n\Cat^{\dag}_{\bbvarepsilon}}((L_{\co\flag}R_{\flag}\calC)_{\bullet},(R_{\flag}L_{\co\flag}\calD)_{\bullet})\\
    &\xrightarrow[\simeq]{(\eta^{R_{\flag}\calC}_{\bullet})^{*}}
    \Map_{n\Herm^{\flag}_{\bbvarepsilon}}((R_{\flag}\calC)_{\bullet},(R_{\flag}L_{\co\flag}\calD)_{\bullet})\\
    &\xrightarrow[\simeq]{(\varepsilon^{L_{\co\flag}\calD}_{\bullet})_{*}}
    \Map_{n\Herm_{\bbvarepsilon}}((R_{\flag}\calC)_{\bullet},(L_{\co\flag}\calD)_{\bullet}).
  \end{align*}
  By \cref{thm.dag-n-cat.commutation-of-reflection-and-coreflection} and naturality we have
  \begin{align*}
    \varepsilon^{L_{\co\flag}\calD}_{\bullet}\theta^{\calD}_{\bullet}
    (L_{\co\flag}R_{\flag}f)_{\bullet} \eta^{R_{\flag}\calC}_{\bullet}
    &\simeq (L_{\co\flag}\varepsilon^{\calD})_{\bullet}
    \eta^{R_{\flag}\calD}_{\bullet}(R_{\flag}f)_{\bullet}\\
    &\simeq \eta^{\calD}_{\bullet}\varepsilon^{\calD}_{\bullet}(R_{\flag}f)_{\bullet}\\
    &\simeq \eta^{\calD}_{\bullet}f_{\bullet}\varepsilon^{\calC}_{\bullet}.
  \end{align*}
  In particular, a morphism $h_{\bullet}$ in the last mapping anima represents the diagram
  \begin{align*}
    \calC_{\bullet} \xleftarrow{\varepsilon^{\calC}_{\bullet}}
    (R_{\flag}\calC)_{\bullet} \xrightarrow{h_{\bullet}}
    (L_{\co\flag}\calD)_{\bullet} \xleftarrow{\eta^{\calD}_{\bullet}} \calD_{\bullet}
  \end{align*}
  in the localization, with the two backward morphisms inverted.
  To check this on mapping anima, precompose in the localization with $\varepsilon^{\calC}_{\bullet}$ and postcompose with $\eta^{\calD}_{\bullet}$.
  By naturality these operations correspond on the right to precomposition with $(R_{\flag}\varepsilon^{\calC})_{\bullet}$ and postcomposition with $(L_{\co\flag}\eta^{\calD})_{\bullet}$.
  By the triangle identities, these are naturally equivalent to $\varepsilon^{R_{\flag}\calC}_{\bullet}$ and $\eta^{L_{\co\flag}\calD}_{\bullet}$, respectively.
  Thus the resulting morphism corresponds to $\eta^{L_{\co\flag}\calD}_{\bullet}h_{\bullet}\varepsilon^{R_{\flag}\calC}_{\bullet}$, which is precisely the image of the localization of $h_{\bullet}$ by the calculation above.
\end{proof}

\begin{corollary}\label{cor.dag-n-cat.mapping-anima-from-flagged-to-coflagged-objects}
  Let $q$ be the localization functor at $\calW^{\Herm}_{\bbvarepsilon}$.
  For every $\calC_{\bullet}\in n\Herm^{\flag}_{\bbvarepsilon}$ and $\calD_{\bullet}\in n\Herm^{\co\flag}_{\bbvarepsilon}$, there is a natural equivalence
  \begin{align*}
    q_{*} :
    \Map_{n\Herm_{\bbvarepsilon}}(\calC_{\bullet},\calD_{\bullet})
    \xrightarrow{\simeq}
    \Map_{n\Herm_{\bbvarepsilon}[(\calW^{\Herm}_{\bbvarepsilon})^{-1}]}(q\calC_{\bullet},q\calD_{\bullet}).
  \end{align*}
\end{corollary}

\begin{proof}
  Since $\inc_{\flag}$ and $\inc_{\co\flag}$ are fully faithful, the counit $\varepsilon^{\calC}_{\bullet}$ at the flagged object $\calC_{\bullet}$ and the unit $\eta^{\calD}_{\bullet}$ at the coflagged object $\calD_{\bullet}$ are equivalences.
  By \cref{cor.dag-n-cat.mapping-anima-in-localized-hermitian-flags}, $q_{*}$ corresponds to the composite of the following natural equivalences.
  \begin{align*}
    \Map_{n\Herm_{\bbvarepsilon}}(\calC_{\bullet},\calD_{\bullet})
    &\xrightarrow[\simeq]{(\varepsilon^{\calC}_{\bullet})^{*}}
    \Map_{n\Herm_{\bbvarepsilon}}((R_{\flag}\calC)_{\bullet},\calD_{\bullet})\\
    &\xrightarrow[\simeq]{(\eta^{\calD}_{\bullet})_{*}}
    \Map_{n\Herm_{\bbvarepsilon}}((R_{\flag}\calC)_{\bullet},(L_{\co\flag}\calD)_{\bullet}).
    \qedhere
  \end{align*}
\end{proof}

\section{\texorpdfstring{Limits and Colimits of Dagger $n$-categories}{Limits and Colimits of Dagger n-categories}}
\label{sec.dag-n-cat.properties}

We prove \cref{main.dag-n-cat.categorical-properties}.
After proving presentability, we compute limits by Hermitian completion and colimits by univalentization (\cref{subsec.dag-n-cat.presentability,subsec.dag-n-cat.limits-and-colimits-of-dagger-categories}).
For products and coproducts, both flag conditions are preserved by the computation at each level (\cref{subsec.dag-n-cat.products-and-coproducts-of-hermitian-flags,subsec.dag-n-cat.products-and-coproducts-of-dagger-categories}).
We then prove the same assertion for $\aleph_{1}$-filtered colimits (\cref{subsec.dag-n-cat.filtered-colimits}).

\subsection{Presentability}\label{subsec.dag-n-cat.presentability}

We prove presentability for flagged and coflagged objects by induction on $n$.
At the last step we restrict the arrow category to $(n-1)$-connective or $(n-2)$-faithful morphisms, respectively (\cref{lem.dag-n-cat.recursive-flag-pullbacks,prop.dag-n-cat.presentability-of-flagged-dagger-categories,prop.dag-n-cat.presentability-of-coflagged-dagger-categories}).
For dagger $n$-categories we use the pullback of the two inclusions into the category of $n$-Hermitian structures (see the proof of \cref{thm.dag-n-cat.presentability-of-univalent-flagged-dagger-categories}).

\begin{lemma}\label{lem.dag-n-cat.presentability-of-connective-and-faithful-arrows}
Let $(\calL,\calR)$ be a factorization system of small generation on a presentable category $\calE$.
  Regard its classes as full subcategories of $\Fun([1],\calE)$.
  \begin{enumerate}
    \item The category $\calL$ is presentable and its inclusion is a left adjoint.
    \item The category $\calR$ is presentable and its inclusion is a right adjoint.
  \end{enumerate}
  In particular, this applies to the $d$-connective and $(d-1)$-faithful morphisms in $k\Cat^{G_{\leq k}}$ for all $d,k\geq 0$.
\end{lemma}

\begin{proof}
  By \cite[Lemma~5.2.8.19]{HTT} and its dual, the two inclusions have the indicated adjoints.
  Since $\calL$ is saturated, (1) follows from \cite[Example~5.5.5.6 and Lemma~5.5.5.9]{HTT}.

  For (2), choose a small generating set $S$ for $\calL$.
  For $s:A\to B$ in $S$ and $f:X\to Y$, precomposition with $(s,\id_{B}):s\to\id_{B}$ in $\Fun([1],\calE)$ identifies with
  \begin{align*}
    \Map_{\calE}(B,X)
    \to\Map_{\calE}(A,X)\times_{\Map_{\calE}(A,Y)}\Map_{\calE}(B,Y).
  \end{align*}
  Thus $\calR=S^{\perp}$ is the full subcategory of local objects for these morphisms in the presentable arrow category.
  Now apply \cite[Propositions~5.5.3.6 and~5.5.4.15]{HTT}.
  The last assertion follows from \cref{lem.dag-n-cat.presentability-of-equivariant-n-categories,lem.dag-n-cat.equivariant-factorization-systems}.
\end{proof}

\begin{proposition}\label{prop.dag-n-cat.presentability-of-flagged-dagger-categories}
  For every $n \geq 0$, the category $n\Herm^{\flag}_{\bbvarepsilon}$ is presentable and small colimits are computed at each level.
\end{proposition}

\begin{proof}
  We show presentability by induction on $n$.
  At the same time, we show that $\ev_{n}$ is a left adjoint.
  For $n=0$, we have $0\Herm^{\flag}_{\bbvarepsilon} = 0\Cat$ and $\ev_{0} = \id$.

  Suppose that $n \geq 1$ and that the assertion holds for $n-1$.
  Consider the pullback of \cref{lem.dag-n-cat.recursive-flag-pullbacks} (1).
  By induction and \cref{constr.dag-n-cat.transition-adjunction}, the functor $\inc_{n}\const_{BG_{n}}\ev_{n-1}$ is a left adjoint.
  By \cref{lem.dag-n-cat.presentability-of-connective-and-faithful-arrows} (1), $\Fun([1],n\Cat^{G_{\leq n}})^{(n-1)\text{-connective}}$ is presentable and its inclusion is a left adjoint.
  Thus both evaluations
  \begin{align}
    \source,\target :
    \Fun([1],n\Cat^{G_{\leq n}})^{(n-1)\text{-connective}}
    \to n\Cat^{G_{\leq n}}
  \end{align}
  are left adjoints.
  By \cite[Proposition~5.5.3.13]{HTT}, the pullback is computed in $\mathrm{Pr}^{L}$.
  Hence $n\Herm^{\flag}_{\bbvarepsilon}$ is presentable and the composite
  \begin{align}
    \ev_{n} :
    n\Herm^{\flag}_{\bbvarepsilon}
    \xrightarrow{\pr} \Fun([1],n\Cat^{G_{\leq n}})^{(n-1)\text{-connective}}
    \xrightarrow{\target} n\Cat^{G_{\leq n}}
  \end{align}
  is a left adjoint.

  By \cref{prop.dag-n-cat.right-adjoint-to-flagged-inclusion}, the inclusion $\inc_{\flag}$ is a left adjoint and hence preserves small colimits.
  Since it is fully faithful, the assertion on small colimits follows from \cref{prop.dag-n-cat.presentability-of-hermitian-flags}.
\end{proof}

\begin{proposition}\label{prop.dag-n-cat.presentability-of-coflagged-dagger-categories}
  For every $n \geq 0$, the category $n\Herm^{\co\flag}_{\bbvarepsilon}$ is presentable and small limits are computed at each level.
\end{proposition}

\begin{proof}
  We show by induction that the category is presentable and that $\ev_{n}$ is a right adjoint.
  For $n=0$ this is clear.
  Suppose that $n\geq 1$.
  In the pullback of \cref{lem.dag-n-cat.recursive-flag-pullbacks}~(2), the bottom functor $\ev_{n-1}\times\lim_{BG_{n}}\iota_{n-1}$ is a right adjoint by induction and \cref{constr.dag-n-cat.transition-adjunction}.
  By \cref{lem.dag-n-cat.presentability-of-connective-and-faithful-arrows}~(2), so is
  \begin{align}
    (\source,\target) :
    \Fun([1],(n-1)\Cat^{G_{\leq n-1}})^{(n-2)\text{-faithful}}
    \to (n-1)\Cat^{G_{\leq n-1}} \times (n-1)\Cat^{G_{\leq n-1}}.
  \end{align}
  Thus the pullback is computed in $\mathrm{Pr}^{R}$ by \cite[Theorem~5.5.3.18]{HTT}.
  In particular, the category is presentable and the composite
  \begin{align}
    \ev_{n} :
    n\Herm^{\co\flag}_{\bbvarepsilon}
    \to (n-1)\Herm^{\co\flag}_{\bbvarepsilon} \times n\Cat^{G_{\leq n}}
    \xrightarrow{\pr_{2}} n\Cat^{G_{\leq n}}
  \end{align}
  is a right adjoint.

  By \cref{prop.dag-n-cat.left-adjoint-to-coflagged-inclusion}, the inclusion $\inc_{\co\flag}$ is a right adjoint and hence preserves small limits.
  Since it is fully faithful, the assertion on small limits follows from \cref{prop.dag-n-cat.presentability-of-hermitian-flags}.
\end{proof}

\begin{example}\label{ex.dag-n-cat.nonlevelwise-limits-and-colimits-of-flags}
  Let $n\geq 1$ and let $\calC_{\bullet}$ be an $n$-Hermitian structure with $\calC_{j}=*$ for $1\leq j\leq n$.
  Then $\calC_{\bullet}$ is flagged if and only if $\calC_{0}$ is nonempty, and coflagged if and only if $\calC_{0}\to *$ is a monomorphism.
  As in \cite[Remarks~4.3.2 and~4.3.3]{PartIII}, consider at level $0$ the pullback and the pushout
  \begin{align*}
    *\times_{\{0,1\}}*\simeq\varnothing,
    \quad
    *\amalg_{\varnothing}*\simeq\{0,1\},
  \end{align*}
  where the two morphisms to $\{0,1\}$ select distinct points.
Since the indexing categories are weakly contractible, in both cases the positive levels remain terminal.
  Thus the flagged objects are not closed under pullbacks and the coflagged objects are not closed under pushouts in $n\Herm_{\bbvarepsilon}$.
\end{example}

\begin{theorem}\label{thm.dag-n-cat.presentability-of-univalent-flagged-dagger-categories}
  For every $n \geq 0$, the category $n\Cat^{\dag}_{\bbvarepsilon}$ is presentable.
\end{theorem}

\begin{proof}
  An $n$-Hermitian structure is a dagger $n$-category if and only if it belongs to both full subcategories.
  Thus the following is a pullback in $\widehat{1\Cat}$.
  \begin{align}
    \begin{tikzpicture}[auto,baseline=(current bounding box.center)]
      \node (tl) at (0,1.5) {$n\Cat^{\dag}_{\bbvarepsilon}$};
      \node (tr) at (5,1.5) {$n\Herm^{\co\flag}_{\bbvarepsilon}$};
      \node (bl) at (0,0) {$n\Herm^{\flag}_{\bbvarepsilon}$};
      \node (br) at (5,0) {$n\Herm_{\bbvarepsilon}$};
      \draw[right hook->] (tl) to node {$\inc_{\flag}|_{\co\flag}$} (tr);
      \draw[right hook->] (tl) to node[swap] {$\inc_{\co\flag}|_{\flag}$} (bl);
      \draw[right hook->] (tr) to node {$\inc_{\co\flag}$} (br);
      \draw[right hook->] (bl) to node {$\inc_{\flag}$} (br);
      \node at (tl.south east) {$\lrcorner$};
    \end{tikzpicture}
  \end{align}
  By \cref{prop.dag-n-cat.presentability-of-hermitian-flags,prop.dag-n-cat.presentability-of-flagged-dagger-categories,prop.dag-n-cat.presentability-of-coflagged-dagger-categories}, the other three categories are presentable.
  By \cref{prop.dag-n-cat.right-adjoint-to-flagged-inclusion,prop.dag-n-cat.left-adjoint-to-coflagged-inclusion}, the bottom and right inclusions are a left adjoint and a right adjoint between presentable categories, respectively.
  In particular, both are accessible by \cite[Corollary~5.5.2.9]{HTT}.
  Since the inclusion $\mathrm{Acc} \to \widehat{1\Cat}$ preserves small limits by \cite[Proposition~5.4.7.3]{HTT}, the category $n\Cat^{\dag}_{\bbvarepsilon}$ is accessible.
  By \cref{thm.dag-n-cat.univalentization-adjunction}, it is a reflective subcategory of $n\Herm^{\flag}_{\bbvarepsilon}$ and hence admits small colimits.
  Thus $n\Cat^{\dag}_{\bbvarepsilon}$ is presentable.
\end{proof}

\begin{corollary}\label{cor.dag-n-cat.accessibility-of-adjunctions}
  The four inclusions of \cref{prop.dag-n-cat.left-adjoint-to-coflagged-inclusion,thm.dag-n-cat.univalentization-adjunction,prop.dag-n-cat.right-adjoint-to-flagged-inclusion,thm.dag-n-cat.hermitian-completion-adjunction} and their four adjoints are accessible.
\end{corollary}

\begin{proof}
  The four categories are presentable by \cref{prop.dag-n-cat.presentability-of-hermitian-flags,prop.dag-n-cat.presentability-of-flagged-dagger-categories,prop.dag-n-cat.presentability-of-coflagged-dagger-categories,thm.dag-n-cat.presentability-of-univalent-flagged-dagger-categories}.
  Between presentable categories a left adjoint preserves small colimits and a right adjoint is accessible by \cite[Corollary~5.5.2.9]{HTT}.
\end{proof}

\subsection{The limit and colimit comparisons}
\label{subsec.dag-n-cat.limits-and-colimits-of-dagger-categories}

For a diagram in $n\Cat^{\dag}_{\bbvarepsilon}$, the limit computed at each level is coflagged and the colimit computed at each level is flagged (\cref{prop.dag-n-cat.presentability-of-flagged-dagger-categories,prop.dag-n-cat.presentability-of-coflagged-dagger-categories}).
Thus Hermitian completion in the first case and univalentization in the second give the corresponding limit and colimit of dagger $n$-categories (\cref{prop.dag-n-cat.limits-and-colimits-of-dagger-categories}).
The counit and the unit describe the comparison morphisms at each level (see the proof of \cref{prop.dag-n-cat.comparison-with-limits-and-colimits}).

\begin{proposition}\label{prop.dag-n-cat.limits-and-colimits-of-dagger-categories}
  Let $\calC : I \to n\Cat^{\dag}_{\bbvarepsilon}$ be a small diagram.
  We have natural equivalences in $n\Cat^{\dag}_{\bbvarepsilon}$
  \begin{align}
    \lim_{i \in I}\calC(i)
    &\simeq R_{\flag}|_{\co\flag}(\lim_{i \in I}\inc_{\flag}|_{\co\flag}\calC(i)),\\
    \colim_{i \in I}\calC(i)
    &\simeq L_{\co\flag}|_{\flag}(\colim_{i \in I}\inc_{\co\flag}|_{\flag}\calC(i)).
  \end{align}
  The limit in $n\Herm^{\co\flag}_{\bbvarepsilon}$ and the colimit in $n\Herm^{\flag}_{\bbvarepsilon}$ on the right are computed at each level.
  That is, for every $0 \leq j \leq n$, we have natural equivalences in $j\Cat^{G_{\leq j}}$
  \begin{align}
    \ev_{j}(\lim_{i \in I}\inc_{\flag}|_{\co\flag}\calC(i))
    &\simeq \lim_{i \in I}\ev_{j}\calC(i),\\
    \ev_{j}(\colim_{i \in I}\inc_{\co\flag}|_{\flag}\calC(i))
    &\simeq \colim_{i \in I}\ev_{j}\calC(i).
  \end{align}
  Under the inclusions, the limit cone is obtained by precomposition with the counit $\varepsilon_{\bullet}$ and the colimit cone by postcomposition with the unit $\eta_{\bullet}$.
\end{proposition}

\begin{proof}
  Since both inclusions are fully faithful, the adjunctions of \cref{thm.dag-n-cat.hermitian-completion-adjunction,thm.dag-n-cat.univalentization-adjunction} give natural equivalences
  \begin{align}
    R_{\flag}|_{\co\flag}\inc_{\flag}|_{\co\flag} \simeq \id,
    \quad
    L_{\co\flag}|_{\flag}\inc_{\co\flag}|_{\flag} \simeq \id.
  \end{align}
  Since $R_{\flag}|_{\co\flag}$ preserves small limits and $L_{\co\flag}|_{\flag}$ preserves small colimits, the first two natural equivalences follow.
  The assertion about evaluation at each level follows from \cref{prop.dag-n-cat.presentability-of-coflagged-dagger-categories} for limits and from \cref{prop.dag-n-cat.presentability-of-flagged-dagger-categories} for colimits.
  By naturality of the counit $\varepsilon_{\bullet}$, the limit cone is given by $\varepsilon_{\bullet}$ followed by the projections.
  Similarly, by naturality of the unit $\eta_{\bullet}$, the colimit cone is given by the structure morphisms of the colimit followed by $\eta_{\bullet}$.
\end{proof}

\begin{proposition}\label{prop.dag-n-cat.comparison-with-limits-and-colimits}
  Let $\calC : I \to n\Cat^{\dag}_{\bbvarepsilon}$ be a small diagram.
  For every $0 \leq j \leq n$, the following statements hold in $j\Cat^{G_{\leq j}}$.
  \begin{enumerate}
    \item The canonical morphism
    \begin{align}
      \ev_{j}(\lim_{i \in I}\calC(i))
      \to \lim_{i \in I}\ev_{j}\calC(i)
    \end{align}
    is an equivalence for $j=0$ and is $(j-2)$-faithful for $1 \leq j \leq n$.
    \item The canonical morphism
    \begin{align}
      \colim_{i \in I}\ev_{j}\calC(i)
      \to \ev_{j}(\colim_{i \in I}\calC(i))
    \end{align}
    is $j$-connective for $0 \leq j < n$ and is an equivalence for $j=n$.
  \end{enumerate}
\end{proposition}

\begin{proof}
  For $n=0$, both comparisons are equivalences.
  Let $n \geq 1$.
  By the descriptions of the two cones in \cref{prop.dag-n-cat.limits-and-colimits-of-dagger-categories}, the canonical morphisms in (1) and (2) are identified with the $j$-th components $(\varepsilon_{\bullet})_{j}$ and $(\eta_{\bullet})_{j}$ of the counit and the unit, respectively.
  By \cref{constr.dag-n-cat.flagged-coreflection}, we have $(\varepsilon_{\bullet})_{0}=\id$ and $(\varepsilon_{\bullet})_{j}$ is $(j-2)$-faithful for every $1 \leq j \leq n$.
  Similarly, by \cref{constr.dag-n-cat.coflagged-reflection}, we have $(\eta_{\bullet})_{n}=\id$ and $(\eta_{\bullet})_{j}$ is $j$-connective for every $0 \leq j < n$.
\end{proof}

\begin{corollary}\label{cor.dag-n-cat.preservation-at-the-first-and-last-levels}
  For every $n \geq 0$, the following statements hold.
  \begin{enumerate}
    \item The evaluation
    $\ev_{0} : n\Cat^{\dag}_{\bbvarepsilon} \to 0\Cat$
    preserves small limits and the evaluation
    $\ev_{n} : n\Cat^{\dag}_{\bbvarepsilon} \to n\Cat^{G_{\leq n}}$
    preserves small colimits.
    In particular, $\ev_{0}$ admits a left adjoint and $\ev_{n}$ admits a right adjoint.
    \item If $G_{\leq n}=1$, small limits of dagger $n$-categories are computed at each level.
  \end{enumerate}
\end{corollary}

\begin{proof}
  (1) Apply \cref{prop.dag-n-cat.comparison-with-limits-and-colimits}~(1) at $j=0$ and (2) at $j=n$.
  The source and targets are presentable by \cref{thm.dag-n-cat.presentability-of-univalent-flagged-dagger-categories,lem.dag-n-cat.presentability-of-equivariant-n-categories}.
  The inclusion $\inc_{\flag}\inc_{\co\flag}|_{\flag}{}:n\Cat^{\dag}_{\bbvarepsilon}\to n\Herm_{\bbvarepsilon}$ is accessible by \cref{cor.dag-n-cat.accessibility-of-adjunctions}.
  Since the evaluation $\ev_{0}$ on $n$-Hermitian structures preserves small colimits by \cref{prop.dag-n-cat.presentability-of-hermitian-flags}, its restriction to dagger $n$-categories is accessible.
  The adjunctions now follow from \cite[Corollary~5.5.2.9]{HTT}.

  (2) Let $(\calC_{\bullet}^{i},\alpha_{\bullet}^{i})_{i\in I}$ be a small diagram in $n\Cat^{\dag}_{\bbvarepsilon}$.
  For $0\leq j<n$, the Hermitian lift of its limit in $n\Herm_{\bbvarepsilon}$ is the composite
  \begin{align*}
    \lim_{i\in I}\calC_{j}^{i}
    \xrightarrow{\lim_{i\in I}\alpha_{j}^{i}}
    \lim_{i\in I}\iota_{j}\calC_{j+1}^{i}
    \xrightarrow{\simeq}
    \iota_{j}(\lim_{i\in I}\calC_{j+1}^{i})
  \end{align*}
  by \cref{rem.dag-n-cat.structure-morphisms-of-limits-and-colimits}.
  Each $\alpha_{j}^{i}$ is an equivalence by \cref{lem.dag-n-cat.trivial-reversal-in-a-univalent-flag}.
  Since $G_{j+1}=1$, the lift agrees with the underlying flag morphism, so the limit is both flagged and coflagged.
\end{proof}

\begin{example}\label{ex.dag-n-cat.nonlevelwise-colimits}
  Let $n\geq 1$ and $G_{1}=C_{2}$.
  Let $(\calC_{\bullet},\alpha_{\bullet})$ be the colimit in $n\Herm_{\bbvarepsilon}$ of the constant diagram on the terminal dagger $n$-category indexed by $A=K(\bbZ/2\bbZ,2)$.
  By \cref{prop.dag-n-cat.presentability-of-hermitian-flags}, we have
  \begin{align*}
    \calC_{0}&\simeq\colim_{a\in A}*\simeq A,\\
    \calC_{1}&\simeq\colim_{a\in A}*
    \simeq\colim_{a\in A}\inc_{1}\const_{BC_{2}}*
    \simeq\inc_{1}\const_{BC_{2}}A.
  \end{align*}
  In degree $0$, mapping the colimit into any anima $X$ gives $\lim_{A^{\op}}\const_{A^{\op}}X\simeq\Map_{0\Cat}(A,X)$.
  In degree $1$, $\inc_{1}\const_{BC_{2}}$ preserves small colimits by \cref{constr.dag-n-cat.transition-adjunction}.
  Since $\inc_{1}*$ is terminal in $1\Cat$ and evaluation at $*\in BC_{2}$ computes limits, $\inc_{1}\const_{BC_{2}}*$ is terminal in $1\Cat^{C_{2}}$.
  By \cref{rem.dag-n-cat.structure-morphisms-of-limits-and-colimits}, $\alpha_{1}^{\sharp}$ is the colimit in the arrow category of the identities of this terminal object.
  Thus $\alpha_{1}^{\sharp}$ identifies with $\id_{\inc_{1}\const_{BC_{2}}A}$.
  Its adjunct is the unit of the transition adjunction.
  Since $\iota_{0}\inc_{1}\simeq\id$, this is
  \begin{align*}
    \alpha_{0}:A\to\Map_{0\Cat}(BC_{2},A) :
    a\mapsto\const_{BC_{2}}a.
  \end{align*}

  Recall that a morphism $f:X\to Y$ in $0\Cat$ is a monomorphism if and only if the induced morphism $\Hom_{X}(x,y)\to\Hom_{Y}(f(x),f(y))$ is an equivalence for every $x,y\in X$.
  In particular, taking $x=y$ gives $\Omega_{x}X\simeq\Omega_{f(x)}Y$.

  Let $a\in A$ be the base point.
  Since $\Map_{0\Cat}(BC_{2},-)$ preserves the pullback defining loops,
  \begin{align}
    \Omega_{\alpha_{0}(a)}\Map_{0\Cat}(BC_{2},A)
    \simeq\Map_{0\Cat}(BC_{2},\Omega_{a}A)
  \end{align}
  Under $\Omega_{a}A\simeq BC_{2}$ the induced morphism sends a point to the corresponding constant map, giving
  $BC_{2}\to\Map_{0\Cat}(BC_{2},BC_{2})$.
  Since the identity and a constant morphism induce distinct homomorphisms on $\pi_{1}$, this morphism misses the component of $\id_{BC_{2}}$.
  Hence $\alpha_{0}$ is not a monomorphism, so the colimit computed at each level fails the coflagged condition.
\end{example}

\subsection{Products and coproducts of \texorpdfstring{$n$-Hermitian structures}{n-Hermitian structures}}
\label{subsec.dag-n-cat.products-and-coproducts-of-hermitian-flags}

Products and coproducts of $n$-Hermitian structures are computed at each level by \cref{prop.dag-n-cat.presentability-of-hermitian-flags}.
To impose the two flag conditions, we need to know that $d$-connective morphisms are closed under small products and that $(d-1)$-faithful morphisms are closed under small coproducts (\cref{prop.dag-n-cat.closure-of-connective-and-faithful-morphisms}~(3) and (4)).
We first give two consequences of infinitary extensivity for right classes and for functors preserving finite limits (\cref{lem.dag-n-cat.coproducts-of-right-morphisms-in-extensive-categories,lem.dag-n-cat.coproducts-of-the-terminal-object}).
We then verify infinitary extensivity for $n\Cat^{G_{\leq n}}$ and apply the second criterion to the right transition functor (\cref{lem.dag-n-cat.extensivity-of-equivariant-n-categories,lem.dag-n-cat.coproducts-of-the-right-transition-functor}).

\begin{definition}[{\cite[p.~2:72]{RSS20}}]\label{def.dag-n-cat.extensivity}
  Let $\calE$ be a category admitting pullbacks and small coproducts.
  We say that $\calE$ is \emph{infinitary extensive} if, for every small family $(Y^{i})_{i\in I}$, the functor
  \begin{align*}
    \calE_{/\coprod_{i\in I}Y^{i}} \to \prod_{i\in I}\calE_{/Y^{i}},
    \quad (B\to \coprod_{h\in I}Y^{h})\mapsto (B\times_{\coprod_{h\in I}Y^{h}}Y^{i}\to Y^{i})_{i\in I}
  \end{align*}
  is an equivalence with inverse given by the coproduct.
\end{definition}

\begin{lemma}\label{lem.dag-n-cat.coproducts-of-right-morphisms-in-extensive-categories}
  Let $\calE$ be infinitary extensive and let $(\calL,\calR)$ be an orthogonal factorization system on $\calE$.
  If $\calL$ is stable under pullback, then $\calR$ is closed under small coproducts.
\end{lemma}

\begin{proof}
  Let $m^{i} : X^{i} \to Y^{i}$ belong to $\calR$ for every $i \in I$.
  Factor the coproduct as
  \begin{align*}
    \coprod_{i\in I}m^{i}:
    \coprod_{i\in I}X^{i}\xrightarrow{e} Z\xrightarrow{m}\coprod_{i\in I}Y^{i},\quad
    e\in\calL,\quad m\in\calR.
  \end{align*}
  By \cref{def.dag-n-cat.extensivity}, the pullback of $\coprod_{h\in I}m^{h}$ along $Y^{i}\to\coprod_{h\in I}Y^{h}$ is $m^{i}$.
  Form the right pullback square below.
  Since the outer rectangle is a pullback, so is the left square.
  \begin{align*}
    \begin{tikzpicture}[auto,baseline=(current bounding box.center)]
      \node (tl) at (0,1.5) {$X^{i}$};
      \node (tm) at (4,1.5) {$Z \times_{\coprod_{h\in I}Y^{h}} Y^{i}$};
      \node (tr) at (8,1.5) {$Y^{i}$};
      \node (bl) at (0,0) {$\displaystyle\coprod_{h\in I}X^{h}$};
      \node (bm) at (4,0) {$Z$};
      \node (br) at (8,0) {$\displaystyle\coprod_{h\in I}Y^{h}$};
      \draw[->] (tl) to node[below] {$e_{i}$} (tm);
      \draw[->] (tm) to node[below] {$m_{i}$} (tr);
      \draw[->] (tl) to[bend left=15] node {$m^{i}$} (tr);
      \draw[->] (bl) to[bend right=15] node[below] {$\coprod_{h\in I}m^{h}$} (br);
      \node at (tl.south east) {$\lrcorner$};
      \node at (tm.south east) {$\lrcorner$};
      \draw[->] (bl) to node {$e$} (bm);
      \draw[->] (bm) to node {$m$} (br);
      \draw[->] (tl) to (bl);
      \draw[->] (tm) to (bm);
      \draw[->] (tr) to (br);
    \end{tikzpicture}
  \end{align*}
  By assumption $e_{i}$ belongs to $\calL$, and $m_{i}$ belongs to $\calR$ by \cite[Proposition~5.2.8.6~(5)]{HTT}.
  Thus the top row and
  \begin{align*}
    X^{i}\xrightarrow{\id_{X^{i}}}X^{i}\xrightarrow{m^{i}}Y^{i}
  \end{align*}
  are $(\calL,\calR)$-factorizations of $m^{i}$.
  Comparing them over $m^{i}$ by \cite[Proposition~5.2.8.17]{HTT}, we see that
  \begin{align*}
    e_{i}:X^{i}\to Z\times_{\coprod_{h\in I}Y^{h}}Y^{i}
  \end{align*}
  is an equivalence.
  Under the equivalence of \cref{def.dag-n-cat.extensivity}, the morphism $e$ in $\calE_{/\coprod_{h\in I}Y^{h}}$ corresponds to $(e_{i})_{i\in I}$.
  Thus $e$ is an equivalence and $\coprod_{i\in I}m^{i}$ belongs to $\calR$.
\end{proof}

\begin{lemma}\label{lem.dag-n-cat.coproducts-of-the-terminal-object}
  Let $\calE$ and $\calF$ be infinitary extensive categories with finite limits, and let $F:\calE\to\calF$ be a functor preserving finite limits.
  Then $F$ preserves small coproducts if and only if it preserves small coproducts of the terminal object.
\end{lemma}

\begin{proof}
  Suppose that $F$ preserves small coproducts of the terminal object.
  Let $(X^{i})_{i\in I}$ be a small family of objects of $\calE$.
  By \cref{def.dag-n-cat.extensivity}, for every $i\in I$, the following square is a pullback in $\calE$.
  \begin{align*}
    \begin{tikzpicture}[auto,baseline=(current bounding box.center)]
      \node (tl) at (0,1.5) {$X^{i}$};
      \node (tr) at (4,1.5) {$\displaystyle\coprod_{\mu \in I}X^{\mu}$};
      \node (bl) at (0,0) {$*$};
      \node (br) at (4,0) {$\displaystyle\coprod_{\mu \in I}*$};
      \draw[->] (tl) to (tr);
      \draw[->] (tl) to (bl);
      \draw[->] (tr) to (br);
      \draw[->] (bl) to node {$i$} (br);
      \node at (tl.south east) {$\lrcorner$};
    \end{tikzpicture}
  \end{align*}
  Since $F$ preserves finite limits and the comparison $\coprod_{\mu\in I}F(*)\to F(\coprod_{\mu\in I}*)$ is an equivalence, we obtain natural equivalences
  \begin{align*}
    F(X^{i})
    \simeq F(*)\times_{F(\coprod_{\mu\in I}*)}F(\coprod_{\mu\in I}X^{\mu})
    \simeq *\times_{\coprod_{\mu\in I}*}F(\coprod_{\mu\in I}X^{\mu}).
  \end{align*}
  Thus, under the equivalence of \cref{def.dag-n-cat.extensivity} for $\calF$, the morphism $F(\coprod_{\mu\in I}X^{\mu})\to\coprod_{\mu\in I}*$ corresponds to the family $(F(X^{i})\to *)_{i\in I}$.
  Since the inverse is given by the coproduct, the canonical morphism $\coprod_{i\in I}F(X^{i})\to F(\coprod_{i\in I}X^{i})$ is an equivalence.
  This also applies to the empty family.
\end{proof}

\begin{lemma}\label{lem.dag-n-cat.extensivity-of-equivariant-n-categories}
  For every $n \geq 0$, the category $n\Cat^{G_{\leq n}}$ is infinitary extensive.
\end{lemma}

\begin{proof}
  By \cref{lem.dag-n-cat.presentability-of-n-categories}, the category $n\Cat$ is an absolute distributor.
  Regard a small set $I$ as a discrete anima.
  By \cite[Lemma~7.7]{Haugseng}, we have equivalences
  \begin{align*}
    \prod_{i \in I}n\Cat
    \simeq \Fun(I,n\Cat)
    \xrightarrow{\simeq} (n\Cat)_{/\inc_{n}I}:
    (\calC_{n}^{i})_{i\in I} \mapsto
    (\coprod_{i\in I}\calC_{n}^{i}\to\coprod_{i\in I}*\simeq\inc_{n}I).
  \end{align*}
  Passing to the slice categories at these objects gives equivalences
  \begin{align*}
    \prod_{i \in I}(n\Cat)_{/\calC_{n}^{i}}
    &\simeq
    (\prod_{i \in I}n\Cat)_{/(\calC_{n}^{i})_{i \in I}} \\
    &\simeq
    ((n\Cat)_{/\inc_{n}I})_{/(\coprod_{i \in I}\calC_{n}^{i} \to \inc_{n}I)} \\
    &\simeq
    (n\Cat)_{/\coprod_{i \in I}\calC_{n}^{i}}.
  \end{align*}
  The last equivalence forgets the composite to $\inc_{n}I$.
  Thus the composite functor is given by taking coproducts.
  Its right adjoint is given by pullback along the summand inclusions by the universal properties of coproducts and pullbacks.
  Thus $n\Cat$ is infinitary extensive.

  By \cref{lem.dag-n-cat.presentability-of-equivariant-n-categories}, evaluation at $*\in BG_{\leq n}$ preserves small limits and colimits.
  Thus it takes the unit and counit of the corresponding adjunction for $n\Cat^{G_{\leq n}}$ to those for $n\Cat$.
  Since evaluation detects equivalences, both the unit and the counit are equivalences.
\end{proof}

\begin{proposition}\label{prop.dag-n-cat.closure-of-connective-and-faithful-morphisms}
  For every $d,n \geq 0$, the following statements hold in $n\Cat^{G_{\leq n}}$.
  \begin{enumerate}
    \item The $d$-connective morphisms are closed under small colimits in the arrow category, and hence under small coproducts.
    \item The $(d-1)$-faithful morphisms are closed under small limits in the arrow category, and hence under small products.
    \item The $d$-connective morphisms are closed under small products and are stable under pullback along arbitrary morphisms.
    \item The $(d-1)$-faithful morphisms are closed under small coproducts.
  \end{enumerate}
\end{proposition}

\begin{proof}
  (1) and (2)
  These follow from \cref{lem.dag-n-cat.equivariant-factorization-systems}~(1) and \cite[Proposition~5.2.8.6~(7) and (8)]{HTT}.

  (3)
  Evaluation at $* \in BG_{\leq n}$ preserves small limits by \cref{lem.dag-n-cat.presentability-of-equivariant-n-categories} and detects $d$-connective morphisms by \cref{lem.dag-n-cat.equivariant-factorization-systems}~(2).
  Thus it suffices to prove the assertion in $n\Cat$.
  We proceed by induction on $d$ for all $n \geq 0$.
  Since $\iota_{0}$ preserves small limits and essentially surjective morphisms of anima are closed under small products and stable under pullback, the assertion follows for $d=0$.

  Let $d \geq 1$.
  By \cref{def.dag-n-cat.connectivity-and-faithfulness} (cf.~\cite[Definition~5.3.1]{LMGRSW24}), a morphism $f : \calC_{n} \to \calD_{n}$ is $d$-connective if and only if it is essentially surjective and, for every $x,y \in \calC_{n}$, the morphism
  \begin{align*}
    f_{x,y} : \Hom_{\calC_{n}}(x,y) \to \Hom_{\calD_{n}}(fx,fy)
  \end{align*}
  is $(d-1)$-connective in $\max\{n-1,0\}\Cat$.
  For $n \geq 1$, limits in $n\Cat$ are computed pointwise by \cref{lem.dag-n-cat.presentability-of-n-categories}.
  For a small diagram $(\calC_{n}^{i})_{i \in I}$ and $x,y \in \lim_{i \in I}\calC_{n}^{i}$, write $x^{i},y^{i}$ for the induced compatible endpoints.
  Since limits commute with pullbacks, we have natural equivalences
  \begin{align*}
    \Hom_{\lim_{i \in I}\calC_{n}^{i}}(x,y)
    &\simeq * \times_{(\lim_{i \in I}(\calC_{n}^{i})_{0})^{2}}
      \lim_{i \in I}(\calC_{n}^{i})_{1}\\
    &\simeq \lim_{i \in I}(* \times_{((\calC_{n}^{i})_{0})^{2}}(\calC_{n}^{i})_{1})\\
    &\simeq \lim_{i \in I}\Hom_{\calC_{n}^{i}}(x^{i},y^{i})
  \end{align*}
  in $(n-1)\Cat$, where the morphisms from $*$ are given by the chosen endpoints.
  Thus the morphism on Hom induced by a product is the product of the corresponding morphisms on Hom.
  Similarly, the morphism on Hom induced by a pullback of $f$ is a pullback of $f_{x,y}$, where $x,y$ are the projected endpoints and the morphism to $\Hom_{\calD_{n}}(fx,fy)$ uses the given equivalences of endpoints.
  Since limits commute with pullbacks in $0\Cat$, the same argument applies to path anima for $n=0$.
  Thus the assertion follows from the induction hypothesis and the case $d=0$.

  (4)
  By (3), the left class of the orthogonal factorization system of \cref{lem.dag-n-cat.equivariant-factorization-systems}~(1) is stable under pullback.
  Thus the assertion follows from \cref{lem.dag-n-cat.coproducts-of-right-morphisms-in-extensive-categories,lem.dag-n-cat.extensivity-of-equivariant-n-categories}.
\end{proof}

\begin{proposition}\label{lem.dag-n-cat.coproducts-of-the-right-transition-functor}
  For every $0\leq j<n$, the right adjoint $\lim_{BG_{j+1}}\iota_{j} : (j+1)\Cat^{G_{\leq j+1}} \to j\Cat^{G_{\leq j}}$ of \cref{constr.dag-n-cat.transition-adjunction} preserves small limits and small coproducts.
\end{proposition}

\begin{proof}
  Since it is a right adjoint, it preserves small limits.
  By \cref{lem.dag-n-cat.extensivity-of-equivariant-n-categories,lem.dag-n-cat.coproducts-of-the-terminal-object}, it suffices to show that it preserves small coproducts of the terminal object.

  For $k=j,j+1$, the functor $\inc_{k}\const_{BG_{\leq k}} : 0\Cat \to k\Cat^{G_{\leq k}}$ preserves small limits and colimits.
  Indeed, evaluation at $*\in BG_{\leq k}$ preserves small limits and colimits and detects equivalences by \cref{lem.dag-n-cat.presentability-of-equivariant-n-categories} and the proof of \cref{lem.dag-n-cat.extensivity-of-equivariant-n-categories}.
  After evaluation, the assertion follows from \cref{lem.dag-n-cat.presentability-of-n-categories}~(1) and \cite[Definition~1.2.1~(2)]{LurieGC}.

  Let $I$ be a small set, regarded as a discrete anima.
  Thus $\coprod_{i\in I}*\simeq\inc_{k}\const_{BG_{\leq k}}I$ in $k\Cat^{G_{\leq k}}$ for $k=j,j+1$.
  We have natural equivalences
  \begin{align*}
    \lim_{BG_{j+1}}\iota_{j}(\coprod_{i \in I}*)
    &\simeq \lim_{BG_{j+1}}\iota_{j}\inc_{j+1}\const_{BG_{\leq j+1}}I\\
    &\simeq \lim_{BG_{j+1}}\const_{BG_{j+1}}(\inc_{j}\const_{BG_{\leq j}}I)\\
    &\simeq \inc_{j}\const_{BG_{\leq j}}(\lim_{BG_{j+1}}\const_{BG_{j+1}}I)\\
    &\simeq \inc_{j}\const_{BG_{\leq j}}\Map_{0\Cat}(BG_{j+1},I).
  \end{align*}
  The second equivalence is induced by the unit of $\inc_{j+1}\dashv\iota_{j}$ in \cref{constr.dag-n-cat.transition-adjunction}, and the third uses preservation of small limits by $\inc_{j}\const_{BG_{\leq j}}$.
  By naturality in each $i:*\to I$, the coproduct comparison is induced by $I\to\Map_{0\Cat}(BG_{j+1},I)$ taking each point to the constant morphism.
  Since $BG_{j+1}$ is connected and $I$ is discrete, this is an equivalence (cf.~\cite[Proposition~4.2.5]{PartIII}).
\end{proof}

\subsection{\texorpdfstring{Products and coproducts of dagger $n$-categories}{Products and coproducts of dagger n-categories}}
\label{subsec.dag-n-cat.products-and-coproducts-of-dagger-categories}

We first check the two flag conditions separately (\cref{prop.dag-n-cat.products-of-flagged-dagger-categories,prop.dag-n-cat.products-of-coflagged-dagger-categories}).
We apply the characterizations of the unit and the counit to products of units and coproducts of counits.

\begin{proposition}\label{prop.dag-n-cat.products-of-flagged-dagger-categories}
  The full subcategory $n\Herm^{\flag}_{\bbvarepsilon}$ of $n\Herm_{\bbvarepsilon}$ is closed under small products and small colimits.
  Both are computed at each level.
\end{proposition}

\begin{proof}
  The assertion on small colimits follows from \cref{prop.dag-n-cat.presentability-of-flagged-dagger-categories}.
  By \cref{prop.dag-n-cat.presentability-of-hermitian-flags}, small products of $n$-Hermitian structures are computed at each level.

  Since evaluation at $* \in BG_{j+1}$ preserves products, the component at $*$ of the limit cone for a product is the product of the corresponding components.
  Hence the underlying flag morphism of a product is the product of the corresponding morphisms (\cref{constr.dag-n-cat.underlying-flags}).
  Thus flagged objects are closed under small products by \cref{prop.dag-n-cat.connectivity-of-adjacent-adjuncts} and \cref{prop.dag-n-cat.closure-of-connective-and-faithful-morphisms}~(3).
\end{proof}

\begin{proposition}\label{prop.dag-n-cat.products-of-coflagged-dagger-categories}
  The full subcategory $n\Herm^{\co\flag}_{\bbvarepsilon}$ of $n\Herm_{\bbvarepsilon}$ is closed under small coproducts and small limits.
  Both are computed at each level.
\end{proposition}

\begin{proof}
  Let $(\calD_{\bullet}^{i},\beta_{\bullet}^{i})_{i\in I}$ be a small diagram in $n\Herm^{\co\flag}_{\bbvarepsilon}$.
  For every $0\leq j<n$, by \cref{rem.dag-n-cat.structure-morphisms-of-limits-and-colimits} and naturality of the adjunction in \cref{constr.dag-n-cat.transition-adjunction}, the Hermitian lift of its colimit in $n\Herm_{\bbvarepsilon}$ is the composite
  \begin{align*}
    \colim_{i\in I}\calD_{j}^{i}
    \xrightarrow{\colim_{i\in I}\beta_{j}^{i}}
    \colim_{i\in I}(\iota_{j}\calD_{j+1}^{i})^{G_{j+1}}
    \mathrel{\to}
    (\iota_{j}(\colim_{i\in I}\calD_{j+1}^{i}))^{G_{j+1}}.
  \end{align*}
  If $I$ is discrete, the first morphism is $(j-1)$-faithful by \cref{prop.dag-n-cat.closure-of-connective-and-faithful-morphisms}~(4) and the second is an equivalence by \cref{lem.dag-n-cat.coproducts-of-the-right-transition-functor}.
  Thus the coproduct is coflagged.
  The assertion on small limits follows from \cref{prop.dag-n-cat.presentability-of-coflagged-dagger-categories}.
\end{proof}

\begin{corollary}\label{cor.dag-n-cat.levelwise-products-of-univalent-flags}
  The full subcategory $n\Cat^{\dag}_{\bbvarepsilon}$ of $n\Herm_{\bbvarepsilon}$ is closed under small products and small coproducts.
  Both are computed at each level.
\end{corollary}

\begin{proof}
  By \cref{prop.dag-n-cat.products-of-flagged-dagger-categories,prop.dag-n-cat.products-of-coflagged-dagger-categories}, both full subcategories are closed under the indicated limits and colimits.
  Hence so is their intersection.
\end{proof}

\begin{proposition}\label{prop.dag-n-cat.coflagged-reflection-products}
  For every $n \geq 0$, the left adjoints
  \begin{align}
    L_{\co\flag} :
    n\Herm_{\bbvarepsilon}
    \to n\Herm^{\co\flag}_{\bbvarepsilon},
    \quad
    L_{\co\flag}|_{\flag} :
    n\Herm^{\flag}_{\bbvarepsilon}
    \to n\Cat^{\dag}_{\bbvarepsilon}
  \end{align}
  preserve small products.
\end{proposition}

\begin{proof}
As in \cite[Proposition~4.1.6]{PartIII}, take the product of the units
  \begin{align*}
    \prod_{i\in I}\eta^{\calC^{i}}_{\bullet} :
    \prod_{i\in I}\calC^{i}_{\bullet}\to\prod_{i\in I}(L_{\co\flag}\calC^{i})_{\bullet}.
  \end{align*}
By \cref{prop.dag-n-cat.presentability-of-hermitian-flags}, its component at $n$ is a product of equivalences.
For $0\leq j<n$, its component at $j$ is a product of $j$-connective morphisms by \cref{cor.dag-n-cat.unit-of-coflagged-reflection}, hence is $j$-connective by \cref{prop.dag-n-cat.closure-of-connective-and-faithful-morphisms}~(3).
Its target is coflagged by \cref{prop.dag-n-cat.products-of-coflagged-dagger-categories}.
By \cref{cor.dag-n-cat.unit-of-coflagged-reflection}, the comparison induced by the product projections is an equivalence.
  For a family in $n\Herm^{\flag}_{\bbvarepsilon}$, the same comparison gives the assertion for $L_{\co\flag}|_{\flag}$ by \cref{thm.dag-n-cat.univalentization-adjunction}.
\end{proof}

\begin{proposition}\label{prop.dag-n-cat.flagged-coreflection-coproducts}
  For every $n \geq 0$, the right adjoints
  \begin{align}
    R_{\flag} :
    n\Herm_{\bbvarepsilon}
    \to n\Herm^{\flag}_{\bbvarepsilon},
    \quad
    R_{\flag}|_{\co\flag} :
    n\Herm^{\co\flag}_{\bbvarepsilon}
    \to n\Cat^{\dag}_{\bbvarepsilon}
  \end{align}
  preserve small coproducts.
\end{proposition}

\begin{proof}
  For $n=0$, both functors are the identity of $0\Cat$.
  Let $n \geq 1$, and let $(\calD_{\bullet}^{i})_{i \in I}$ be a small family in $n\Herm_{\bbvarepsilon}$.
  By \cref{prop.dag-n-cat.presentability-of-hermitian-flags,prop.dag-n-cat.products-of-flagged-dagger-categories,prop.dag-n-cat.products-of-coflagged-dagger-categories}, small coproducts are computed at each level and preserve both the flagged and the coflagged conditions.
  Consider the coproduct of the counits of \cref{prop.dag-n-cat.right-adjoint-to-flagged-inclusion}
  \begin{align}
    \coprod_{i \in I}\varepsilon^{\calD^{i}}_{\bullet} :
    \coprod_{i \in I}(R_{\flag}\calD^{i})_{\bullet}
    \to \coprod_{i \in I}\calD_{\bullet}^{i}.
  \end{align}
  Its source is flagged and its component at level $0$ is an equivalence.
  For every $0 \leq j < n$, the morphism $\coprod_{i \in I}\varepsilon^{\calD^{i}}_{j+1}$ is $(j-1)$-faithful by \cref{prop.dag-n-cat.closure-of-connective-and-faithful-morphisms}~(4).
  Thus by \cref{cor.dag-n-cat.counit-of-flagged-coreflection}, the adjunct of $\coprod_{i \in I}\varepsilon^{\calD^{i}}_{\bullet}$ is a natural equivalence
  \begin{align}
    \coprod_{i \in I}(R_{\flag}\calD^{i})_{\bullet}
    \xrightarrow{\simeq}
    R_{\flag}(\coprod_{i \in I}\calD_{\bullet}^{i}).
  \end{align}
  By naturality of the counit, this is the comparison induced by the summand inclusions.
  For a family in $n\Herm^{\co\flag}_{\bbvarepsilon}$, the same comparison gives the assertion for $R_{\flag}|_{\co\flag}$ by \cref{thm.dag-n-cat.hermitian-completion-adjunction}.
\end{proof}

\subsection{Filtered colimits \texorpdfstring{of dagger $n$-categories}{of dagger n-categories}}
\label{subsec.dag-n-cat.filtered-colimits}

Stability of faithful morphisms under filtered colimits implies that $R_{\flag}$ preserves small filtered colimits (\cref{cor.dag-n-cat.filtered-colimits-of-the-flagged-coreflection}).
For coflagged objects we must also consider the second morphism in the proof of \cref{prop.dag-n-cat.products-of-coflagged-dagger-categories}.
Here we use that $BG_{j+1}$ has only countably many nondegenerate simplices (\cref{lem.dag-n-cat.filtered-colimits-of-the-right-transition-functor}).

\begin{lemma}\label{lem.dag-n-cat.filtered-colimits-of-faithful-morphisms}
  For every $d,n\geq 0$, the full subcategory
  $\Fun([1],n\Cat^{G_{\leq n}})^{(d-1)\text{-faithful}}$
  of $\Fun([1],n\Cat^{G_{\leq n}})$ is closed under small filtered colimits.
  In particular, its inclusion preserves small filtered colimits.
\end{lemma}

\begin{proof}
  By \cref{lem.dag-n-cat.presentability-of-equivariant-n-categories,lem.dag-n-cat.equivariant-factorization-systems}, we may forget the action.
  Let $(\calC_{n}^{i})_{i\in I}$ be a small filtered diagram, with $I$ a filtered partially ordered set by \cite[Proposition~5.3.1.18]{HTT}.
  Represent two objects $x,y$ of the colimit at a common stage $i_{0}$ and denote their images at $i\geq i_{0}$ by $x^{i},y^{i}$.
  By \cref{lem.dag-n-cat.presentability-of-n-categories}~(3) and \cite[Proposition~5.3.3.3]{HTT}, the endpoint pullback in the proof of \cref{prop.dag-n-cat.closure-of-connective-and-faithful-morphisms}~(3) gives a natural equivalence
  \begin{align*}
    \Hom_{\colim_{i\in I}\calC_{n}^{i}}(x,y)
    \simeq \colim_{i\geq i_{0}}\Hom_{\calC_{n}^{i}}(x^{i},y^{i}).
  \end{align*}
  For $n=0$ the same formula holds for path anima.
  Apply this formula to the sources and targets of a filtered diagram of $(d-1)$-faithful morphisms.
  For $d=0$ the induced morphisms on Hom are equivalences, and for $d>0$ they are $(d-2)$-faithful.
  The assertion follows by induction on $d$ for all $n$.
  Since the subcategory is full, the colimit in the arrow category also satisfies the universal property in this subcategory.
\end{proof}

\begin{corollary}\label{cor.dag-n-cat.filtered-colimits-of-the-flagged-coreflection}
  For every $n\geq 0$, the right adjoint $R_{\flag}:n\Herm_{\bbvarepsilon}\to n\Herm^{\flag}_{\bbvarepsilon}$ preserves small filtered colimits.
\end{corollary}

\begin{proof}
  For a small filtered diagram $\calC:I\to n\Herm_{\bbvarepsilon}$, consider the colimit of the counits
  \begin{align*}
    \colim_{i\in I}\inc_{\flag}R_{\flag}\calC(i)
    \xrightarrow{\colim_{i\in I}\varepsilon^{\calC(i)}_{\bullet}}
    \colim_{i\in I}\calC(i).
  \end{align*}
  The source is flagged by \cref{prop.dag-n-cat.presentability-of-flagged-dagger-categories}.
  The component in degree $0$ is an equivalence.
  In degree $j+1$ it is $(j-1)$-faithful for $0\leq j<n$ by \cref{prop.dag-n-cat.presentability-of-hermitian-flags,lem.dag-n-cat.filtered-colimits-of-faithful-morphisms}.
  Thus its adjunct is an equivalence by \cref{cor.dag-n-cat.counit-of-flagged-coreflection}.
  By naturality of the counit, this adjunct is the colimit comparison for $R_{\flag}$.
  Here we take the colimit of the components of the counit, so we do not need to commute a filtered colimit with fixed points.
\end{proof}

\begin{lemma}\label{lem.dag-n-cat.filtered-colimits-of-the-right-transition-functor}
  For every $0\leq j<n$, the right adjoint $\lim_{BG_{j+1}}\iota_{j} : (j+1)\Cat^{G_{\leq j+1}} \to j\Cat^{G_{\leq j}}$ of \cref{constr.dag-n-cat.transition-adjunction} preserves small $\aleph_{1}$-filtered colimits.
  If $G_{j+1}=1$, then it preserves all small filtered colimits.
\end{lemma}

\begin{proof}
  Let $\calC_{j+1}:I\to (j+1)\Cat^{G_{\leq j+1}}$ be a small $\aleph_{1}$-filtered diagram.
  Consider the natural comparison morphisms in $j\Cat^{G_{\leq j}}$
  \begin{align*}
    \colim_{i\in I}\lim_{BG_{j+1}}\iota_{j}\calC_{j+1}(i)
    \to \lim_{BG_{j+1}}\colim_{i\in I}\iota_{j}\calC_{j+1}(i)
    \to \lim_{BG_{j+1}}\iota_{j}(\colim_{i\in I}\calC_{j+1}(i)).
  \end{align*}
  By \cref{lem.dag-n-cat.presentability-of-equivariant-n-categories,lem.dag-n-cat.presentability-of-n-categories}, we may check both morphisms after forgetting the remaining $G_{\leq j}$-structure and evaluating in each simplicial degree.
  Since $BG_{j+1}$ is $\aleph_{1}$-small, the first morphism is an equivalence by \cite[Proposition~5.3.3.3]{HTT}.
  The second is an equivalence for every small filtered diagram by \cref{lem.dag-n-cat.presentability-of-n-categories}~(3).
  If $G_{j+1}=1$, then $BG_{j+1}\simeq *$.
  Evaluation at its unique object identifies the first morphism with the identity of $\colim_{i\in I}\iota_{j}\calC_{j+1}(i)$ for every small filtered $I$.
\end{proof}

\begin{proposition}\label{prop.dag-n-cat.filtered-colimits-of-coflagged-dagger-categories}
  The full subcategory $n\Herm^{\co\flag}_{\bbvarepsilon}$ of $n\Herm_{\bbvarepsilon}$ is closed under small $\aleph_{1}$-filtered colimits.
  If $G_{\leq n}=1$, then it is also closed under small filtered colimits.
  These colimits are computed at each level.
\end{proposition}

\begin{proof}
  Let $I$ be small and $\aleph_{1}$-filtered.
  Let $(\calD_{\bullet}^{i},\beta_{\bullet}^{i})_{i\in I}$ be a diagram in $n\Herm^{\co\flag}_{\bbvarepsilon}$.
  For every $0\leq j<n$, the Hermitian lift of its colimit in $n\Herm_{\bbvarepsilon}$ is the composite displayed in the proof of \cref{prop.dag-n-cat.products-of-coflagged-dagger-categories}.
The first morphism is $(j-1)$-faithful by \cref{lem.dag-n-cat.filtered-colimits-of-faithful-morphisms} and the second is an equivalence by \cref{lem.dag-n-cat.filtered-colimits-of-the-right-transition-functor}.
  Thus the colimit is coflagged.
  If $G_{\leq n}=1$, then the same argument applies to every small filtered diagram.
\end{proof}

\begin{corollary}\label{cor.dag-n-cat.levelwise-filtered-colimits-of-univalent-flags}
  The full subcategory $n\Cat^{\dag}_{\bbvarepsilon}$ of $n\Herm_{\bbvarepsilon}$ is closed under small $\aleph_{1}$-filtered colimits.
  If $G_{\leq n}=1$, then it is also closed under small filtered colimits.
  These colimits are computed at each level.
\end{corollary}

\begin{proof}
  Apply \cref{prop.dag-n-cat.presentability-of-flagged-dagger-categories,prop.dag-n-cat.filtered-colimits-of-coflagged-dagger-categories} to the intersection of the two full subcategories of $n$-Hermitian structures.
\end{proof}

\begin{remark}\label{rem.dag-n-cat.countable-limit-for-a-coordinate-reversal}
  In the proof of \cref{prop.dag-n-cat.filtered-colimits-of-coflagged-dagger-categories}, the assumption of $\aleph_{1}$-filteredness is used only for the first comparison in the proof of \cref{lem.dag-n-cat.filtered-colimits-of-the-right-transition-functor}.
  When $G_{j+1}=C_{2}$, a nondegenerate $p$-simplex in the nerve of $BC_{2}$ is a string of $p$ nonidentity elements of $C_{2}$.
  There is exactly one such simplex in each degree.
  Thus the nerve has countably infinitely many nondegenerate simplices and is $\aleph_{1}$-small.
  The commutation of filtered colimits with finite limits alone does not justify the interchange with $\lim_{BC_{2}}$.
\end{remark}

For $n\geq 1$, we recall the table of levelwise calculations in \cref{main.dag-n-cat.levelwise-calculation}.
A check mark applies to every choice of reversals, a cross indicates failure in general, and $G_{\leq n}=1$ specifies the case without reversals.
\par\medskip
\noindent\begin{minipage}{\linewidth}
  \levelwiseCalculationTable
\end{minipage}
\par\medskip

\begin{proof}[Proof of \cref{main.dag-n-cat.levelwise-calculation}]
Presentability and the two formulas follow from \cref{prop.dag-n-cat.presentability-of-hermitian-flags,prop.dag-n-cat.presentability-of-flagged-dagger-categories,prop.dag-n-cat.presentability-of-coflagged-dagger-categories,thm.dag-n-cat.presentability-of-univalent-flagged-dagger-categories,prop.dag-n-cat.limits-and-colimits-of-dagger-categories}.
The assertions on the comparison morphisms are \cref{prop.dag-n-cat.comparison-with-limits-and-colimits}.
  The assertions on evaluation follow from \cref{cor.dag-n-cat.preservation-at-the-first-and-last-levels}~(2) and \cref{cor.dag-n-cat.levelwise-filtered-colimits-of-univalent-flags}.
  The entries for $n$-Hermitian structures follow from \cref{prop.dag-n-cat.presentability-of-hermitian-flags}.
  For flagged objects, \cref{prop.dag-n-cat.products-of-flagged-dagger-categories} gives the product column and all the colimit columns.
  For coflagged objects, \cref{prop.dag-n-cat.products-of-coflagged-dagger-categories} gives the coproduct and limit columns, and \cref{prop.dag-n-cat.filtered-colimits-of-coflagged-dagger-categories} gives both filtered colimit columns.
  The crosses in these two rows follow from \cref{ex.dag-n-cat.nonlevelwise-limits-and-colimits-of-flags}.

  In the last row, products and coproducts are computed at each level by \cref{cor.dag-n-cat.levelwise-products-of-univalent-flags}.
  The assertions on evaluation give the remaining entries except for the cross, which follows from \cref{ex.dag-n-cat.nonlevelwise-colimits}.
\end{proof}

\section{\texorpdfstring{Flags without Reversals and the Comparison with Ayala and Francis}{Flags without Reversals and the Comparison with Ayala and Francis}}
\label{sec.dag-n-cat.ayala-francis}

For the comparison with Ayala and Francis, we suppose that $G_{\leq n}=1$, or equivalently, $\bbvarepsilon=\bbzero$.
We first recover an $n$-category from a dagger $n$-category by evaluation at $n$ (\cref{cor.dag-n-cat.evaluation-without-reversals}).
We then prove \cref{main.dag-n-cat.ayala-francis-flags} and identify univalentization with evaluation at $n$ on the flagged $n$-categories of Ayala and Francis \cite{AF} (\cref{cor.dag-n-cat.no-coordinate-reversals}).

\subsection{Evaluation at the last level}
\label{subsec.dag-n-cat.evaluation-in-the-absence-of-reversals}

By \cref{prop.dag-n-cat.hermitian-flags-as-sections}, successive Cartesian lifts extend every $\calD_{n}\in n\Cat$ to a Cartesian section of $p_{\bbvarepsilon}$.
Its value at $j$ is $\iota_{j}\calD_{n}$.
We show that this construction gives a right adjoint $\widetilde{R}_{n}$ to evaluation at $n$ on $n$-Hermitian structures.

\begin{proposition}\label{cor.dag-n-cat.evaluation-without-reversals}
  For $\bbvarepsilon=\bbzero$, the adjunction $\ev_{n} \dashv \widetilde{R}_{n}$ restricts to an equivalence
  \begin{align}
    \ev_{n} :
    n\Cat^{\dag}_{\bbvarepsilon}
    \rightleftarrows n\Cat :
    \widetilde{R}_{n}.
  \end{align}
\end{proposition}

\begin{proof}
  Since $G_{j+1}=1$ for $0\leq j<n$, each $\alpha_{j}$ agrees with its underlying flag morphism.
  For a dagger $n$-category, $\alpha_{j}$ is therefore both $j$-connective and $(j-1)$-faithful, hence an equivalence by \cref{lem.dag-n-cat.equivariant-factorization-systems}~(1).
  Conversely, if every $\alpha_{j}$ is an equivalence, then it is $(j-1)$-faithful and its underlying flag morphism is $j$-connective.
  Thus the dagger $n$-categories correspond precisely to the Cartesian sections of \cref{prop.dag-n-cat.hermitian-flags-as-sections}.

  Let $(\calC_{\bullet},\alpha_{\bullet})\in n\Herm_{\bbvarepsilon}$ and let $(\calD_{\bullet},\beta_{\bullet})\in n\Cat^{\dag}_{\bbvarepsilon}$.
  By \cref{prop.dag-n-cat.presentability-of-hermitian-flags}, the initial object $\varnothing_{\bullet}$ of $n\Herm_{\bbvarepsilon}$ is computed at each level.
  Since $\beta_{j}$ is an equivalence, we have $(\varnothing\to\calC_{j})\perp\beta_{j}$ for every $0\leq j<n$.
  Apply \cref{cor.dag-n-cat.mapping-anima-into-coflagged-objects} to $\varnothing_{\bullet}\to\calC_{\bullet}$ with target $\calD_{\bullet}$.
  Both mapping anima in the right column are contractible, so the left vertical morphism gives a natural equivalence
  \begin{align*}
    \ev_{n} :{}
    \Map_{n\Herm_{\bbvarepsilon}}(\calC_{\bullet},\calD_{\bullet})
    \mathrel{\xrightarrow{\simeq}}
    \Map_{n\Cat}(\calC_{n},\calD_{n}).
  \end{align*}
  In particular, evaluation at $n$ is fully faithful on Cartesian sections and is essentially surjective by the preceding construction.
  Composing an inverse of this equivalence with the inclusion of Cartesian sections gives $\widetilde{R}_{n}$.
  The displayed equivalence gives the adjunction $\ev_{n}\dashv\widetilde{R}_{n}$.
  The unit at $\calC_{\bullet}$ corresponds to $\id_{\calC_{n}}$, so its component at $j<n$ is the interval lift $\alpha_{j,n}:\calC_{j}\to\iota_{j}\calC_{n}$ by Cartesian transport (\cref{constr.dag-n-cat.interval-flags}).
\end{proof}

\subsection{The comparison with flagged categories}
\label{subsec.dag-n-cat.without-reversals}

We first compare the two categories of sections (\cref{lem.dag-n-cat.ayala-francis-sections}).
We then identify the lifting conditions for cell boundaries in \cite{AF} with connectivity defined using iterated Hom categories (\cref{lem.dag-n-cat.connectivity-and-cell-boundaries}).
We use these comparisons and \cite[Observation~1.8]{AF} to identify the flagged objects and the univalentization adjunction (\cref{prop.dag-n-cat.ayala-francis-flags,cor.dag-n-cat.no-coordinate-reversals}).

\begin{notation}\label{not.dag-n-cat.ayala-francis-flags}
  Let $n\Cat^{\flag}$ be the category of flagged $n$-categories of Ayala and Francis \cite[Definition~0.12]{AF}.
  We denote evaluation at level $n$ by $\ev_{n}^{\mathrm{AF}}:n\Cat^{\flag}\to n\Cat$.
  As in \cite[Section~1]{AF}, let $\operatorname{Shv}^{\mathrm{unv}}(\Theta_{\bullet})\to[n]$ be the Cartesian fibration whose fiber over $j$ is the category of univalent Segal sheaves on $\Theta_{j}$ and whose Cartesian transport is given by restriction.
\end{notation}

\begin{lemma}\label{lem.dag-n-cat.ayala-francis-sections}
  For $\bbvarepsilon=\bbzero$, restriction along $\tau_{j}:\prism^{j}\to\Theta_{j}$ at each level induces a natural equivalence of categories of all sections
  \begin{align*}
    \Gamma(\operatorname{Shv}^{\mathrm{unv}}(\Theta_{\bullet}))
    \xrightarrow{\simeq} \Gamma(p_{\bbvarepsilon}).
  \end{align*}
\end{lemma}

\begin{proof}
  By \cite[Corollary~4.2 and Remark~4.7]{ThetaH}, restriction along $\tau_{j}$ identifies the univalent Segal sheaves on $\Theta_{j}$ with the $j$-categories of \cref{constr.dag-n-cat.globular-segal-model}.
  In the wreath product description, $\tau_{0}$ is the identity of $*$ and, for $n\geq 1$, we have
  \begin{align*}
    \tau_{n}([p],\mathbf m)
    =[p](\underbrace{\tau_{n-1}(\mathbf m),\cdots,\tau_{n-1}(\mathbf m)}_{p})
    \quad (\mathbf m\in\prism^{n-1}).
  \end{align*}
  For $0\leq k\leq \ell\leq n$, let $u_{k,\ell}:\Theta_{k}\hookrightarrow\Theta_{\ell}$ be the inclusion.
  Inserting $[0]$ in the last $\ell-k$ coordinates intertwines $\tau_{k}$ and $\tau_{\ell}$ with $u_{k,\ell}$.
  Thus we have the following commutative square by \cref{rem.dag-n-cat.inclusion-and-core-in-the-last-coordinate}.
  \begin{align*}
    \begin{tikzpicture}[auto,baseline=(current bounding box.center)]
      \node (tl) at (0,1.5) {$\operatorname{Shv}^{\mathrm{unv}}(\Theta_{\ell})$};
      \node (tr) at (5,1.5) {$\ell\Cat$};
      \node (bl) at (0,0) {$\operatorname{Shv}^{\mathrm{unv}}(\Theta_{k})$};
      \node (br) at (5,0) {$k\Cat$};
      \draw[->] (tl) to node {$\tau_{\ell}^{*}$} node[swap] {$\simeq$} (tr);
      \draw[->] (bl) to node {$\tau_{k}^{*}$} node[swap] {$\simeq$} (br);
      \draw[->] (tl) to node[swap] {$u_{k,\ell}^{*}$} (bl);
      \draw[->] (tr) to node {$\iota_{k}$} (br);
    \end{tikzpicture}
  \end{align*}
  Since $G_{j}=1$ for every $j$, the right vertical functor is Cartesian transport along $k\to \ell$ in \cref{prop.dag-n-cat.hermitian-flags-as-sections}~(1).
  Inserting $[0]$ in the last coordinates is compatible with composition.
  Thus the functors $\tau_{j}^{*}$ identify the two diagrams of right adjoints on $[n]^{\op}$ and hence their Cartesian unstraightenings over $[n]$.
  Passing to all sections gives the asserted equivalence.
  The left adjoint of $u_{k,\ell}^{*}$ corresponds to $\inc_{\ell}:k\Cat\to \ell\Cat$ (cf.~\cite[Observation~0.22 and Terminology~0.23]{AF}).
\end{proof}

\begin{lemma}\label{lem.dag-n-cat.connectivity-and-cell-boundaries}
  Let $0\leq k\leq n$ and let $f:\calC_{n}\to\calD_{n}$ be a morphism in $n\Cat$.
  Then $f$ is $k$-connective in the sense of \cref{def.dag-n-cat.connectivity-and-faithfulness} if and only if it satisfies the lifting condition of \cite[Definition~0.9]{AF} for $\partial C_{r}\to C_{r}$ for every $0\leq r\leq k$.
\end{lemma}

\begin{proof}
  For $0\leq r\leq n$, we have
  \begin{align*}
    \tau_{n}(\underbrace{[1],\cdots,[1]}_{r},
             \underbrace{[0],\cdots,[0]}_{n-r})
    = C_{r},
  \end{align*}
  the $r$-cell, by the recursion in the proof of \cref{lem.dag-n-cat.ayala-francis-sections}.
  For $r>0$, the two vertex inclusions in the $r$-th coordinate give its source and target.
  In $n\Cat$ the boundaries are given by
  \begin{align*}
    \partial C_{0}=\varnothing,
    \quad
    \partial C_{r}\simeq C_{r-1}\amalg_{\partial C_{r-1}}C_{r-1}
    \quad (1\leq r\leq n).
  \end{align*}
  Thus, for every $\calC_{n}\in n\Cat$ and $r>0$, we have a natural equivalence
  \begin{align*}
    \Map_{n\Cat}(\partial C_{r},\calC_{n})
    \simeq
    \Map_{n\Cat}(C_{r-1},\calC_{n})
    \times_{\Map_{n\Cat}(\partial C_{r-1},\calC_{n})}
    \Map_{n\Cat}(C_{r-1},\calC_{n}).
  \end{align*}
  A point of this pullback specifies two parallel $(r-1)$-morphisms $x,y$ with their common boundary.
  Taking the fiber at this point gives a natural equivalence
  \begin{align*}
    *\mathop{\times}_{(x,y),\,\Map_{n\Cat}(\partial C_{r},\calC_{n})}
    \Map_{n\Cat}(C_{r},\calC_{n})
    \simeq \iota_{0}\Hom_{\calC_{n}}(x,y).
  \end{align*}
  Indeed, for $r=1$ this is the defining pullback for Hom evaluated at $[0]$ in the remaining coordinates.
  For $r>1$, fixing the two objects in the common boundary first reduces the same calculation to degree $r-1$ in their Hom category.
  For $r=0$, the restriction to the empty boundary has fiber $\iota_{0}\calC_{n}$.
  By \cite[Remark~0.11]{AF}, the lifting condition in degree $r$ is surjectivity on $\pi_{0}$ of the induced morphism on these fibers for every fixed boundary in $\calC_{n}$.
  This is precisely essential surjectivity on objects for $r=0$ and on $r$-morphisms for $r>0$.
\end{proof}

\begin{theorem}\label{prop.dag-n-cat.ayala-francis-flags}
  For $\bbvarepsilon=\bbzero$, we have a natural equivalence over $n\Cat$
  \begin{align*}
    \Phi : n\Herm^{\flag}_{\bbvarepsilon}
    \xrightarrow{\simeq} n\Cat^{\flag},
    \quad
    \calC_{\bullet} \mapsto (\inc_{n}\calC_{j})_{0 \leq j \leq n}.
  \end{align*}
  Here the structure functors are $\ev_{n}$ and $\ev_{n}^{\mathrm{AF}}$, respectively.
\end{theorem}

\begin{proof}
  Composing the fully faithful functor of \cite[Observation~1.8]{AF} with the equivalences of \cref{lem.dag-n-cat.ayala-francis-sections} and \cref{prop.dag-n-cat.hermitian-flags-as-sections}~(2), we obtain
  \begin{align*}
    n\Cat^{\flag}
    \hookrightarrow \Gamma(\operatorname{Shv}^{\mathrm{unv}}(\Theta_{\bullet}))
    \xrightarrow{\simeq} \Gamma(p_{\bbvarepsilon})
    \simeq n\Herm_{\bbvarepsilon}.
  \end{align*}
  Its essential image consists of the sections for which
  $\alpha_{k,\ell}^{\sharp}:\inc_{\ell}\calC_{k}\to\calC_{\ell}$
  is $k$-connective in $\ell\Cat$ for every $0\leq k<\ell\leq n$.
  By \cref{lem.dag-n-cat.connectivity-and-cell-boundaries} in dimension $\ell$ and \cref{prop.dag-n-cat.flagged-on-all-intervals}, this is precisely $n\Herm^{\flag}_{\bbvarepsilon}$.

  The inverse on this essential image is $\Phi$.
  Indeed, coCartesian transport to $n$ recovers the diagram with terms $\inc_{n}\calC_{j}$ and morphisms $\inc_{n}\alpha_{k,\ell}^{\sharp}$ over $k\to \ell$.
  Since transport from $n$ to itself is the identity, we have a natural equivalence $\ev_{n}^{\mathrm{AF}}\Phi\simeq\ev_{n}$.
\end{proof}

\begin{lemma}\label{lem.dag-n-cat.evaluation-on-flagged-mapping-anima}
  Let $\bbvarepsilon=\bbzero$.
  For every $\calC_{\bullet}\in n\Herm^{\flag}_{\bbvarepsilon}$ and $\calD_{n}\in n\Cat$, evaluation at $n$ induces a natural equivalence
  \begin{align*}
    \ev_{n}^{\mathrm{AF}}:
    \Map_{n\Cat^{\flag}}(\Phi(\calC_{\bullet}),\Phi\inc_{\co\flag}|_{\flag}\widetilde{R}_{n}\calD_{n})
    &\xrightarrow{\simeq}
    \Map_{n\Cat}(\ev_{n}^{\mathrm{AF}}\Phi(\calC_{\bullet}),\calD_{n}), \\
    \Phi(f_{\bullet}) &\mapsto \ev_{n}^{\mathrm{AF}}\Phi(f_{\bullet})\simeq f_{n}.
  \end{align*}
  In particular, the right adjoint of $\ev_{n}^{\mathrm{AF}}:n\Cat^{\flag}\to n\Cat$ is naturally equivalent to $\Phi\inc_{\co\flag}|_{\flag}\widetilde{R}_{n}$.
\end{lemma}

\begin{proof}
  Let $\eta_{\bullet}$ be the unit of \cref{thm.dag-n-cat.univalentization-adjunction}.
  By \cref{prop.dag-n-cat.left-adjoint-to-coflagged-inclusion}, $\eta_{n}=\id_{\calC_{n}}$.
  We have the following commutative square of mapping anima, natural in both variables.
  \begin{align*}
    \begin{tikzpicture}[auto,baseline=(current bounding box.center)]
      \node (tl) at (0,1.5) {$\Map_{n\Cat^{\dag}_{\bbvarepsilon}}(L_{\co\flag}|_{\flag}\calC_{\bullet},\widetilde{R}_{n}\calD_{n})$};
      \node (tr) at (7,1.5) {$\Map_{n\Cat}((L_{\co\flag}\calC)_{n},\calD_{n})$};
      \node (bl) at (0,0) {$\Map_{n\Herm^{\flag}_{\bbvarepsilon}}(\calC_{\bullet},\inc_{\co\flag}|_{\flag}\widetilde{R}_{n}\calD_{n})$};
      \node (br) at (7,0) {$\Map_{n\Cat}(\calC_{n},\calD_{n})$};
      \draw[->] (tl) to node {$\ev_{n}$} node[swap] {$\simeq$} (tr);
      \draw[->] (bl) to node {$\ev_{n}$} node[swap] {$\simeq$} (br);
      \draw[->] (tl) to node[swap] {$\eta_{\bullet}^{*}$} node {$\simeq$} (bl);
      \draw[->] (tr) to node {$\eta_{n}^{*}$} node[swap] {$\simeq$} (br);
    \end{tikzpicture}
  \end{align*}
  Evaluation at $n$ preserves composition, so the square commutes.
  The left vertical morphism is precomposition with $\eta_{\bullet}$ after applying $\inc_{\co\flag}|_{\flag}$, hence an equivalence by \cref{thm.dag-n-cat.univalentization-adjunction}.
  The upper horizontal morphism is an equivalence by \cref{cor.dag-n-cat.evaluation-without-reversals}.
  Since $\eta_{n}=\id_{\calC_{n}}$, taking adjuncts and then evaluating at $n$ gives the lower horizontal morphism.
  In particular, if $f_{\bullet}^{\sharp}$ is the adjunct of $f_{\bullet}:\calC_{\bullet}\to\inc_{\co\flag}|_{\flag}\widetilde{R}_{n}\calD_{n}$, then
  \begin{align*}
    (f_{\bullet}^{\sharp})_{n}\circ \eta_{n}
    \simeq (\inc_{\co\flag}|_{\flag}(f_{\bullet}^{\sharp})\circ \eta_{\bullet})_{n}
    \simeq f_{n}.
  \end{align*}
  Since $\Phi$ is an equivalence over $n\Cat$ by \cref{prop.dag-n-cat.ayala-francis-flags}, this gives the asserted equivalence of mapping anima and identifies the right adjoint.

  The section $\widetilde{R}_{n}\calD_{n}$ is Cartesian.
  For $0\leq k<\ell\leq n$, its interval lift is the canonical equivalence $\iota_{k}\calD_{n}\simeq\iota_{k}\iota_{\ell}\calD_{n}$.
  By \cref{prop.dag-n-cat.ayala-francis-flags}, the structure morphism over $k\to \ell$ of the corresponding flagged $n$-category is therefore
  \begin{align*}
    \inc_{n}\iota_{k}\calD_{n}
    \simeq \inc_{n}\inc_{\ell}\iota_{k}\iota_{\ell}\calD_{n}
    \xrightarrow{\inc_{n}\varepsilon_{\iota_{\ell}\calD_{n}}}
    \inc_{n}\iota_{\ell}\calD_{n},
  \end{align*}
  where $\varepsilon$ is the counit of $\inc_{\ell}:k\Cat\rightleftarrows \ell\Cat:\iota_{k}$.
\end{proof}

\begin{corollary}\label{cor.dag-n-cat.no-coordinate-reversals}
  \interlinepenalty=10000
  Let $\bbvarepsilon=\bbzero$.
  The equivalences of \cref{prop.dag-n-cat.ayala-francis-flags,cor.dag-n-cat.evaluation-without-reversals} identify the adjunction of \cref{thm.dag-n-cat.univalentization-adjunction} with the localization adjunction of \cite[Observation~0.24]{AF}.
  \begin{align*}
    \begin{tikzpicture}[auto,baseline=(current bounding box.center)]
      \node (tl) at (0,1.5) {$n\Herm^{\flag}_{\bbvarepsilon}$};
      \node (tr) at (7,1.5) {$n\Cat^{\dag}_{\bbvarepsilon}$};
      \node (bl) at (0,0) {$n\Cat^{\flag}$};
      \node (br) at (7,0) {$n\Cat$};
      \draw[->>] ([yshift=3pt]tl.east) to node {$L_{\co\flag}|_{\flag}$} ([yshift=3pt]tr.west);
      \draw[left hook->] ([yshift=-3pt]tr.west) to node {$\inc_{\co\flag}|_{\flag}$} ([yshift=-3pt]tl.east);
      \draw[->>] ([yshift=3pt]bl.east) to node {$\ev_{n}^{\mathrm{AF}}$} ([yshift=3pt]br.west);
      \draw[left hook->] ([yshift=-3pt]br.west) to node {$\calD_{n} \mapsto (\inc_{n}\iota_{j}\calD_{n})_{0 \leq j \leq n}$} ([yshift=-3pt]bl.east);
      \draw[->] (tl) to node[swap] {$\Phi$} node {$\simeq$} (bl);
      \draw[->] (tr) to node {$\ev_{n}$} node[swap] {$\simeq$} (br);
    \end{tikzpicture}
  \end{align*}
  In the commutative diagram of adjunctions the upper arrow in each row is the left adjoint.
\end{corollary}

\begin{proof}
  By \cref{prop.dag-n-cat.left-adjoint-to-coflagged-inclusion}, the component at $n$ of the unit $\eta_{\bullet}$ is the identity.
  Thus \cref{prop.dag-n-cat.ayala-francis-flags} gives the natural equivalence
  \begin{align*}
    \ev_{n}\eta_{\bullet} :
    \ev_{n}^{\mathrm{AF}}\Phi \simeq \ev_{n}
    \xrightarrow{\simeq} \ev_{n} L_{\co\flag}|_{\flag}.
  \end{align*}
  By \cref{lem.dag-n-cat.evaluation-on-flagged-mapping-anima}, the right adjoints correspond under the vertical equivalences in the diagram above (cf.~\cite[Observation~0.24]{AF}).

  Let $(\calC_{\bullet},\alpha_{\bullet})\in n\Herm^{\flag}_{\bbvarepsilon}$.
  By \cref{cor.dag-n-cat.evaluation-without-reversals}, the equivalence $L_{\co\flag}|_{\flag}\calC_{\bullet}\simeq\widetilde{R}_{n}\calC_{n}$ over $\id_{\calC_{n}}$ is given at $j<n$ by the interval lift $\alpha^{L}_{j,n}$ of $L_{\co\flag}|_{\flag}\calC_{\bullet}$.
  Since $\eta_{\bullet}$ is a morphism in $n\Herm_{\bbvarepsilon}$, we have the following commutative square.
  \begin{align*}
    \begin{tikzpicture}[auto,baseline=(current bounding box.center)]
      \node (tl) at (0,1.5) {$\calC_{j}$};
      \node (tr) at (4,1.5) {$\iota_{j}\calC_{n}$};
      \node (bl) at (0,0) {$(L_{\co\flag}\calC)_{j}$};
      \node (br) at (4,0) {$\iota_{j}(L_{\co\flag}\calC)_{n}$};
      \draw[->] (tl) to node {$\alpha_{j,n}$} (tr);
      \draw[->] (bl) to node {$\alpha^{L}_{j,n}$} node[swap] {$\simeq$} (br);
      \draw[->>] (tl) to node[swap] {$\eta_{j}$} (bl);
      \draw[->] (tr) to node {$\iota_{j}\eta_{n}$} node[swap] {$\id$} (br);
    \end{tikzpicture}
  \end{align*}
  Thus we have
  \begin{align}
    \alpha^{L}_{j,n}\circ \eta_{j}
    \simeq(\iota_{j}\eta_{n})\circ\alpha_{j,n}\simeq\alpha_{j,n}.
  \end{align}
  By \cref{lem.dag-n-cat.evaluation-on-flagged-mapping-anima}, the unit at $\Phi(\calC_{\bullet})$ corresponds to $\id_{\calC_{n}}$.
  It is therefore $\Phi(\eta_{\bullet})$ followed by the above identification of its target.
  Its component at $n$ is the identity and its component at $j<n$ is
  \begin{align*}
    \inc_{n}(\alpha^{L}_{j,n}\circ \eta_{j})
    \simeq \inc_{n}\alpha_{j,n} :
    \inc_{n}\calC_{j}\to\inc_{n}\iota_{j}\calC_{n}.
  \end{align*}

  The counit at $\calD_{n}\in n\Cat$ is obtained by evaluating $\id_{\Phi\inc_{\co\flag}|_{\flag}\widetilde{R}_{n}\calD_{n}}$ at $n$, giving $\id_{\calD_{n}}$.
  By the triangle identity and $\eta_{n}=\id$, this is also the image under $\ev_{n}$ of the upper counit at $\widetilde{R}_{n}\calD_{n}$.
\end{proof}

\printbibliography

\end{document}